\documentclass[10pt,a4paper,twoside]{article}
\usepackage[T1]{fontenc}
\usepackage[left=25mm,right=25mm,top=27mm,bottom=25mm,headheight=14pt,headsep=13pt,footskip=28pt]{geometry}
\usepackage{amsmath,amssymb,amsthm,mathrsfs}
\usepackage[sc,noBBpl]{mathpazo}
\usepackage{microtype}
\usepackage{graphicx}
\usepackage[shortlabels]{enumitem}
\usepackage{titlesec,fancyhdr,needspace}
\usepackage[font=small,labelfont=bf,skip=9pt]{caption}
\usepackage[numbers]{natbib}
\usepackage[hidelinks,pdfencoding=auto,hyperfootnotes=false]{hyperref}
\hypersetup{pdftitle={Local geometry of large deviations near the origin of random walks in random environment},pdfauthor={Alejandro F. Ram\'irez, Leonardo Rolla, Christophe Sabot, Weile Weng}}
\usepackage{etoolbox}
\makeatletter
\renewcommand\normalsize{%
 \@setfontsize\normalsize{10.5pt}{13.1pt}%
 \abovedisplayskip 9pt plus 2pt minus 3pt
 \abovedisplayshortskip 3pt plus 2pt
 \belowdisplayshortskip 6pt plus 2pt minus 2pt
 \belowdisplayskip \abovedisplayskip
 \let\@listi\@listI}
\makeatother
\normalsize
\BeforeBeginEnvironment{theorem}{\Needspace{6\baselineskip}}
\BeforeBeginEnvironment{proposition}{\Needspace{5\baselineskip}}
\BeforeBeginEnvironment{lemma}{\Needspace{5\baselineskip}}
\BeforeBeginEnvironment{remark}{\Needspace{4\baselineskip}}
\BeforeBeginEnvironment{defn}{\Needspace{4\baselineskip}}
\BeforeBeginEnvironment{proof}{\Needspace{3\baselineskip}}

\setlist{itemsep=3.5pt plus 1pt,topsep=5pt,parsep=0pt,partopsep=0pt,leftmargin=2em}
\titleformat{\section}{\normalfont\fontsize{14}{17.5}\selectfont\bfseries}{\thesection.}{.6em}{}
\titleformat{\subsection}{\normalfont\fontsize{11.8}{14.5}\selectfont\bfseries}{\thesubsection.}{.55em}{}
\titlespacing*{\section}{0pt}{16pt plus 3pt minus 2pt}{7pt}
\titlespacing*{\subsection}{0pt}{12pt plus 3pt minus 2pt}{5pt}
\fancypagestyle{first}{\fancyhf{}\fancyfoot[C]{\small\thepage}}
\newtheoremstyle{rwplain}{8pt plus 2pt}{7pt plus 2pt}{\itshape}{}{\bfseries}{.}{.55em}{}
\newtheoremstyle{rwnormal}{8pt plus 2pt}{7pt plus 2pt}{}{}{\bfseries}{.}{.55em}{}

\newcommand{\pr}{\mathrm{Pr}}
\DeclareMathOperator{\ri}{ri}

\DeclareMathOperator*{\argmax}{arg\,max}

\theoremstyle{rwnormal}

\newtheorem{thm}{Theorem}

\newtheorem{rmk}[thm]{Remark}
\newtheorem{defn}[thm]{Definition}
\newtheorem{cor}[thm]{Corollary}

\theoremstyle{rwplain}

\newtheorem{theorem}{Theorem}[section]
\newtheorem{proposition}[theorem]{Proposition}
\newtheorem{lemma}[theorem]{Lemma}
\theoremstyle{rwnormal}

\newtheorem*{definition*}{Definition}
\newtheorem{remark}[theorem]{Remark}

\def \z {\zeta}

\renewcommand{\footnoterule}{\kern-5pt\hrule width \linewidth height .25pt\kern 4.75pt}
\title{Local geometry of large deviations near the origin\\
of random walks in random environment}
\author{Alejandro F. Ram\'irez\textsuperscript{1,4}\hspace{1.1em}%
Leonardo Rolla\textsuperscript{2}\hspace{1.1em}%
Christophe Sabot\textsuperscript{3}\hspace{1.1em}%
Weile Weng\textsuperscript{1}}
\date{}
\makeatletter
\renewcommand{\maketitle}{%
\thispagestyle{first}
\begingroup\centering
{\fontsize{19.6}{23.6}\selectfont
\@title\par}
\vspace{16pt}
{\fontsize{12}{14.7}\selectfont
\@author\par}
\vspace{10pt}
{\fontsize{9}{12.2}\selectfont
\textsuperscript{1}NYU-ECNU Institute of Mathematical Sciences, NYU Shanghai, China\\
\textsuperscript{2}Department of Statistics, University of S\~ao Paulo (USP), S\~ao Paulo, Brazil\\
\textsuperscript{3}Institut Camille Jordan, Univ. Lyon 1, 43 bd du 11 nov. 1918, 69622 Villeurbanne cedex, France\\
\textsuperscript{4}Technische Universit\"at Berlin, Institut f\"ur Mathematik, Berlin, Germany\par}
\endgroup
\vspace{17pt}}
\makeatother

\renewenvironment{abstract}{%
\leftskip=1.8em\rightskip=1.8em
\fontsize{9.7}{12.5}\selectfont
\noindent\textbf{Abstract.}\enspace\ignorespaces
}{\par}

\begin{document}
\maketitle
\begin{abstract}
We consider random walks in uniformly elliptic i.i.d. random
environments on $\mathbb Z^d$, $d\ge2$. We establish that conical
singularities at the origin of the large deviation rate functions,
in the sense that their subdifferential at the origin has nonempty
interior, arise for broad classes of ballistic random walks.
Specifically, both the quenched and annealed rate functions have
a conical singularity at the origin for $(i)$ all nestling or {marginal
nestling} ballistic random walks; $(ii)$ all flat non-nestling
environments under a mild non-degeneracy hypothesis, where flat
means that the one-site law is supported on a distinguished
$(2d-2)$-dimensional hyperplane; and $(iii)$ all non-flat non-nestling
environments. In the last case, the singularity is conical affine:
both rate functions are affine along every ray in a neighborhood
of the origin. For flat non-nestling environments, we further prove,
under mild conditions, that the annealed rate function is affine
along a $(d-1)$-parameter family of rays issuing from the origin;
the quenched and annealed rate functions coincide and are affine
along a nontrivial segment issuing from the origin in every
dimension $d\ge2$, and along a $(d-1)$-parameter family of rays
when $d\ge4$. In contrast, in dimension $d=2$, we prove that
for every non-flat non-nestling environment
$I_q(x)>I_a(x)$ throughout a punctured neighborhood of the origin.
This distinction between equality
along a segment and strict inequality throughout a punctured
neighborhood gives  probabilistic significance to the
flat--non-flat dichotomy. Finally, whenever a nondegenerate annealed
central limit theorem with zero centering holds, we prove that both rate functions
are differentiable at the origin, and hence have no conical
singularity there. This includes isotropic uniformly elliptic
i.i.d. environments at low disorder in dimension $d\ge 3$. The
starting point for the non-nestling proofs, is the identification of a trapping
mechanism which dominates the large deviations at $0$.
\end{abstract}

\smallskip
\begingroup
\fontsize{9}{11}\selectfont
\leftskip=1.8em\rightskip=1.8em
\noindent{\it Keywords:} Random walk in random environment,
large deviations, conical singularities, radial affinity.\par
\par
\endgroup

\begingroup
\renewcommand{\thefootnote}{}

\makeatletter
\long\def\@makefntext#1{\centering\fontsize{8.4}{10}\selectfont #1\par}
\makeatother
\footnotetext{\emph{Email addresses:}\quad
\href{mailto:ar23@nyu.edu}{ar23@nyu.edu}\qquad
\href{mailto:leonardo.rolla@gmail.com}{leonardo.rolla@gmail.com}\qquad
\href{mailto:sabot@math.univ-lyon1.fr}{sabot@math.univ-lyon1.fr}\qquad
\href{mailto:ww2864@nyu.edu}{ww2864@nyu.edu}}
\endgroup

\section{Introduction}
\label{sec-introduction}

We consider the model of random walk in a uniformly elliptic i.i.d.
environment in $\mathbb Z^d$. For dimensions $d\ge2$, a fundamental
question has been whether directional transience implies ballisticity.
In Section~\ref{sec-transience-implies-T} of this article we derive from estimates obtained in the
proof of \cite{OAI26} the equivalence between directional transience,
ballisticity and the ballisticity condition $(T)$ (which is already
known to be equivalent to $(T')$ \cite{GR20} and to the polynomial
conditions $(P)_M$ for $M\ge15d+5$ of Berger, Drewitz and Ram\'irez \cite{BDR14}),
which is a quantitative version of directional transience, introduced
in 2001 by Sznitman \cite{S01,S02}. The fact that directional
transience also implies $(T)$ will turn out to be of central
importance for the derivation of several large deviation results
of this article. On the other hand, in 2000 Comets, Gantert and
Zeitouni \cite{CGZ00} proved in dimension $d=1$ both a quenched and
an annealed large deviation principle, with respective rate functions
$I_q$ and $I_a$, which were extended by
Varadhan \cite{V03} in 2003 to any dimension $d\ge1$ for any random
walk in a uniformly elliptic i.i.d. random environment. But with
the exception of dimension $d=1$, little information about the
large deviation rate functions has been obtained. Comets, Gantert
and Zeitouni \cite{CGZ00} in dimension $d=1$ and Varadhan
\cite{V03} in dimension $d\ge2$ proved the equality between the
annealed and the quenched large deviation rate functions at the
origin $I_a(0)=I_q(0)$ (see also Drewitz, Ram\'irez, Saglietti and
Zheng \cite{DRSZ26}). Also, Comets, Gantert and Zeitouni
\cite{CGZ00} showed that for the transient nestling case, the
annealed and the quenched rate functions are both $0$ along a
segment $[0,v]$, where $v$ is the velocity, while Varadhan
\cite{V03} again extended this to dimensions $d\ge2$, showing
that they are both $0$ on the same segment.
Furthermore, in dimension \(d=1\), it follows from the results of
Comets, Gantert and Zeitouni \cite{CGZ00}  that in the ballistic nestling case both the quenched and annealed rate functions are non-differentiable at the origin.
 {
For non-nestling walks with a non-degenerate one-site law in $d=1$, their
results also yield $I_q(x)>I_a(x)$ throughout a punctured
neighborhood of the origin  (see \cite{CGZ00} and \cite{YZ10}) .} In higher dimensions $d\ge2$,
Peterson and Zeitouni \cite{PZ09} proved that in the ballistic
nestling case under condition $(T)$, the annealed rate function
is affine along a $(d-1)$-parameter family of rays issuing from
the origin. Yilmaz \cite{Y10} identified the corresponding smooth
$(d-1)$-dimensional boundary surface and, for $d\ge4$, proved
that on a subfamily of these rays which includes the velocity,
the quenched and annealed rate functions coincide \cite{Y11}.
Furthermore, Yilmaz and Zeitouni exhibited a particular class
of non'nestling environments for which every neighborhood
of $v$ contains a point $x$ where there is a strict inequality
between the value of the quenched and the annealed rate functions
at $x$ \cite{YZ10}.
On the other hand, besides convexity, continuity and the low
disorder results of \cite{BMRS23}, no information exists in
dimensions $d\ge2$ about the properties of the rate functions
in the half-space $\{x:x\cdot v\le0\}$ (in particular in the
direction opposite to the velocity), and no corresponding
result about the equality and affinity of the quenched and
annealed rate functions along nontrivial segments issuing from
the origin exists for non-nestling random walks.

In this article we establish three main results, $(i)$ showing  conical singularities at the
origin of the large deviation rate functions, in the sense that
their subdifferential at the origin has nonempty interior, arise
for a broad class of ballistic random walks; $(ii)$ we identify a geometric
classification within the class of non-nestling environments: the {\it flat} and
{\it
  non-flat} non-nestling environments,
which characterize equality or non-equality in a punctured
neighborhood of the origin; $(iii)$ prove that many of the conical
singularities
are conical affine, or partially conical affine.
As mentioned,
 in the non-nestling case, we distinguish two classes of
environment laws. We call a law flat if its one-site marginal
is supported a special $(2d-2)$-dimensional
hyperplane and non-flat otherwise.
We prove the existence of conical singularities for all
directionally transient nestling or {marginal nestling} random
walks, all non-flat non-nestling random walks, and flat
non-nestling random walks satisfying a mild non-degeneracy
hypothesis. For non-flat non-nestling laws we show that both
rate functions have a conical affine singularity, meaning that
they are affine along every ray in a neighborhood of the origin.
Furthermore, for flat non-nestling laws satisfying the same
non-degeneracy hypothesis we can show that $(i)$ for $d\ge2$
there is a $(d-1)$-parameter family of rays issuing from the
origin along which the annealed rate function is affine;
$(ii)$ for $d\ge2$, there is a nontrivial segment issuing from
the origin along which the quenched and annealed rate functions
coincide and are affine, and for $d\ge4$ they coincide and are
affine along a $(d-1)$-parameter family of rays. In dimension
$d=2$, we also prove that for every non-flat non-nestling environment
one has that $I_q(x)>I_a(x)$ throughout a punctured
neighborhood of the origin.
This strict inequality inside a punctured neighborhood of $0$
contrasts with the segments of equality
obtained for flat laws and gives a probabilistic significance
to the flat--non-flat dichotomy. Finally, by contrast, we
establish the differentiability of the rate functions at $0$
whenever a nondegenerate annealed central limit theorem with
zero centering holds. In particular, there is no conical
singularity in the balanced case, or for sufficiently small
isotropic perturbations of simple random walk in dimensions
$d\ge3$.

The starting point for the results on non-nestling random walks is
the observation that the quenched rate function at $0$ coincides
with the rate function at $0$ of a random walk in a homogeneous
environment $p^*$ lying on the boundary of the convex hull of the
support of the one-site law. As described in \cite{DRSZ26}, the
intuition behind this observation is that, in order to return to
$0$ at a large time $n$, the random walk can find, within a box of
side $n/\log n$, a large patch of radius of order $(\log n)^{1/d}$
where it can spend most of its time at essentially the same cost as
in the homogeneous environment $p^*$.
As soon as we consider the event that at time $n$ the random walk
is close to $nx$, with $x\ne0$, the walk is forced to leave this
box and visit sites whose jump probabilities differ from $p^*$.
In the non-flat case, a positive fraction of these sites will be
{\it unfavorable}, in the sense that they will produce a higher
large deviation cost. This happens regardless of the direction of
$x$. Furthermore, one expects the number of unfavorable sites
visited by the walk to be proportional to $n|x|$. It was this
observation that initially led us to expect the appearance of
conical singularities and affine behavior of the rate functions
near the origin.
At this point, a distinction arises depending on the geometry of
the convex hull of the support of the one-site law. While in the
non-flat case the quenched rate function is larger than that of
the homogeneous environment $p^*$ at all nonzero points sufficiently
close to the origin, in the flat case the opposite happens along a
distinguished direction $w$.
Along the way,  an exponential tilt  
transform was discovered transforming flat non-nestling environments into marginal nestling  
ones, under some  non-degeneracy hypothesis. This provides a direct  
mechanism to translate properties of the rate functions from the  
marginal nestling case to the non-nestling flat case. Finally, in the non-flat case, the
additional freedom that the random walk has under the annealed law
to modify its environment in a favorable way leads, in dimension
$d=2$, to a strict inequality between the quenched and annealed
rate functions throughout a punctured neighborhood of the origin.

 In what follows we introduce the notation and results 
in Section~\ref{section-nr}.

\medskip

\medskip

\textbf{Notations.}
\begin{enumerate}
\item[-] We write $|\cdot|_1$ for the $L^1$ norm, $|\cdot |_\infty$
  for the $L^\infty$ norm  and $|\cdot|_2$, or simply
$|\cdot|$, for the Euclidean norm. We denote by $e_1,\ldots,e_d$
the canonical basis vectors of $\mathbb R^d$ and set
$U:=\{\pm e_1,\ldots,\pm e_d\}=\{x\in\mathbb Z^d:|x|_1=1\}$.

\item[-] Given $x\in\mathbb Z^d$ or $x\in\mathbb R^d$, we
  write $x=(x_1,\ldots,x_d)$ so that $x_i=e_i\cdot x$.

\item[-]
{
For $m\ge1$, $x\in\mathbb R^m$, and $r>0$, we write
\begin{equation*}
 B_i(x,r):=\{y\in\mathbb R^m:|y-x|_i<r\},
 \qquad i\in\{1,2,\infty\}.
\end{equation*}
 We write
$\overline{B_i(x,r)}$ for the corresponding closed ball. In a lattice
context, the same notation denotes the lattice points in the
corresponding ball.
}

\item[-] For a subset $A\subset\mathbb Z^d$, we define its boundary as

  $$
\partial A:=\{x\in\mathbb Z^d-A: |x-y|_1=1\ {\rm for}\ {\rm some}\
y\in A\}.
  $$
\item[-] We denote by $\mathbb S^{d-1}$ the Euclidean unit sphere.

\item[-] We adopt the convention    $0\log 0=0$.

\item[-] Given two probability measures $\mu$ and $\nu$ defined on
  a measurable space $(\Omega,\mathcal M)$, we define their relative
  entropy by

  \begin{equation*}
H(\mu|\nu):=\int \log \frac{d\mu}{d\nu}  d\mu,
\end{equation*}
when $\mu\ll\nu$ and $\infty$ {otherwise}.

\item[-] Given a {probability} measure $\mu${ defined} on a countable set $W$,
  we define its Shannon entropy as

  \begin{equation}
    \label{shannon}
    S(\mu):=-\sum_{y\in W}\mu(y)\log\mu(y).
  \end{equation}
  Similarly, given any random variable or vector $X$, we will use the
  notation

  \begin{equation}
    \label{shannon2}
S(X)
  \end{equation}
for the Shannon entropy of the law of $X$.

\item[-] {Throughout this article, constants will be denoted by $c_1,c_2,\ldots,C_1,C_2,\ldots$.}
\end{enumerate}

\medskip

\section{Main results}
\label{section-nr}
Let $\mathcal P:=\{p(e): e\in U,
p(e)\ge 0, \sum_{e\in U}p(e)=1\}$ and define the {\it environmental
  space} as $\Omega:=\mathcal P^{\mathbb Z^d}$. Given an
{\it environment} $\omega\in\Omega$ and $x\in\mathbb Z^d$, the
random walk in the environment $\omega$ starting from $x$ is the
Markov chain $(X_n)_{n\ge 0}$ with state space $\mathbb Z^d$ starting from $x$ defined by the transition
probabilities,

$$
P_{x,\omega}(X_{n+1}=y+e|X_n=y)=\omega(y,e).
$$
We call $P_{x,\omega}$ the law of the random walk $(X_n)_{n\ge 0}$.
If $\mathbb P$ is a probability measure defined on $\Omega$, we call
$P_{x,\omega}$ the {\it quenched law} of the random walk in random
environment (RWRE), while for two sets, $A$ Borel-measurable in $\Omega$ and $B\subset
(\mathbb Z^d)^{\mathbb N}$,  we define:

$$
P_x(A\times B):=\int_A P_{x,\omega}(B)d\mathbb P
$$
and call $P_x$ the {\it annealed} or {\it averaged} law of the random
walk in random environment.

In what follows we say that an environmental law $\mathbb P$ is
uniformly elliptic if there is a $\kappa>0$ such that
$\mathbb P$-almost surely, for all $x\in\mathbb Z^d$ and $e\in U$,
$\omega(x,e)\ge\kappa$. On the other hand, we recall the concept of
ergodicity
for $\mathbb P$. We define the translations $(t_z)_{z\in\mathbb Z^d}$ on $\Omega$ as

\begin{equation}
  \label{tauz}
t_z\omega(x):=\omega(x+z).
\end{equation}
Given a subgroup $\Gamma\subset\mathbb Z^d$, we say that $\mathbb P$
is {\it stationary under the action of the group $\Gamma$} if
$\mathbb P(t_z^{-1}A)=\mathbb P(A)$ for every measurable $A$ and $z\in\Gamma$, and we
say that it is {\it ergodic under the action of the group $\Gamma$} if
$\mathbb P(A)$ is $0$ or $1$ for every measurable set $A$ such that
$t_z^{-1}A=A$
for every $z\in\Gamma$.
Throughout most if this article, we assume that the
random vectors $\{\omega(x):x\in\mathbb Z^d\}$ are i.i.d.
under $\mathbb P$, and that $\mathbb P$ is
uniformly elliptic.
Given $l\in\mathbb S^{d-1}$, we say that a random walk in random environment
is {\it transient in direction $l$} if $P_0$-almost surely,

$$
\liminf_{n\to\infty} X_n\cdot l=\infty.
$$
If this happens we also say simply that the random walk is {\it
  directionally transient}.
Furthermore, we say that the random walk is {\it ballistic in
  direction $l$} if $P_0$-a.s.

$$
\liminf_{n\to\infty}\frac{X_n\cdot l}{n}>0.
$$
If this happens we also say that the random walk is {\it ballistic}.
In the uniformly elliptic i.i.d. case, ballisticity implies the
existence
of a velocity $v\ne 0$ such that $P_0$-a.s.

$$
\lim_{n\to\infty}\frac{X_n}{n}=v.
$$
Whenever $v\neq 0$, we write
\[
\widehat v:=\frac{v}{|v|_2}
\]
for the associated direction.
Recently OpenAI {\cite{OAI26}} proved  that in dimensions $d\ge 2$, any random walk
in a uniformly elliptic i.i.d. random environment which is
directionally transient is ballistic.

In 2003, Varadhan \cite{V03} proved both a quenched and an annealed large
deviation principle for random walk in i.i.d. uniformly elliptic
environments
for any dimension $d\ge 1$, extending a previous result of 2000 in
dimension $d=1$ of Comets, Gantert and Zeitouni \cite{CGZ00}. To state them, define

$$
\mathbb D:=\{x\in\mathbb R^d: |x|_1\le 1\}.
$$
In \cite{V03}, the following was proven:

\begin{itemize}
\item[$(i)$] There exists a rate function $I_a:\mathbb D\to [0,\infty)$ which is
  convex and continuous on the interior $\mathbb D^o$ such that for every
  Borel set $A\subset \mathbb D$,

  $$
-\inf_{x\in A^o} I_a(x)\le\liminf_{n\to\infty}\frac{1}{n}\log
P_0\left(\frac{X_n}{n}\in A\right)\le\limsup_{n\to\infty}\frac{1}{n}\log
P_0\left(\frac{X_n}{n}\in A\right)\le-\inf_{x\in\bar A}I_a(x).
  $$

\item[$(ii)$] There exists a deterministic rate function $I_q:\mathbb D\to
  [0,\infty)$ which is convex and continuous on the interior $\mathbb D^o$
  such that $\mathbb P$-a.s. for every Borel set $A\subset \mathbb D$,

  $$
-\inf_{x\in A^o} I_q(x)\le\liminf_{n\to\infty}\frac{1}{n}\log
P_{0,\omega}\left(\frac{X_n}{n}\in A\right)\le\limsup_{n\to\infty}\frac{1}{n}\log
P_{0,\omega}\left(\frac{X_n}{n}\in A\right)\le-\inf_{x\in\bar A}I_q(x).
$$

\item[$(iii)$] The quenched and annealed large deviation rate functions
  are equal at the origin, so that $I_q(0)=I_a(0)$.

\end{itemize}

    More properties of the rate functions have been derived by Comets, Gantert and Zeitouni
    \cite{CGZ00}
    for the
    case $d=1$ and by Varadhan \cite{V03} for $d\ge 2$, which depend on a certain
    classification
    of the RWRE in terms of the convex hull $K$ of the support of the law of the
    local drift

    $$
d(\omega):=d(\omega(0)),\qquad
d(p):=\sum_{e\in U}p(e)e\quad\text{for }p\in\mathcal P.
$$
Given a random walk in i.i.d. random environment, we say that it is
{\it nestling} if $0\in K^o$, {\it non-nestling} if $0\notin K$ and
{\it marginal nestling} if $0\in\partial K$.
Furthermore, in what follows we will use the notation

{
\begin{equation*}
\mathcal S_{\mathbb P}
\end{equation*}
}
for the support of the law of
$\omega(0)=\{\omega(0,e):e\in U\}$, while we will call

$$
\mathcal K_{\mathbb P}:=\operatorname{conv}(\mathcal S_{\mathbb P})
$$
the convex hull of $\mathcal S_{\mathbb P}$. In \cite{V03}, it is
shown that the zero set of $I_q$ and $I_a$ in the case of nestling and
marginal nestling random walks with velocity $v\ne 0$ is the line
segment $[0,v]$.
\medskip

\setcounter{theorem}{0}

To state our  results we will first review some elementary terminology
from convex analysis. First we introduce the concept of
conical singularity of a convex function.
 Let
$f:\mathbb R^d\to\mathbb R\cup\{+\infty\}$ be a convex function and
let $x\in\mathbb R^d$. The subdifferential of $f$ at
$x$ is the closed convex set
\[
\partial f(x)
=
\left\{
p\in\mathbb R^d:
f(y)\ge f(x)+p\cdot(y-x)
\text{ for every }y\in\mathbb R^d
\right\}.
\]
$\partial f(x)$ is the set of slopes of the affine functions
supporting the graph of $f$ from below at $x$. In particular, if $f$
is differentiable at $x$, then $\partial f(x)=\{\nabla f(x)\}$.
Since $I_a\le I_q$ and $I_a(0)=I_q(0)$, we have
\[
 \partial I_a(0)\subseteq\partial I_q(0).
\]
Furthermore, for any convex function
$f:\mathbb R^d\to\mathbb R\cup\{+\infty\}$, finite in a neighborhood
of $x$, and $\ell\in\mathbb S^{d-1}$, we adopt the following notation for the
directional derivative of $f$ at $x\in\mathbb R^d$ in the direction $\ell$:

\[
 D_\ell f(x):=\lim_{r\downarrow0}\frac{f(r\ell+x)-f(x)}{r}.
\]

\smallskip

\begingroup
\begin{defn}\label{def-conical-singularities}
Let $f:\mathbb R^d\to\mathbb R\cup\{+\infty\}$ be a convex function
finite in a neighborhood of $x$.
\begin{itemize}
\item[$(i)$] We say that $f$ has a \emph{conical singularity} at $x$
if $\partial f(x)$ has nonempty interior.
\item[$(ii)$] We say that $f$ has a \emph{conical affine singularity}
at $x$ if it has a conical singularity there and there exists $r_0>0$
such that
\[
 f(x+t\ell)=f(x)+tD_\ell f(x)
 \qquad\text{for every }\ell\in\mathbb S^{d-1},\quad 0\le t\le r_0.
\]
\end{itemize}
\end{defn}
\endgroup

\smallskip

\noindent {Part $(i)$ of this definition} is equivalent to asking that $\partial f(x)$ have dimension $d$, or that the point $x$ belongs
to the $d$-th singular set (see \cite{AAC92}).

For the statement of the non-nestling part of our first theorem, we
introduce some additional definitions.
The following function will play an important role throughout this
article:
\[
 F(p):=\sum_{i=1}^d\sqrt{p_iq_i},
 \qquad p_i=p(e_i),\quad q_i=p(-e_i).
\]
Gradients of $F$ are taken in the $2d$ coordinates of the local
probability vector. Uniform ellipticity ensures that
$\nabla F(p^\circ)$ is well defined for every
$p^\circ\in\mathcal K_{\mathbb P}$.  We are now ready to introduce the
concept of {\it flat} environment.

\smallskip

\begin{defn} {\bf (flat and non-flat environment)}. We say that an i.i.d. law
$\mathbb P$ is {\it flat} if there exists
$p^\circ\in\mathcal K_{\mathbb P}$ such that
\begin{equation}
 \label{flat-tangency}
 \nabla F(p^\circ)\cdot(p-p^\circ)=0
 \qquad\hbox{for every }p\in\mathcal K_{\mathbb P}.
\end{equation}
We call an environment law non-flat if it is not flat.
\end{defn}

\medskip

\noindent {We introduce some additional notation.} For $p\in
\mathcal{K}_{\mathbb P}$, let

\begin{equation}
  \label{jotp}
  J_p,
\end{equation}
denote the large deviation rate
function of the homogeneous random walk with transition probabilities
$p$, and define the set of realizing environments by

\begin{equation}
 \label{def-realizers}
 \mathcal R_{\mathbb P}:=
 \argmax_{p\in\mathcal K_{\mathbb P}}F(p).
\end{equation}
 We call any
$p^*\in\mathcal R_{\mathbb P}$ a {\it point of realization}.
The variational formula at the origin gives
\begin{equation}
 \label{origin-variational}
 I_q(0)=I_a(0)
 =\min_{p\in\mathcal K_{\mathbb P}}J_p(0)
 =-\log\left(2\max_{p\in\mathcal K_{\mathbb P}}F(p)\right),
\end{equation}
see \cite[Theorem~2.1$(i)$ and its proof]{DRSZ26}. Since
$J_p(0)=-\log(2F(p))$, the set in \eqref{def-realizers} is exactly
$\{p\in\mathcal K_{\mathbb P}:J_p(0)=I_q(0)\}$.
\smallskip

\smallskip

For a convex set $C$, we denote by $\operatorname{ri} C$ its relative
interior (the interior in the smallest affine set containing $C$).
We now introduce a non-degeneracy condition that will be require for
flat environments.

\smallskip

\begin{defn} {\bf (relative interior condition)}.
  We say that $\mathbb P$ satisfies condition (RI) if
\[
\tag{RI}
\mathcal R_{\mathbb P}\cap \operatorname{ri}\mathcal{K}_{\mathbb P}
=\varnothing.
\]
\end{defn}

\smallskip

\smallskip

\noindent The following theorem establishes the existence of a conical
singularity
for a generic class of random walks in uniformly elliptic
i.i.d. environment
which are directionally transient.

\smallskip

\begin{theorem}
  \label{thm-backward-T}
  Consider a random walk in a uniformly elliptic i.i.d. environment on
  $\mathbb Z^d$, $d\ge2$.
Then, the
  following are satisfied.

  \begin{itemize}

    \item[$(i)$]  Assume that the random walk is directionally
      transient and
  that the random walk is nestling or {marginal nestling}. Then the
  annealed
  and quenched rate functions $I_a$ and $I_q$ have a conical
  singularity at $0$. More precisely, for every
  $\ell\in\mathbb S^{d-1}$, we have the dichotomy
  $D_\ell I_q(0)=D_\ell I_a(0)=0$ if and only if $\ell=\widehat v$,
  while $D_\ell I_q(0)>0$ and $D_\ell I_a(0)>0$ if and only if
  $\ell\neq\widehat v$.

\item[$(ii)$] Assume that the random walk is non-nestling, that $\mathbb
  P$ is flat and that condition
{\rm (RI)} is satisfied. Then both the annealed and quenched rate
functions $I_a$ and $I_q$ have a
conical singularity at the origin.

\item[$(iii)$] \begingroup
Assume that the random walk is non-nestling and that $\mathbb P$ is
non-flat. Then both $I_q$ and $I_a$ have a conical affine singularity
at the origin. More precisely, there exists a deterministic $r_0>0$
such that for every $\ell\in\mathbb S^{d-1},\quad 0\le t\le r_0$ we
have that

\begin{equation}\label{nonflat-radial-affinity}
 I_q(t\ell)=I_q(0)+tD_\ell I_q(0)\quad {\rm and}\quad I_a(t\ell)=I_a(0)+tD_\ell I_a(0).
 \end{equation}
\endgroup

\end{itemize}

\end{theorem}

\smallskip

\noindent The statement $D_{\widehat v}I_q(0)=D_{\widehat v}I_a(0)=0$ of part $(i)$ of
Theorem \ref{thm-backward-T} was proved in dimension $d=1$ by Comets,
Gantert
and Zeitouni \cite{CGZ00} and in dimensions $d\ge 2$
by Varadhan \cite{V03}. Part $(i)$ extends the corresponding
one-dimensional non-differentiability result of Comets, Gantert and
Zeitouni \cite{CGZ00}.
In the nestling case with positive velocity \(v\), both rate functions vanish on \([0,v]\) and have strictly negative left derivatives at the origin. Furthermore, the quenched rate function is affine on \([-v,0]\).
To prove the strict positivity of the directional derivatives in
directions other than $\widehat v$, we combine convex duality with
uniform exponential moment bounds for suitable projections of $X_n$.
We also have the following immediate consequence
of $(i)$ of Theorem \ref{thm-backward-T}.

\smallskip

\begingroup
\begin{rmk}
\normalfont
  \label{corollary1} Let $d\ge 2$. Consider a random walk in a uniformly elliptic i.i.d. environment on
  $\mathbb Z^d$. Assume that the random walk is directionally transient. Then
  $$
  D_{-\widehat v} I_a(0)>0\qquad {\rm and}\qquad D_{-\widehat v} I_q(0)>0.
  $$
  The statement is immediate for non-nestling random
walks. For nestling or {marginal nestling} random walks which are
directionally transient, we can apply part $(i)$ of Theorem \ref{thm-backward-T}.
\end{rmk}
\endgroup
\smallskip

Our next result concerns the question of the existence of
regions of affinity of the rate functions for flat non-nestling random walks.
Peterson and Zeitouni \cite{PZ09} proved that, for a
nestling walk satisfying condition $(T)$ (which can now be reduced
to assuming directional transience {\cite{OAI26}}) in dimension
$d\ge2$, the annealed rate function is affine on a family of
rays issuing from the origin. Yilmaz \cite{Y10} identified the
corresponding smooth $(d-1)$-dimensional boundary surface, and in
dimension $d\ge4$ proved that on a subfamily of such rays the quenched
and annealed rate functions coincide \cite{Y11}.
Here we are able to extend these results to the case of flat
non-nestling
random walks.

\smallskip

\smallskip

  \begin{theorem}
    \label{theorem2}
 Consider a random walk in a uniformly elliptic, non-nestling, flat
 i.i.d. law on $\mathbb Z^d$, $d\ge2$, satisfying condition {\rm (RI)}.
 {
Choose $p^*\in\mathcal R_{\mathbb P}$ and set
$\theta_*:=\nabla J_{p^*}(0)$.
There exists a vector $w\in\mathbb D\setminus\{0\}$ such that
 the following assertions hold.}

 \begin{itemize}
 \item[$(i)$] For $d\ge 2$, there exists a smooth $(d-1)$-dimensional surface
 $\mathcal A_a^b\subset\mathbb D$, containing $w$, such that, for every
 $\xi\in\mathcal A_a^b$ and every $0\le t\le1$,
 \begin{equation*}
  I_a(t\xi)=(1-t)I_a(0)+tI_a(\xi).
 \end{equation*}
 Thus $I_a$ is affine on every segment $[0,\xi]$ with
 $\xi\in\mathcal A_a^b$.

 \item[$(ii)$] If $d\ge4$, there exists a smooth $(d-1)$-dimensional
 surface $\mathcal A_{q,a}^b\subset\mathbb D$, containing $w$,
 such that, for every $\xi\in\mathcal A_{q,a}^b$ and every
 $0\le t\le1$,
 \begin{equation*}
  I_q(t\xi)=I_a(t\xi)
  =(1-t)I_q(0)+tI_q(\xi).
 \end{equation*}

 \item[$(iii)$] {
For every $d\ge2$, the segment
 $L_w:=\{tw:0\le t\le1\}$ satisfies}
 \begin{equation}
  \label{distinguished-affine-ray}
  I_q(tw)=I_a(tw)=I_q(0)+t\,\theta_*\cdot w,
  \qquad 0\le t\le1.
 \end{equation}
 \end{itemize}
 \end{theorem}

\begin{figure}[htbp]
\centering
\includegraphics[width=\linewidth]{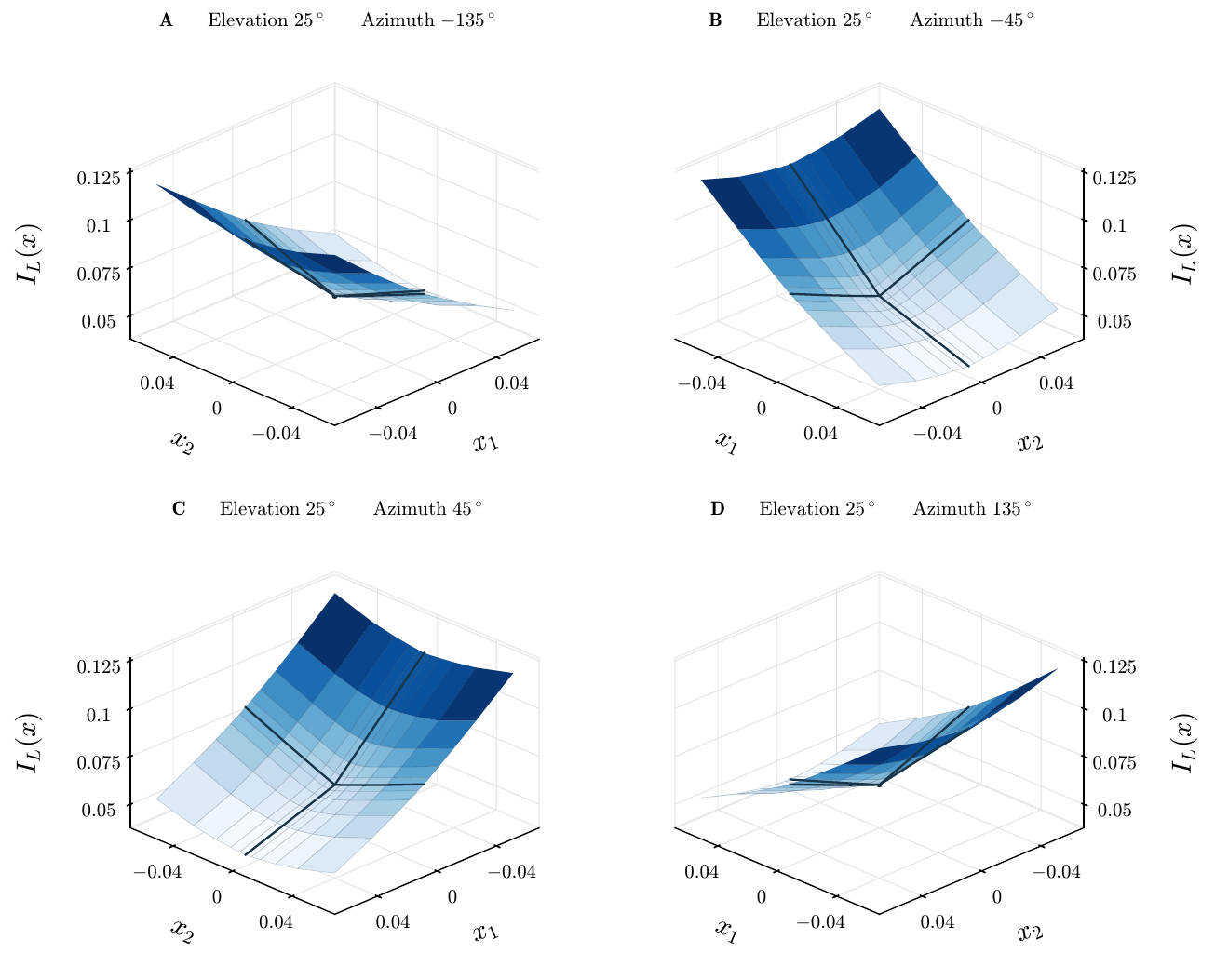}
\caption[Periodic approximation near the origin]{Four views of $I_L$,
  the quenched large deviation rate function of a {random} walk in a
  periodic {random}  environment with period $L=100$ in dimension $d=2$.
  In the box $B_\infty(L)$ the environment is i.i.d. and we choose
  $\omega(0)=(0.28,0.24,0.24,0.24)$ or $(0.70,0.12,0.06,0.12)$ with equal
  probabilities, corresponding to $(e_1,e_2,-e_1,-e_2)$.  The underlying i.i.d. law is uniformly elliptic, non-nestling and non-flat. The panels show numerical values on an $11\times11$ grid of velocities near zero, from the viewing angles indicated above each panel. }
\label{figure1}
\label{fig:periodic-cone-numerics}
\end{figure}

\begingroup

\medskip

\noindent
The proof of Theorem~\ref{theorem2} relies on an exponential tilt
which transforms flat non-nestling environments satisfying
condition {\rm (RI)} into marginal nestling ones. Since this
transformation changes both rate functions by the same affine
function, the affinity and equality properties established in
the marginal nestling case carry over to the flat non-nestling
case.
Figure \ref{figure1} shows a numerical simulation of the quenched rate
function
for a non-flat non-nestling uniformly elliptic i.i.d. environment
in dimension $d=2$, showing the affine segments near $0$.

\medskip
\begin{remark}
  \label{prop-two-atom-direction}
Under the assumptions of Theorem \ref{theorem2}, suppose in addition
that $\mathcal S_{\mathbb P}$ consists of exactly two distinct atoms
$p^*$ and $q$, with $p^*$ being the minimizer of $I_p(0)$ for
$p\in\mathcal K$.
It can be shown that then the vector $w$ of
Theorem \ref{theorem2} satisfies
\begin{equation}
 \label{two-atom-direction}
 \frac{w}{|w|}=\frac{G_{p^*}(q)}{|G_{p^*}(q)|},
\end{equation}
where
\[
 G_{p^*}(q)_i=
 \sqrt{\frac{p^*(-e_i)}{p^*(e_i)}}\,q(e_i)
 -\sqrt{\frac{p^*(e_i)}{p^*(-e_i)}}\,q(-e_i),
 \qquad 1\le i\le d.
\]
Using this formula it can be shown that the vector $w$ need not have
the same direction as the velocity $v$ {of the random walk}.
\end{remark}

\medskip
The preceding theorem gives directions along which the quenched and
annealed rate functions coincide for flat environments. But in
{dimension} $d=2$, we have the following.

\medskip

\begin{theorem}
\label{thm-nonflat-strict-inequality}
Consider a random walk in an i.i.d. uniformly
elliptic random environment on $\mathbb Z^d$. Assume $d=2$.
Assume also that the law of the environment is non-nestling and
non-flat.
Then, there exists a
$\delta=\delta(\mathbb P)>0$ such that
\[
 I_q(x)>I_a(x)
 \qquad\text{for every }0<|x|_2<\delta.
\]
\end{theorem}

\medskip

\noindent Although $I_q(0)=I_a(0)$ (see \cite{V03}),
the theorem gives strict inequality at every nonzero point sufficiently
close to the origin. This contrasts with the segment of equality
obtained for flat environments in Theorem~\ref{theorem2} along the
vector $w$.
This {extends to} {dimension} $d=2$ the corresponding one-dimensional result of Comets,
Gantert and Zeitouni \cite{CGZ00}, which gives
$I_q(x)>I_a(x)$ throughout a punctured neighborhood of zero
for nondegenerate non-nestling environments.
This is the first general result in dimensions $d\ge2$ establishing
strict inequality between the quenched and annealed rate functions
throughout a punctured neighborhood of the origin. Although Yilmaz
and Zeitouni \cite{YZ10} had previously proved strict inequality for
a particular class of non-nestling environments in dimensions
$d=2,3$, their result concerns the existence of points arbitrarily
close to the limiting velocity $v$ at which $I_q(x)>I_a(x)$.

The core idea of the proof of Theorem~\ref{thm-nonflat-strict-inequality}
is that, in order to reach a neighborhood of $nx$ at time $n$,
for some fixed $x\ne0$, the random walk is forced to spend a
positive fraction of its time outside any patch of the environment
which simulates $p^*$, and to visit a positive fraction of
unfavorable sites. The random walk in the quenched environment
thus behaves, in some sense, as if it were moving in a homogeneous
environment corresponding to a point in the relative interior of
$\mathcal K_{\mathbb P}$. This leaves room, under the annealed
law, to modify the environment in a more favorable direction,
towards $p^*$. In dimension $d=2$, the gain obtained from such
a modification can be made larger than its cost.

\smallskip
\begin{remark}
We have recently been able to extend Theorem~\ref{thm-nonflat-strict-inequality}
to dimension $d=3$. We have also proved that, under the assumptions
of Theorem~\ref{theorem2}, in dimensions $d=2,3$,
$I_q(x)>I_a(x)$ for every $x\notin L_w$ sufficiently close
to the origin. In view of the length of the present article, the proofs of these results will appear in a
forthcoming paper.
\end{remark}
\smallskip

Combining Theorem \ref{thm-nonflat-strict-inequality} with the radial
affinity established in Theorem \ref{thm-backward-T}$(iii)$, we obtain
the following stronger conclusion: for an environment which is
non-nestling and non-flat there exist
${c_1}>0$ and $\delta>0$ such that
\[
 I_q(x)-I_a(x)\ge {c_1}|x|_2,
 \qquad 0<|x|_2<\delta.
\]
Indeed, on a sufficiently small sphere, continuity and strict
inequality give a positive minimum of $I_q-I_a$, and radial affinity
extends this lower bound linearly towards the origin. Consequently,
\[
 D_\ell I_q(0)-D_\ell I_a(0)\ge {c_1},
 \qquad \ell\in\mathbb S^1.
\]

\endgroup

\medskip

\begingroup
Our last theorem shows that a nondegenerate annealed central limit
 theorem with zero centering implies differentiability at the origin
 of both rate functions, with gradient zero.

 \medskip

\begin{theorem}
\label{thm-annealed-clt-origin}
Consider a random walk in a uniformly elliptic i.i.d. environment on
$\mathbb Z^d$, $d\ge1$. Suppose that, under $P_0$,
\[
 \frac{X_n}{\sqrt n}\ \Longrightarrow\ \mathcal N(0,\Sigma),
\]
where $\Sigma$ is a positive definite matrix. Then
\begin{equation}
  \label{cltq}
 I_q(x)=o(|x|_2),\qquad I_a(x)=o(|x|_2)
 \quad\text{as }x\to0.
\end{equation}
In particular, both rate functions are differentiable at $0$, with
$\nabla I_q(0)=\nabla I_a(0)=0$, and neither has a conical singularity
there.
\end{theorem}

\medskip

\begin{remark}
As a corollary of Theorem \ref{thm-annealed-clt-origin}, we conclude
that
for
  uniformly elliptic i.i.d. balanced random walks, meaning that
  $\omega(z,e)=\omega(z,-e)$ for every $z\in\mathbb Z^d$ and $e\in U$,
  (\ref{cltq}) is satisfied. Nevertheless, the following stronger
  statement can be {easily} proven:
there exist ${c_2},{C_1},r>0$ such that
\[
 {c_2}|x|_2^2\le I_a(x)\le I_q(x)\le {C_1}|x|_2^2,
 \qquad |x|_2\le r.
\]
To see this it is enough to note that any balanced random walk can be
compared with a simple symmetric random walk $(S_n)_{n\ge 0}$ and with
{a symmetric random walk} $(S'_n)_{n\ge 0}$ with holding
times, which jumps to its nearest neighbors with probability $\kappa$
{and} to $0$ with probability $1-2d\kappa$ so that
$E\!\left[e^{\theta\cdot S'_n}\right]
\le E_{0,\omega}\!\left[e^{\theta\cdot X_n}\right]
\le E\!\left[e^{\sqrt{d}\theta\cdot S_n}\right]$
for every $\theta\in\mathbb R^d$.

\end{remark}

\medskip

\noindent In what follows we say that the law $\mathbb P$ of a random
environment is {\it isotropic} if it is i.i.d. and the law of
$\omega(0)$ is invariant under all orthogonal transformations
$O:\mathbb R^d\to\mathbb R^d$ fixing the lattice $\mathbb Z^d$.

\medskip
\begin{remark}
 {As a corollary} of Theorem
  \ref{thm-annealed-clt-origin}, by \cite{B16}, for $d\ge 3$ and for a random walk in {an i.i.d.} uniformly elliptic random
  environment
  which is a sufficiently small perturbation of a simple symmetric
  random walk and which is at each site invariant under reflections in
  each
  coordinate hyperplane and balanced in one coordinate direction,
  (\ref{cltq}) is satisfied.
On the other hand, in principle {as a corollary} of Theorem
  \ref{thm-annealed-clt-origin}, by \cite{BK91}, for $d\ge3$,
  a random walk in a random environment which is a sufficiently small i.i.d.
isotropic perturbation of a simple random walk also satisfies (\ref{cltq}).
 We give an independent proof of this consequence in
Theorem \ref{lem-isotropic-origin} in Section \ref{sec-nonballistic}, using the exit-distribution
estimates of Baur and Bolthausen \cite{BB15}.
\end{remark}

We conclude this section by recalling the ballisticity conditions
used in the proofs. These conditions give quantitative bounds on
exit probabilities from slabs and boxes. In particular, condition
$(T)$ gives exponential integrability of the maximum distance
travelled before the first regeneration time, which will be necessary
for the proofs and will be used in Section~\ref{sec-backward-T-proof}.
{We use the exit times defined in \eqref{exit-time-notation}
at the end of this section.}
For $\gamma\in (0,1]$ and $l\in\mathbb S^{d-1}$, we say that
condition $(T)_\gamma$ in direction $l$ is satisfied (see Sznitman
\cite{S01,S02}) if there exists a neighborhood $V$ of $l$ in
$\mathbb S^{d-1}$ such that, for every $l'\in V$,

$$
\limsup_{L\to\infty}\frac{1}{L^\gamma}\log P_0(X_{T_{U_{l',L}}}\cdot
l'\le 0)<0,
$$
where $U_{l,L}:=\{x\in\mathbb Z^d: -L\le x\cdot l\le L\}$ is a slab
perpendicular to direction $l$ of width $2L$. We say that condition
$(T')$ is satisfied in direction $l$ if for all $\gamma\in (0,1)$,
$(T)_\gamma$ in direction $l$ is satisfied \cite{S02}. And we say that
condition $(T)$ is satisfied in direction $l$ if $(T)_1$ is satisfied
\cite{S01,S02}.
Subsequently, Berger, Drewitz and Ram\'irez introduced the polynomial
condition $(P)_M$ \cite{BDR14}. We use here the centered-box
formulation given in \cite{CR14}. To describe it, let $R$ be a rotation of
$\mathbb R^d$ such that $R(e_1)=l$, and for $L,\widetilde L>0$ define
\[
B_{l,L,\widetilde L}:=
R\big((-L,L)\times(-\widetilde L,\widetilde L)^{d-1}\big)\cap\mathbb Z^d.
\]
For $M\ge1$, condition $(P)_M$ in direction $l$ requires that, for some
scale $L_0\ge {c_3}(d,\kappa)$, where ${c_3}(d,\kappa)$ is the
deterministic threshold in the criterion, and some
$\widetilde L_0\le70L_0^3$,
\[
P_0\left(X_{T_{B_{l,L_0,\widetilde L_0}}}\cdot l<L_0\right)
\le L_0^{-M}.
\]
Thus, at one sufficiently large scale, the probability of exiting the
elongated box through any side other than its front face is at most
polynomially small; see \cite{BDR14} for the original formulation.
In \cite{BDR14} and \cite{GR20}, the equivalence was established
between
conditions $(T)$, $(T')$, $(T)_\gamma$ for $\gamma\in (0,1)$ and
$(P)_M$
for $M\ge 15d+5$.
In Section~\ref{sec-transience-implies-T} we establish the equivalence between
directional
transience and $(P)_M$ for $M\ge 15d+5$ using the recent result
of \cite{OAI26} which established the equivalence between directional
transience and ballisticty.

\begingroup
We finish this {section by defining} the quenched Lyapunov exponents of a
random walk in random environment (see for example Zerner
\cite{Z98}) and showing their relation to the quenched large
deviation rate function. First, given  a random walk in random environment $(X_n)_{n\ge0}$, a set
$A\subseteq\mathbb Z^d$, and $y\in\mathbb Z^d$, we write
\begin{equation}\label{hitting-time-notation}
 H_A:=\inf\{n\ge0:X_n\in A\},\qquad
 H_y:=H_{\{y\}}.
\end{equation}
Also, for any subset $A\subset\mathbb Z^d$, we define the first exit time
of the random walk from $A$ as
\begin{equation}\label{exit-time-notation}
 T_A:=\inf\{n\ge0:X_n\notin A\},
\end{equation}
with the convention {that} $T_{\mathbb Z^d}=\infty$.
Furthermore, for $\lambda\ge0$, $y\in\mathbb Z^d$ and
$V\subseteq\mathbb Z^d$, put
\begin{equation*}
L_*:=e^{-I_q(0)}
\end{equation*}
and define
\begin{equation}\label{z-hitting-notation}
\begin{gathered}
Z^V_{\lambda,y}(\omega)
:=E_{0,\omega}\bigl[L_*^{-H_y}e^{-\lambda H_y};
\ H_y<T_V\bigr],\\
Z_{\lambda,y}(\omega):=Z^{\mathbb Z^d}_{\lambda,y}(\omega).
\end{gathered}
\end{equation}
For $z\in\mathbb Z^d$, the
subadditive ergodic theorem \cite{K68} gives the deterministic limits
\begin{equation}\label{lyapunov-exponent-definition}
\beta_\lambda(z)
=\lim_{m\to\infty}-\frac1m\log Z_{\lambda,mz}
=\lim_{m\to\infty}-\frac1m\mathbb E\log Z_{\lambda,mz},
\end{equation}
where the first convergence holds $\mathbb P$-almost surely and in
$L^1(\mathbb P)$. We call $\beta_\lambda$ the
\textit{quenched Lyapunov exponent} of the random walk in random environment. Homogeneity and continuity
extend it to a finite convex function on $\mathbb R^d$. For
$x\in\mathbb R^d$, $t\ge0$ and $0\le\lambda\le\delta$,
\begin{equation}\label{lyapunov-exponent-properties}
\begin{aligned}
\beta_\lambda(tx)&=t\beta_\lambda(x),\\
\beta_\lambda(x)&\le
\bigl(\lambda+\log(1/\kappa)-I_q(0)\bigr)|x|_1,\\
\beta_\lambda(x)&\le\beta_\delta(x),\\
\lim_{\lambda\downarrow0}\beta_\lambda(x)&=\beta_0(x).
\end{aligned}
\end{equation}
We  also have the following identity,

\begin{equation}\label{lyapunov-rate-representation}
I_q(x)=I_q(0)+
\sup_{\lambda\ge0}\{\beta_\lambda(x)-\lambda\},
\qquad |x|_1<1.
\end{equation}
This identity will be proven in Section \ref{subsec-variational-representation}.
These exponents and this identity will play an important role in the proofs of
Theorem~\ref{thm-nonflat-strict-inequality} in
Section~\ref{sec-strict-inequality} and of
Theorems~\ref{thm-annealed-clt-origin} and~\ref{lem-isotropic-origin}
in Section~\ref{sec-nonballistic}.

\par
\endgroup

In Section \ref{sec-backward-T-proof} we prove Theorem
\ref{thm-backward-T}$(i)$. In Section \ref{sec-flat-proof} we prove
Lemma \ref{lem-flat-common-tangent}, Theorem
\ref{thm-backward-T}$(ii)$, Theorem \ref{theorem2}, and Remark
\ref{prop-two-atom-direction}. Section \ref{sec-cone-proof} contains the proof of Theorem
\ref{thm-backward-T}$(iii)$. {In Section \ref{sec-strict-inequality} we prove Theorem \ref{thm-nonflat-strict-inequality}.} In Section \ref{sec-nonballistic}
we prove Theorem \ref{thm-annealed-clt-origin} and the
isotropic result in
Theorem \ref{lem-isotropic-origin}. Finally, in Section
\ref{sec-transience-implies-T} we prove Proposition \ref{prop-OAI-PM}
and deduce Corollary \ref{cor-transience-T}, which states that
directional transience implies condition $(T)$.

\endgroup

\medskip

\textbf{Further notations.}
\begin{enumerate}

  \item[-] For $x,y\in\mathbb Z^d$, {we define} the following nearest neighbor {path sets},

    \begin{equation}
\label{nnp2}
\Pi(x,y)=\cup_{n=1}^\infty \Pi_n(x,y)
\end{equation}
where

\begin{equation*}
  \Pi_n(x,y):=
\{\pi=(z_0,\ldots,z_n): {\rm for}\  |z_{i+1}-z_i|_1=1\ {\rm for}\ 0\le
i\le n-1\},
\end{equation*}
and

\begin{equation}
  \label{nnp}
  \Pi(x):=\cup_{y\in\mathbb Z^d}\Pi(x,y).
\end{equation}

\item[-] Given a probability measure \(\mathbb P\) defined on
  \((\Omega,\mathcal F)\), where \(\Omega\) is the space of
  environments and $\mathcal F$ is the $\sigma$-algebra generated by
  the product topology, and a set \(A\subseteq\mathbb Z^d\), we define
  \(\mathbb P^A\) as the restriction of \(\mathbb P\) to
  \(\Omega_A=\mathcal P^A\).

\item[-] Given a random walk in a random environment with law $\mathbb
  P$, whenever the quenched or the annealed large deviation rate
  functions
  are defined, we will also denote them by $I_q^{\mathbb P}=I_q$
  and $I_a^{\mathbb P}=I_a$.

  \end{enumerate}

  \medskip
\section{Nestling case: proof of Theorem
    \ref{thm-backward-T} \texorpdfstring{$(i)$}{(i)}}
\label{sec-backward-T-proof}

Here we present the proof of part $(i)$ of Theorem \ref{thm-backward-T}.
We first prove the strict positivity of the directional derivatives in
every direction different from
$\{\widehat v\}$.  Fix $u\in\mathbb S^{d-1}\setminus\{\widehat v\}$. Then there exists a unit vector
$\ell\in\mathbb S^{d-1}$ such that
\[
 \ell\cdot v>0,
 \qquad
 \ell\cdot u<0.
\]
By the first inequality, we know that the walk is directionally
transient in direction $l$. By Corollary \ref{cor-transience-T} of Section \ref{sec-transience-implies-T},
condition $(T)$ holds in direction $l$.
Let $\tau_1$ denote the first regeneration time in direction $\ell$.
Condition
$(T)$ implies that there exists ${C_2}={C_2}(\ell)>0$ such that (see, for example, \cite{S01,PZ09})
\begin{equation}
  \label{T-exp-excursion}
  E_0\left[\exp\left\{{C_2}
  \sup_{0\le k\le\tau_1}|X_k|\right\}\right]<\infty;
\end{equation}
Put
\[
 M:=\sup_{0\le k\le\tau_1}|X_k|,
\]
and fix $0<\lambda<{C_2}$.  We claim that
\begin{equation}
  \label{uniform-backward-mgf}
  \sup_{n\ge0}E_0\big[e^{-\lambda\ell\cdot X_n}\big]<\infty.
\end{equation}
On the event $\{X_n\cdot\ell\ge0\}$, the exponential in
\eqref{uniform-backward-mgf} is at most one.  On the other hand, by
the definition of the first regeneration time,
\[
 X_m\cdot\ell\ge X_{\tau_1}\cdot\ell>0,
 \qquad {\rm for\ }m\ge\tau_1.
\]
Therefore, $X_n\cdot\ell<0$ implies that  $n<\tau_1$,
and on this event
\[
 -\ell\cdot X_n\le |X_n|\le M.
\]
It follows from \eqref{T-exp-excursion} that
\[
 E_0\big[e^{-\lambda\ell\cdot X_n}\big]
 \le 1+E_0[e^{\lambda M}],
\]
uniformly in $n$, proving \eqref{uniform-backward-mgf}.
Let
\[
 \Lambda_a(\theta):=
 \lim_{n\to\infty}\frac1n
 \log E_0[e^{\theta\cdot X_n}].
\]
Since $X_n/n$ takes values in the compact set $\mathbb D$, the
annealed large deviation principle \cite{V03} and Varadhan's lemma \cite{V84} give
\begin{equation}
  \label{annealed-Legendre-dual}
  \Lambda_a(\theta)
  =\sup_{x\in\mathbb D}\{\theta\cdot x-I_a(x)\}.
\end{equation}
By \eqref{uniform-backward-mgf},
$\Lambda_a(-\lambda\ell)\le0$.  Since the environment is nestling or
{marginal nestling}, $I_a(0)=0$, and therefore
\eqref{annealed-Legendre-dual} gives
$\Lambda_a(-\lambda\ell)\ge0$.  Hence
\[
 \Lambda_a(-\lambda\ell)=0.
\]
Equivalently,
\[
 I_a(x)\ge-\lambda\ell\cdot x,
 \qquad x\in\mathbb D.
\]
Since $I_a\le I_q$, we also have $I_q(x)\ge
-\lambda l\cdot x$.  In particular,
\[
 -\lambda\ell\in\partial I_a(0)\cap\partial I_q(0).
\]
Therefore, for all sufficiently small
$r>0$,
\[
 I_a(ru)-I_a(0)\ge-r\lambda\ell\cdot u,
 \qquad
 I_q(ru)-I_q(0)\ge-r\lambda\ell\cdot u.
\]
Dividing by $r$ and letting $r\downarrow0$ yields
\[
 D_uI_a(0)\ge-\lambda\ell\cdot u>0,
 \qquad
 D_uI_q(0)\ge-\lambda\ell\cdot u>0,
\]
which proves the strict positivity assertion in part $(i)$.
Note that in the
nestling or {marginal nestling} case, the quenched and annealed rate
functions vanish on the segment $[0,v]$ (see \cite{V03}).  Hence,
 for
$u=\widehat v$, for all sufficiently
small $r>0$, $ I_a(r\widehat v)=I_q(r\widehat v)=0$ and hence
\[
 D_{\widehat v}I_a(0)=D_{\widehat v}I_q(0)=0.
\]
Together with the strict positivity proved above, this gives the
claimed directional-derivative dichotomy for every $\ell\in\mathbb S^{d-1}$ and the
existence
of a conical singularity at $0$ of both $I_q$ and $I_a$. This finishes
the proof of part $(i)$ of Theorem \ref{thm-backward-T}.

\begin{remark}
In the nestling and {marginal nestling} cases considered here, the
common zero segment $[0,v]$ prevents strict inequality throughout a
punctured neighborhood of the origin, despite the conical
singularities of both rate functions.
\end{remark}

\medskip

\section{Non-nestling flat case: proof of
  Theorem \ref{thm-backward-T} \texorpdfstring{$(ii)$}{(ii)} and
  Theorem \ref{theorem2}
}
\label{sec-flat-proof}

{
We begin in Section \ref{subsec-flat-geometric} by stating and proving
Lemma \ref{lem-flat-common-tangent}, which will be needed for
Theorem \ref{theorem2}.}
{
{
  In Section \ref{subsec-tangent-law},
we show that, under condition (RI), a suitable
exponential tilt of the original walk satisfies condition $(T)$.
In Lemma \ref{lem-affine-conjugacy}, we prove that the quenched and
annealed rate functions of $\mathbb P$ are obtained from the
corresponding rate functions of marginal nestling random walks through
an affine transformation.}
}
At the end of Section \ref{subsec-tangent-law}, we prove Theorem
\ref{thm-backward-T}$(ii)$ using Lemmas \ref{lem-relative-interior}
and \ref{lem-affine-conjugacy} and Theorem
\ref{thm-backward-T}$(i)$.
In Section \ref{subsec-proof-theorem23-i}, we prove Theorem
\ref{theorem2}$(i)$. Using Lemma \ref{lem-affine-conjugacy}, we show
that $I_a$ is affine on the segments $[0,\xi]$, where $\xi$ varies
over a smooth $(d-1)$-dimensional surface containing the tangent
velocity $w$. In Section \ref{subsec-proof-theorem23-ii}, we use
Yilmaz's equality result \cite{Y11}, together with Lemma
\ref{lem-affine-conjugacy}, to prove Theorem \ref{theorem2}$(ii)$:
for $d\ge4$, the quenched and annealed rate functions coincide
and are affine on segments whose endpoints also form a smooth
$(d-1)$-dimensional surface containing $w$. Finally, in Section
\ref{subsec-proof-theorem23-iii}, we prove Theorem
\ref{theorem2}$(iii)$ in every dimension $d\ge2$.
By Lemma~\ref{lem-relative-interior}$(ii)$--$(iii)$, the
exponentially tilted law is marginal nestling, and the corresponding
walk satisfies condition $(T)$ with nonzero velocity $w$. Its
quenched and annealed rate functions vanish on $[0,w]$ \cite{V03},
and the identities \eqref{affine-conjugacy} of
Lemma~\ref{lem-affine-conjugacy} therefore give the equality of
$I_q$ and $I_a$ on this segment.

Except for the preliminary lemma, which is stated in its
natural generality, we work under the hypotheses of Theorem
\ref{theorem2}. Fix $p^*\in\mathcal R_{\mathbb P}$ and let $\theta_*$ be the
slope of the hyperplane $\mathbb H_0$ tangent to $J_{p^*}$ at $0$
{(see \eqref{jotp} for the definition of $J_p$)}.
Since $p^*$ is a point of realization of the minimum in
\eqref{origin-variational},
we have that $J_{p^*}(0)=I_q(0)=I_a(0)$, and hence $\mathbb H_0$
coincides with the graph of the function
\[
  H_0(y)=I_q(0)+\theta_*\cdot y.
\]

\subsection{\texorpdfstring{{Characterization of flat laws}}{Characterization of flat laws}}
\label{subsec-flat-geometric}

\begingroup
 \begin{lemma}
  \label{lem-flat-common-tangent}
  Consider a uniformly elliptic i.i.d. law $\mathbb P$. Thenm the
  following are satisfied.

  \begin{itemize}

    \item[(i)] The following
  conditions are equivalent.

  \begin{itemize}
  \item[$(a)$] The law $\mathbb P$ is flat.
  \item[$(b)$] For some $p^*\in\mathcal R_{\mathbb P}$, if $\mathbb H_0$
  denotes the hyperplane tangent to $J_{p^*}$ at $0$, then
  $\mathbb H_0$ is tangent to $J_p$ for every
  $p\in\mathcal K_{\mathbb P}$.
\end{itemize}

\item[(ii)] If any of the equivalent conditions of $(i)$ is satisfied,
  we have that part $(ii)$ is true for every
  $p^*\in\mathcal R_{\mathbb P}$, and the slope $\theta_*$ and the
  hyperplane $\mathbb H_0$ do not depend on the choice of the
  realizer.

  \item[(iii)] If any of the equivalent conditions of $(i)$ is satisfied,
$p\in\mathcal K_{\mathbb P}$ and $y\in\mathbb R^d$,
\begin{equation*}
J_p(y)\ge I_q(0)+\theta_*\cdot y.
\end{equation*}

\end{itemize}
 \end{lemma}
\endgroup

\smallskip

Before proving this lemma we introduce some notation. For a homogeneous environment $p$ with positive transition
probabilities, set
\begin{equation}
  \label{lambdap}
 \Lambda_p(\theta)=\sum_{e\in U}p(e)e^{\theta\cdot e}.
\end{equation}

\begingroup
\begin{proof}

\noindent {\it Step 1. Proof of part $(i)$.}
We first prove that {$(a)$ implies $(b)$}.
{
The rate function $J_p$ defined in \eqref{jotp} can be written,
using \eqref{lambdap}, as}
\begin{equation}
 \label{legendre-Jp}
 J_p(x)=\sup_{\theta\in\mathbb R^d}
 \{\theta\cdot x-{\log\Lambda_p(\theta)}\}.
\end{equation}
The Hessian ${\nabla^2\log\Lambda_p(\theta)}$
is the covariance matrix
of a random vector $Z$ taking each value $e\in U$ with probability

$$
P(Z=e)=\frac{p(e)e^{\theta\cdot e}}{\Lambda_p(\theta)}.
$$
This matrix $A:={\nabla^2\log\Lambda_p(\theta)}$ is positive definite
 because, by uniform ellipticity,
all the vectors $\pm e_i$, $1\le i\le d$, have strictly positive
probabilities under the tilted distribution, and these vectors
are not contained in any proper affine hyperplane of $\mathbb R^d$.
Indeed, if the covariance matrix were not positive definite, there
would exist a nonzero vector $v\in\mathbb R^d$ such that
$\operatorname{Var}(v\cdot Z)=0$. This would imply that $v\cdot Z$
is constant almost surely, and hence that all the vectors
$\pm e_i$ belong to an affine hyperplane of the form
$\{x\in\mathbb R^d:v\cdot x=c\}$. But this is impossible, since
the presence of both $e_i$ and $-e_i$ forces $v_i=0$ for every
$i$, contradicting $v\ne0$.

 Also, for $|x|_1<1$,
\[
 {\log\Lambda_p(\theta)}-\theta\cdot x
 \ge (1-|x|_1)|\theta|_\infty+\log\kappa.
\]
Consequently the supremum in \eqref{legendre-Jp} is attained at a
unique point $\theta(x)$ satisfying the equation
\begin{equation}
 \label{duality-first-order}
 x={\nabla\log\Lambda_p(\theta(x))}.
\end{equation}
The inverse function theorem shows that $\theta(x)$ is continuously differentiable
on ${B_1(0,1)}$
and, in particular, $J_p$ is differentiable on ${B_1(0,1)}$ and
$\nabla J_p(x)=\theta(x)$.

We now prove the equivalence stated in
Lemma \ref{lem-flat-common-tangent}.
We first assume that \(\mathbb P\) is flat and choose
\(p^\circ\in\mathcal K_{\mathbb P}\) such that the hyperplane tangent
to the level surface of \(F\) at \(p^\circ\) contains \(\mathcal
K_{\mathbb P}\). We show that the hyperplane tangent to
\(J_{p^\circ}\) at the origin is also tangent to \(J_p\) for every
\(p\in\mathcal K_{\mathbb P}\). We then prove the converse and show
that the common tangent hyperplane does not depend on the choice of
the point of realization.
So, since \(\mathbb P\) is flat, there exists \(p^\circ\in\mathcal K_{\mathbb P}\) such that the hyperplane tangent to the level surface of \(F\) at \(p^\circ\) contains \(\mathcal K_{\mathbb P}\).
  By concavity of $F$,
\eqref{flat-tangency} implies that $p^\circ\in\mathcal R_{\mathbb P}$.
Let $\widehat\theta$ minimize $\Lambda_{p^\circ}$. The minimum exists by the preceding
coercivity estimate. At $x=0$, \eqref{legendre-Jp} gives
\[
 J_{p^\circ}(0)=-\log\Lambda_{p^\circ}(\widehat\theta).
\]
For every $y$, the same variational formula implies
\[
 J_{p^\circ}(y)\ge
 J_{p^\circ}(0)+\widehat\theta\cdot y.
\]
Thus $\widehat\theta$ is a supporting slope at $0$, and by
differentiability it is the slope of the tangent hyperplane to
$J_{p^\circ}$ there. Its minimizing property gives
\[
 p_i^\circ e^{\widehat\theta_i}
 =q_i^\circ e^{-\widehat\theta_i},
 \qquad
 e^{\widehat\theta_i}=\sqrt{\frac{q_i^\circ}{p_i^\circ}}.
\]
It follows that
\begin{equation}
  \label{fpo}
 \nabla F(p^\circ)=\frac12
 (e^{\widehat\theta_1},e^{-\widehat\theta_1},\ldots,
  e^{\widehat\theta_d},e^{-\widehat\theta_d}).
\end{equation}
Recall that
\[
\Lambda_p(\widehat\theta)
=
\sum_{i=1}^d
\left(p_i e^{\widehat\theta_i}
+q_i e^{-\widehat\theta_i}\right).
\]
Using the expression for $\nabla F(p^\circ)$, we obtain
\begin{align*}
2\nabla F(p^\circ)\cdot(p-p^\circ)
&=
\sum_{i=1}^d
\left[
(p_i-p_i^\circ)e^{\widehat\theta_i}
+(q_i-q_i^\circ)e^{-\widehat\theta_i}
\right]\\
&=\Lambda_p(\widehat\theta)
-\Lambda_{p^\circ}(\widehat\theta).
\end{align*}
Since flatness implies
\[
\nabla F(p^\circ)\cdot(p-p^\circ)=0,
\qquad p\in\mathcal K_{\mathbb P},
\]
we conclude that
\[
\Lambda_p(\widehat\theta)
=\Lambda_{p^\circ}(\widehat\theta),
\qquad p\in\mathcal K_{\mathbb P}.
\]
For any $p^*\in\mathcal R_{\mathbb P}$,
\[
 \min_\theta\Lambda_{p^*}(\theta)=2F(p^*)
 =2F(p^\circ)=\Lambda_{p^*}(\widehat\theta).
\]
Hence $\widehat\theta$ is also the unique minimizing parameter for
$p^*$. The preceding supporting-plane argument at $0$ then shows
that $\widehat\theta=\theta_*$. In particular the chosen slope
and plane do not depend on the realizer, and
\begin{equation*}
 \Lambda_p(\theta_*)=\Lambda_{p^*}(\theta_*)=L_*
 \qquad(p\in\mathcal K_{\mathbb P}).
\end{equation*}
The coordinate identities for the chosen $p^*$ are
\begin{equation}
 \label{tilt-coordinate-identities}
 e^{\theta_{*,i}}=\sqrt{\frac{q_i^*}{p_i^*}},
 \qquad e^{-\theta_{*,i}}=\sqrt{\frac{p_i^*}{q_i^*}}.
\end{equation}
Moreover, since $p^*\in\mathcal R_{\mathbb P}$,
\eqref{origin-variational} gives
\begin{equation}
 \label{Iq0L}
 I_q(0)=I_a(0)=J_{p^*}(0)=-\log L_*.
\end{equation}
We now determine the points at which the hyperplane
$H_0(y)=I_q(0)+\hat\theta\cdot y$  is tangent to $J_p$. For
$|x|_1<1$,
\[
 J_p(x)=\theta(x)\cdot x-{\log\Lambda_p(\theta(x))}.
\]
Using the local differentiability already established and the
chain rule,
\begin{align*}
 \frac{\partial J_p}{\partial x_j}(x)
 &=\frac{\partial\theta(x)}{\partial x_j}\cdot x
   +\theta_j(x)
   -{\nabla\log\Lambda_p(\theta(x))}\cdot
       \frac{\partial\theta(x)}{\partial x_j}\\
 &=\theta_j(x),
\end{align*}
where the first and third terms cancel by
\eqref{duality-first-order}. Hence
\begin{equation*}
 \nabla J_p(x)=\theta(x).
\end{equation*}
Set
\begin{equation}
 \label{def-contact-point}
 x_p:={\nabla\log\Lambda_p(\theta_*)}
 =\frac1{L_*}\sum_{e\in U}e\,p(e)e^{\theta_*\cdot e}.
\end{equation}
This vector is a strictly positive convex combination of all the
vectors $\pm e_i$, and hence $|x_p|_1<1$.
Since $x_p={\nabla\log\Lambda_p(\theta_*)}$, the unique maximizer
in the variational formula \eqref{legendre-Jp}, with $x=x_p$,
is $\theta_*$. Consequently
\[
 \nabla J_p(x_p)=\theta_*,\qquad
 J_p(x_p)=\theta_*\cdot x_p-\log L_*
         =I_q(0)+\theta_*\cdot x_p.
\]
In particular $x_{p^*}=0$, and the tangent plane at $x_p$ is
\[
 y\longmapsto J_p(x_p)+\theta_*\cdot(y-x_p)
              =I_q(0)+\theta_*\cdot y.
\]
Thus $\mathbb H_0$ is tangent to every $J_p$ at the point $x_p$,
and the preceding argument proves that its slope and intercept
are independent of the chosen realizer. {This proves $(a)\Rightarrow(b)$.}

We next show that {$(b)$ implies $(a)$}. So assume {$(b)$} holds for some
$p^*\in\mathcal R_{\mathbb P}$, and let $\theta_*$ be the slope of
$\mathbb H_0$. Since $\mathbb H_0$ is tangent to $J_{p^*}$ at $0$,
$\theta_*$ is the maximizing dual parameter in the Legendre formula
for $J_{p^*}(0)$, and hence it minimizes $\Lambda_{p^*}$.
For any $p\in\mathcal K_{\mathbb P}$, let $x_p$ be a point where
$J_p$ is tangent to the same hyperplane.
Since \(\nabla J_p(x_p)=\theta_*\), the Legendre transform gives

\[
 J_p(x_p)-\theta_*\cdot x_p=-\log\Lambda_p(\theta_*).
\]
Since $\mathbb H_0$ is tangent to $J_{p^*}$ at the origin,
its equation is
\[
{H_0}(y)=J_{p^*}(0)+\theta_*\cdot y.
\]
Hence
\[
 -\log\Lambda_p(\theta_*)=J_{p^*}(0)
 =-\log\Lambda_{p^*}(\theta_*).
\]
Thus $\Lambda_p(\theta_*)=\Lambda_{p^*}(\theta_*)$ for every
$p\in\mathcal K_{\mathbb P}$. On the other hand, in analogy with
(\ref{fpo}), we have that
\[
 \nabla F(p^*)=\frac12
 (e^{\theta_{*,1}},e^{-\theta_{*,1}},\ldots,
  e^{\theta_{*,d}},e^{-\theta_{*,d}}).
\]
Consequently,
\[
 \nabla F(p^*)\cdot(p-p^*)
 =\frac12\big(\Lambda_p(\theta_*)
                 -\Lambda_{p^*}(\theta_*)\big)=0
 \qquad(p\in\mathcal K_{\mathbb P}).
\]
Hence $\mathbb P$ is flat, and the hyperplane tangent to the level
surface of $F$ at $p^*$ contains $\mathcal K_{\mathbb P}$, proving
part $(i)$.

\smallskip

\noindent {\it Step 2. Proof of part $(ii)$.}
{
The proof of $(a)\Rightarrow(b)$ in Step 1 shows that $\theta_*$
and $\mathbb H_0$ do not depend on the choice of
$p^*\in\mathcal R_{\mathbb P}$, and that $(b)$ holds for every
such $p^*$. This proves part $(ii)$.
}

\smallskip

\noindent {\it Step 3. Proof of part $(iii)$.}
We finally establish the inequality

$$
J_p(y)\ge I_q(0)+\theta_*\cdot y.
$$
Fix $p\in\mathcal K_{\mathbb P}$. The calculation in the proof of
part $(i)$ gives
\[
 \Lambda_p(\theta_*)=L_*,\qquad
 J_{p^*}(0)=-\log L_*.
\]
Since $p^*\in\mathcal R_{\mathbb P}$,
\eqref{origin-variational} gives
\[
 I_q(0)=I_a(0)=J_{p^*}(0)=-\log L_*.
\]
For every $y\in\mathbb R^d$, evaluate the homogeneous Legendre
transform at the fixed parameter $\theta_*$ to obtain
\begin{align*}
 J_p(y)
 &=\sup_{\theta\in\mathbb R^d}
       \{\theta\cdot y-\log\Lambda_p(\theta)\}\\
 &\ge\theta_*\cdot y-\log\Lambda_p(\theta_*)\\
 &=I_q(0)+\theta_*\cdot y.
\end{align*}
This argument does not require the supremum to be attained at $y$,
so it also proves the inequality at boundary points of $\mathbb D$. Outside that domain $J_p(y)=+\infty$, and the inequality
is immediate.
\par
\end{proof}
\endgroup

\smallskip

\subsection{The tangent law and affine conjugacy}
\label{subsec-tangent-law}

\begingroup
\begin{definition*}[Tangent environment law]
Let $\mathbb P$ be a uniformly elliptic flat i.i.d. law. {
Choose $p^*\in\mathcal R_{\mathbb P}$ and set
$\theta_*:=\nabla J_{p^*}(0)$ and $L_*:=e^{-I_q(0)}$.
{Here $J_p$ is defined in \eqref{jotp}.}
Lemma \ref{lem-flat-common-tangent}, stated and proved in Section
\ref{subsec-flat-geometric}, shows that $\theta_*$ is independent
of the chosen $p^*$ and that}
\[
 \sum_{e\in U}p(e)e^{\theta_*\cdot e}=L_*
 \qquad\text{for every }p\in\mathcal K_{\mathbb P}.
\]
Thus, for each $p\in\mathcal K_{\mathbb P}$, the numbers
\[
 p_{\theta_*}(e):=\frac{p(e)e^{\theta_*\cdot e}}{L_*},
 \qquad e\in U,
\]
are positive and sum to one. For $\mathbb P$-almost every environment
$\omega$, define
\begin{equation}
 \label{tangent-env-proof}
 \widehat\omega(x,e):=
 \frac{e^{\theta_*\cdot e}\omega(x,e)}{L_*},
 \qquad x\in\mathbb Z^d,\quad e\in U.
\end{equation}
The law of $\widehat\omega$ under $\mathbb P$ is denoted by $\mathbb T$
and is called the {\it tangent environment law}. We denote its
quenched and annealed rate functions by $\widehat I_q$ and
$\widehat I_a$, respectively.
\end{definition*}
\endgroup

{
In Lemma \ref{lem-relative-interior} below, we prove that condition
{\rm (RI)} implies that $\mathbb T$ is uniformly elliptic, i.i.d.
and {marginal nestling}, and that the tangent walk satisfies condition
$(T)$ and has a deterministic nonzero limiting velocity. In Lemma
\ref{lem-affine-conjugacy}, we prove the identities
\eqref{main-affine-conjugacy}, showing that $I_q$ and $I_a$ differ
from $\widehat I_q$ and $\widehat I_a$, respectively, by an affine
function. These two lemmas give the properties of the tangent law
and its rate functions needed to prove parts $(i)$, $(ii)$ and $(iii)$
of Theorem \ref{theorem2}.}

We reproduce now the statement of Theorem  11.6, page 100, of
Rockafellar \cite{Rock70}, which will be used in the proof of Lemma
\ref{lem-relative-interior}.

\smallskip

\begin{theorem}[Rockafellar's supporting-hyperplane theorem]
  \label{rsht}
Let $D\subseteq C\subseteq\mathbb R^n$ be convex sets, with
$D\neq\varnothing$. Then
\[
D\cap\operatorname{ri}C=\varnothing
\]
if and only if there exists a hyperplane $H$ containing $D$ such
that $C$ is contained in one of the closed half-spaces determined
by $H$, but $C$ is not entirely contained in $H$.
\end{theorem}

\smallskip

Let $x_p$ be as in \eqref{def-contact-point}, and set
\begin{equation}
 \label{def-affine-drift-map}
 A(p):=x_p,\qquad p\in\mathcal K_{\mathbb P},
 \qquad C:=A(\mathcal K_{\mathbb P}).
\end{equation}
By \eqref{def-contact-point}, $A$ is affine and $A(p^*)=0$, so
$0\in C$. The vector $A(p)$ is the drift of the homogeneous walk
with transition probabilities $p_{\theta_*}$. Lemma
\ref{lem-relative-interior} below
expresses condition {\rm (RI)} in terms of these drifts and proves
that it implies condition $(T)$ for the tangent walk.

All relative interiors in the next lemma are taken in the respective
affine hulls.

\begin{lemma}[Relative-interior criterion]
  \label{lem-relative-interior} Consider a random walk
  in an i.i.d. uniformly elliptic random environment with
  law $\mathbb P$. Assume that $\mathbb P$ is non-nestling.
  Then the following are satisfied.

  \begin{itemize}

  \item[$(i)$] Assume that $\mathbb P$ is flat.
    Then, the following are equivalent.

    \begin{itemize}
      \item[$(a)$] Condition {\rm (RI)} is
        satisfied.

        \item[$(b)$] There is an $\ell\in\mathbb S^{d-1}$ such that
 \begin{equation}
  \label{derived-directional-condition}
  x_p\cdot\ell\ge0\quad(p\in\mathcal S_{\mathbb P}),
  \qquad
  \mathbb P(x_{\omega(0)}\cdot\ell>0)>0.
\end{equation}

\end{itemize}

\item[$(ii)$]  If the equivalent conditions of part $(i)$ hold, the tangent law $\mathbb T$
 is i.i.d., uniformly elliptic and {marginal nestling}.

 \item[$(iii)$] If the equivalent conditions of part $(i)$ hold, the tangent
 walk satisfies condition $(T)$ in direction $\ell$ and has a
 deterministic limiting velocity $w$ such that $w\cdot\ell>0$.
\end{itemize}

\end{lemma}

\begin{proof} {\it  Proof of part $(i)$. $(a)$ implies $(b)$.}
{Recall the definition of $\Lambda_p$ in \eqref{lambdap}.}
For every $p\in\mathcal K_{\mathbb P}$,
\[
 2F(p)=\min_{\theta}\Lambda_p(\theta)
 \le\Lambda_p(\theta_*)=L_*=2F(p^*).
\]
Equality holds exactly when $p\in\mathcal R_{\mathbb P}$
 (see
(\ref{def-realizers}) for the definition of the set of realizers $\mathcal R_{\mathbb P}$).
It also holds exactly when $\theta_*$ minimizes $\Lambda_p$,
or equivalently when $\nabla\Lambda_p(\theta_*)=0$. Thus
\begin{equation}
 \label{realizers-zero-fiber}
 \mathcal R_{\mathbb P}
 =\{p\in\mathcal K_{\mathbb P}:A(p)=0\}.
\end{equation}
We use the finite-dimensional identity
\begin{equation}
 \label{affine-relative-interior}
 A(\ri\mathcal K_{\mathbb P})=\ri C.
\end{equation}
See Rockafellar \cite[Theorem~6.6, p.~48]{Rock70}.
Equations \eqref{realizers-zero-fiber} and
\eqref{affine-relative-interior} imply
\begin{equation}
 \label{RI-image-equivalence}
 \mathcal R_{\mathbb P}\cap\ri\mathcal K_{\mathbb P}
 =\varnothing
 \quad\Longleftrightarrow\quad 0\notin\ri C.
\end{equation}
Suppose this condition holds. Since $C$ is compact and convex
and contains $0$, the supporting-hyperplane theorem, Theorem \ref{rsht}, gives a nonzero vector
 $\ell\in\mathbb R^d$ such that
 \begin{equation}
   \label{cv}
 z\cdot\ell\ge0\quad(z\in C),
 \qquad z\cdot\ell>0\quad\hbox{for some }z\in C.
\end{equation}
Since $\mathcal K_{\mathbb P}$ is the convex hull of $\mathcal{S}_{\mathbb P}$
and $A$ is affine, $C=A(\mathcal K_{\mathbb P})$ is the convex hull
of the set $A(\mathcal{S}_{\mathbb P})$ and hence
by (\ref{cv}) there
is $p\in\mathcal S_{\mathbb P}$ with $A(p)\cdot\ell>0$.
Continuity of $A$ and the definition of support imply that this
strict inequality holds with positive probability. This proves $(b)$.

\smallskip

\noindent {\it Proof of part $(i)$. $(b)$ implies $(a)$.}
Part $(b)$ implies that there exists a nonzero vector $\ell$
such that
\[
z\cdot\ell\ge0\qquad\text{for every }z\in C,
\]
and such that equality holds at $z=0$. Moreover, the inequality is
strict for at least one point of $C$. Thus $C$ is contained in one
of the closed half-spaces determined by the hyperplane
\[
\{z:z\cdot\ell=0\},
\]
while $C$ is not contained entirely in that hyperplane. Therefore
$0$ lies on the relative boundary of $C$, and hence
\[
0\notin\operatorname{ri}C.
\]

\smallskip

  \noindent {\it Proof of part $(ii)$.}
Assume now that condition {\rm (RI)} holds, and choose $\ell$ as in
\eqref{derived-directional-condition}. We prove the assertions about
the tangent law.
For later use, define
\begin{equation*}
 G_{p^*}(p)_i=
 \sqrt{\frac{q_i^*}{p_i^*}}p_i-
 \sqrt{\frac{p_i^*}{q_i^*}}q_i.
\end{equation*}
By \eqref{tilt-coordinate-identities}, $G_{p^*}(p)=L_*A(p)$.
It is immediate that the tangent law is i.i.d. and uniformly elliptic
with a valid ellipticity
constant

\begin{equation}
  \label{kappa}
  \widehat\kappa=\kappa e^{-|\theta_*|_\infty}/L_*.
  \end{equation}
If $d(\eta):=\sum_{e\in U}e\,\eta(0,e)$, then
\begin{equation}
 \label{G-drift-relation}
 d(\widehat\omega)=A(\omega(0))
                  =L_*^{-1}G_{p^*}(\omega(0)).
                \end{equation}
                Since $\mathbb T$ is the law of the transformed environment
$\widehat\omega$ when $\omega$ has law $\mathbb P$, any almost-sure
statement about $\widehat\omega$ under $\mathbb P$ becomes the
corresponding almost-sure statement about a generic environment
$\eta$ under $\mathbb T$. By \eqref{def-affine-drift-map}
and \eqref{G-drift-relation},
\[
d(\widehat\omega)=x_{\omega(0)}.
\]
Equation \eqref{derived-directional-condition} gives
$x_{\omega(0)}\cdot\ell\ge0$, $\mathbb P$-almost surely, and gives
strict inequality with positive $\mathbb P$-probability. Therefore
\[
d(\eta)\cdot\ell\ge0\quad\mathbb T\text{-a.s.},
\qquad
\mathbb T(d(\eta)\cdot\ell>0)>0.
\]
Since
$A(p^*)=0$ and
\[
C=A(\mathcal K_{\mathbb P})
\]
by \eqref{def-affine-drift-map}, the origin belongs to the drift hull
of the tangent law. By \eqref{RI-image-equivalence}, it lies on the
relative boundary of this hull. Thus the tangent law is {marginal
nestling}. This completes the proof of part $(ii)$.

\smallskip

\noindent {\it Proof of part $(iii)$.}
By \eqref{derived-directional-condition} and
\eqref{G-drift-relation},
\[
d(\eta)\cdot\ell\ge0\quad\mathbb T\hbox{-a.s.},
\qquad
\mathbb T\bigl(d(\eta)\cdot\ell>0\bigr)>0.
\]
The sufficient criterion in
\cite[Remark~2.5$(ii)$, equation~(2.55)]{S01}, with ellipticity constant
$\widehat\kappa$, therefore implies Kalikow's condition. By
\cite[equations~(2.56)--(2.57)]{S01}, the tangent walk satisfies
condition $(T)$ in direction $\ell$. Consequently there exists a
deterministic velocity $w\neq0$, with $w\cdot\ell>0$, such that
\begin{equation}
 \label{tangent-lln}
 \frac{X_n}{n}\longrightarrow w
 \qquad P_{0,\widehat\omega}\hbox{-a.s.},
\end{equation}
for $\mathbb P$-almost every original environment $\omega$.

\end{proof}

\smallskip
{
The following lemma gives the relation between the rate functions
of the original and tangent laws.}

\smallskip

\begin{lemma}[Affine conjugacy]
 \label{lem-affine-conjugacy}
 For every $x\in\mathbb D$,
 \begin{equation}
  \label{affine-conjugacy}
  I_q(x)=\widehat I_q(x)+\theta_*\cdot x-\log L_*,
  \qquad
  I_a(x)=\widehat I_a(x)+\theta_*\cdot x-\log L_*.
 \end{equation}
 Equivalently, by \eqref{Iq0L},
 \begingroup
 \begin{equation}
  \label{main-affine-conjugacy}
  I_q(x)=I_q(0)+\theta_*\cdot x+\widehat I_q(x),
  \qquad
  I_a(x)=I_a(0)+\theta_*\cdot x+\widehat I_a(x).
 \end{equation}
 \endgroup
\end{lemma}

\begin{proof}

  For every nearest-neighbor path $\pi=(x_0=0,\ldots,x_n)\in\Pi_n(0)$
  (see
  (\ref{nnp}) for the definition of the set of nearest neighbor paths
  of length $n$ starting from a given point), \eqref{tangent-env-proof} and the constancy of $L_*$ give
\begin{equation}
 \label{pathwise-change-measure}
 P_{0,\omega}(\pi)
 =
 L_*^n e^{-\theta_*\cdot x_n}
 P_{0,\widehat\omega}(\pi).
\end{equation}
Fix $x\in\mathbb D^\circ$ and $\delta>0$. Summing
\eqref{pathwise-change-measure} over all paths whose endpoint satisfies
$X_n/n\in {B_2(x,\delta)}$ gives
\[
e^{n(\log L_*-\theta_*\cdot x-|\theta_*|\delta)}
P_{0,\widehat\omega}
\left(\frac{X_n}{n}\in {B_2(x,\delta)}\right)
\le
P_{0,\omega}
\left(\frac{X_n}{n}\in {B_2(x,\delta)}\right),
\]
while
\[
P_{0,\omega}
\left(\frac{X_n}{n}\in {B_2(x,\delta)}\right)
\le
e^{n(\log L_*-\theta_*\cdot x+|\theta_*|\delta)}
P_{0,\widehat\omega}
\left(\frac{X_n}{n}\in {B_2(x,\delta)}\right).
\]
By Varadhan's quenched large deviation principle
\cite{V03}, the corresponding upper and lower bounds are expressed in
terms of the infima of $I_q$ and $\widehat I_q$ over
${B_2(x,\delta)}$ and ${\overline{B_2(x,\delta)}}$. Moreover, these rate
functions are continuous on $\mathbb D^\circ$ \cite{V03}. Hence,
letting first $n\to\infty$ and then $\delta\downarrow0$, we obtain
\[
-I_q(x)
=
\log L_*-\theta_*\cdot x-\widehat I_q(x),
\]
and therefore
\[
I_q(x)
=
\widehat I_q(x)+\theta_*\cdot x-\log L_*.
\]

Averaging \eqref{pathwise-change-measure} over $\mathbb P$ gives the
same two-sided comparison between the annealed probabilities of the
original walk and those of the tangent walk. Applying Varadhan's
annealed large deviation principle and using the continuity of
$I_a$ and $\widehat I_a$ on $\mathbb D^\circ$ \cite{V03}, exactly the
same argument gives
\[
I_a(x)
=
\widehat I_a(x)+\theta_*\cdot x-\log L_*.
\]
Thus, for every $x\in\mathbb D^\circ$,
\[
I_q(x)=\widehat I_q(x)+\theta_*\cdot x-\log L_*,
\qquad
I_a(x)=\widehat I_a(x)+\theta_*\cdot x-\log L_*.
\]
\end{proof}

Subtracting the two affine-conjugacy identities gives
\[
 I_q(x)-I_a(x)=\widehat I_q(x)-\widehat I_a(x),
 \qquad x\in\mathbb D^\circ.
\]
Thus equality or strict inequality between the rate functions of the
original walk is equivalent to the corresponding comparison for the
tangent walk. In particular, the common zero segment $[0,w]$ of the
tangent rate functions becomes a segment of equality and affinity
for the original rate functions.

\medskip
We conclude this subsection by proving Theorem \ref{thm-backward-T}$(ii)$.

\noindent {\it Proof of Theorem \ref{thm-backward-T}$(ii)$.}
The tangent law $\mathbb T$ is {marginal nestling} and satisfies
condition $(T)$.  Therefore Theorem \ref{thm-backward-T}$(i)$, proved in
Section \ref{sec-backward-T-proof}, applies to $\mathbb T$ and shows
that both $\widehat I_q$ and $\widehat I_a$ have a conical singularity
at the origin.  By Lemma \ref{lem-affine-conjugacy},
\[
 \partial I_q(0)=\theta_*+\partial\widehat I_q(0),
 \qquad
 \partial I_a(0)=\theta_*+\partial\widehat I_a(0).
\]
Translation by $\theta_*$ preserves nonempty interior of the
subdifferential.  Hence both $I_q$ and $I_a$ have a conical
singularity at $0$, proving part~$(ii)$ of Theorem
\ref{thm-backward-T}.
\medskip

\subsection{Proof of Theorem \ref{theorem2}\texorpdfstring{$(i)$}{(i)}}
\label{subsec-proof-theorem23-i}

By \cite[Theorem 7{$(c)$}$(i)$ and Remark 8]{Y10}, together with
\cite[Theorem 1.7]{PZ09}, the {marginal nestling} tangent law has a
smooth $(d-1)$-dimensional surface
$\widehat{\mathcal A}_a^b$ containing its limiting velocity $w$ such
that
\begin{equation*}
 \widehat I_a(t\xi)=t\widehat I_a(\xi),
 \qquad \xi\in\widehat{\mathcal A}_a^b,\quad 0\le t\le1.
\end{equation*}
Applying Lemma \ref{lem-affine-conjugacy} gives
\[
 I_a(t\xi)
 =-\log L_*+t\theta_*\cdot\xi+t\widehat I_a(\xi)
 =(1-t)I_a(0)+tI_a(\xi).
\]
Taking $\mathcal A_a^b:=\widehat{\mathcal A}_a^b$ proves part $(i)$.

\subsection{Proof of Theorem \ref{theorem2}\texorpdfstring{$(ii)$}{(ii)}}
\label{subsec-proof-theorem23-ii}

Assume $d\ge4$. By \cite[Theorem 5{$(b)$}]{Y11}, applied to the tangent
law, there exists a smooth $(d-1)$-dimensional surface
$\widehat{\mathcal A}_{q,a}^b$ containing $w$ such that, for every
$\xi\in\widehat{\mathcal A}_{q,a}^b$ and $0\le t\le1$,
\[
 \widehat I_q(t\xi)
 =t\widehat I_q(\xi)
 =t\widehat I_a(\xi)
 =\widehat I_a(t\xi).
\]
Using Lemma \ref{lem-affine-conjugacy} for both rate functions gives
\[
 I_q(t\xi)=I_a(t\xi)
 =(1-t)I_q(0)+tI_q(\xi).
\]
Thus $\mathcal A_{q,a}^b:=\widehat{\mathcal A}_{q,a}^b$ has the
properties stated in part $(ii)$.

\subsection{Proof of Theorem \ref{theorem2}\texorpdfstring{$(iii)$}{(iii)}}
\label{subsec-proof-theorem23-iii}

We prove part $(iii)$ directly in every dimension $d\ge2$, using the
vanishing of the tangent rate functions on the segment $[0,w]$.
By Lemma~\ref{lem-relative-interior}$(ii)$, the tangent law
$\mathbb T$ is {marginal nestling}. Moreover,
Lemma~\ref{lem-relative-interior}$(iii)$ establishes that the
tangent walk satisfies condition $(T)$, and
\eqref{tangent-lln} gives
\[
\frac{X_n}{n}\longrightarrow w
\qquad P_{0,\widehat\omega}\text{-a.s.},
\qquad w\cdot\ell>0,
\]
for $\mathbb P$-almost every original environment $\omega$.
In particular, $w\neq0$. The known description of the
zero sets of the quenched and annealed rate functions for
ballistic nestling random walks
(see \cite{V03} and also \cite{PZ09,Y10}) therefore gives
\begin{equation}
\label{tangent-zero-segment}
\widehat I_q(tw)=\widehat I_a(tw)=0,
\qquad 0\le t\le1.
\end{equation}
Applying \eqref{affine-conjugacy} of
Lemma~\ref{lem-affine-conjugacy} at $x=tw$, and using
\eqref{tangent-zero-segment} and \eqref{Iq0L}, we obtain
\[
I_q(tw)=I_a(tw)=I_q(0)+t\theta_*\cdot w,
\qquad 0\le t\le1.
\]
This proves \eqref{distinguished-affine-ray}, and hence
Theorem~\ref{theorem2}$(iii)$.

\smallskip

\begingroup
\section{Non-flat case: proof of Theorem \ref{thm-backward-T}\texorpdfstring{$(iii)$}{(iii)}}
\label{sec-cone-proof}
Throughout this section, we assume that the environment law is
non-nestling and non-flat. We first apply the exponential tilt
introduced in Section \ref{subsec-tangent-law} for the flat case. Here, the transformed
transition probabilities have sums at most one, and the missing mass
gives a killing probability. We then state a bound, linear in the
distance to the target, on the expected hitting time conditional on
reaching the target before being killed. From this bound, we deduce
that both rate functions are affine along every ray in a neighborhood
of the origin. The next three subsections establish the hitting-time
bound. Finally, we prove that both rate functions have a conical
singularity at the origin.

The use of conditional hitting times to prove radial affinity is
related to the one-dimensional argument of \cite{CGZ00,CGZ03}.
Sznitman \cite{S95} established conditional hitting-time estimates for
Brownian motion in a Poissonian potential. Kosygina and Mountford
\cite[Theorem~1.1 and Corollary~1.1]{KM12} established a linear bound
on the annealed conditional hitting time for simple random walk in an
i.i.d. nonnegative potential, and explained how it implies radial
affinity of the annealed rate function.
We adapt Sznitman
 \cite{S95}, using the annealed approach of Kosygina and
Mountford \cite[Section~2]{KM12}, to the random transition probabilities
and killing probabilities considered here.

In Section \ref{subsec-nonflat-preliminaries},
we apply the exponential tilt introduced in Section
\ref{subsec-tangent-law} for the flat case, which now gives a random
walk with killing. In Section \ref{subsec-nonflat-affinity}, we state
a bound, linear in the distance to the target, on the expected hitting
time conditional on reaching the target before being killed. We then
use this bound to prove that both the quenched and annealed rate
functions are affine along every ray in a neighborhood of the origin.
Section \ref{subsec-nonflat-occupation} contains the occupation
estimates needed for the proof of the hitting-time bound, which is
given in Section \ref{subsec-nonflat-quenched} for the quenched case
and in Section \ref{subsec-nonflat-annealed} for the annealed case.
Finally, in Section \ref{subsec-nonflat-cone-estimate}, we prove
exponential decay in the distance of the probability of reaching the
target before being killed, and deduce that both rate functions have
a conical singularity at the origin.

\newcommand{\Pp}{\mathbb P}
\newcommand{\Ee}{\mathbb E}
\newcommand{\one}{\mathbf 1}
\newcommand{\norm}[1]{\lVert #1\rVert_1}

\subsection{The exponential change of measure}
\label{subsec-nonflat-preliminaries}

Write $\mathcal K=\mathcal K_{\mathbb P}$ and fix
$p^*\in\mathcal R_{\mathbb P}$.
{Recall that $J_p$ and $\Lambda_p$ are defined in
\eqref{jotp} and \eqref{lambdap}, respectively.}
As in Section~\ref{sec-flat-proof}, set
\[
 \theta_*=\nabla J_{p^*}(0),\qquad
 L_*=e^{-I_q(0)}=2F(p^*),
\]
and write $c:=I_q(0)=I_a(0)$, using \eqref{origin-variational}.
Since $p^*$ maximizes $F$ over $\mathcal K$, concavity gives,
for every $p\in\mathcal K$,
\[
 \Lambda_p(\theta_*)-L_*
 =2\nabla F(p^*)\cdot(p-p^*)\le0.
\]
\begingroup
{
Using the notation introduced in Section~\ref{subsec-tangent-law},
for every $x\in\mathbb Z^d$ and $e\in U$, set}
\begin{equation*}
 \widehat\omega(x,e)=L_*^{-1}e^{\theta_*\cdot e}\omega(x,e).
\end{equation*}
Here ${\widehat\omega(z)}$ is a subprobability on $U$.
It defines a random walk with killing, whose law starting from $x$
we denote by $P_{x,\widehat\omega}$. We write $Y$ for the corresponding
walk. At each site $z$, the walk jumps to $z+e$ with probability
$\widehat\omega(z,e)$ and is killed with probability
\[
 r(z)=1-\sum_{e\in U}\widehat\omega(z,e).
\]
After being killed, the walk remains at a cemetery state $\dagger$.
We write
\[
 \zeta=\inf\{n\ge1:Y_n=\dagger\}
\]
for its killing time.
\endgroup
The random vectors $\bigl({\widehat\omega(x,e)}\bigr)_{e\in U}$,
$x\in\mathbb Z^d$, are independent and identically distributed under
$\mathbb P$. {With $\widehat\kappa$ as in \eqref{kappa}, we have,}
$\mathbb P$-almost surely,
\[
 {\widehat\omega(x,e)}\ge{\widehat\kappa},
 \qquad
 \sum_{e\in U}{\widehat\omega(x,e)}\le1,
\]
for every $x\in\mathbb Z^d$ and $e\in U$.
Non-flatness implies $\Pp(r(0)>0)>0$: otherwise the affine function
$\Lambda_p(\theta_*)$ is $L_*$ on the support and hence on its convex hull,
which is precisely the flatness condition at $p^*$.
{
Consequently, there exists a deterministic $\delta\in(0,1)$ such that
\begin{equation}\label{nf-traps}
 p:=\Pp(r(0)\ge\delta)\in(0,1].
\end{equation}}
\begingroup
{
Multiplying the transition probabilities along a path from $0$ to $y$
in $n$ steps and summing over all such paths gives, $\mathbb P$-almost
surely, for every integer $n\ge0$ and every $y\in\mathbb Z^d$,}
\[
 {{P_{0,\widehat\omega}}}(Y_n=y,\ \zeta>n)
 =e^{cn+\theta_*\cdot y}P_{0,\omega}(X_n=y).
\]
The killed random walk with law ${{P_{0,\widehat\omega}}}$ therefore satisfies
quenched and annealed large deviation principles for the subprobability
distributions of $Y_n/n$ on $\{\zeta>n\}$, with convex rate functions
$J_q$ and $J_a$ given by
\endgroup

\begin{equation}\label{nf-J}
  J_q(x)=I_q(x)-c-\theta_*\cdot x\qquad {\rm and}\qquad
   J_a(x)=I_a(x)-c-\theta_*\cdot x.
\end{equation}
Note that they are nonnegative, vanish at zero, and are finite and continuous in
${B_1(0,1)}$. These conclusions follow from the large deviation principles of
\cite{V03}  and \eqref{origin-variational}.

\subsection{The conditional hitting-time bound and radial affinity}
\label{subsec-nonflat-affinity}
\begingroup
{We recall the definition of the hitting times in
\eqref{hitting-time-notation} at the end of Section~\ref{section-nr}.}
\endgroup
{
For $y\in\mathbb Z^d$, set
}\[
 Z_y^\omega={P_{0,\widehat\omega}(H_y<\zeta)},
 \qquad Z_y^a=\Ee Z_y^\omega.
\]
{
Uniform ellipticity implies, $\mathbb P$-almost surely, that
$Z_y^\omega,Z_y^a\ge{\widehat\kappa}^{\norm{y}}$ for every $y\in\mathbb Z^d$.}
\begingroup
For two sets, $A$ Borel-measurable in $\Omega$ and $B$ measurable
in $(\mathbb Z^d\cup\{\dagger\})^{\mathbb N}$, we define
\[
 \widehat P_0(A\times B):=\int_A P_{0,\widehat\omega}(B)d\mathbb P
\]
and call $\widehat P_0$ the annealed law of the killed walk. We denote expectations under
${P_{x,\widehat\omega}}$ and ${\widehat P_0}$ by ${E_{x,\widehat\omega}}$ and ${\widehat E_0}$,
respectively. The quenched and annealed laws conditioned on reaching
$y$ before being killed are
\[
 {P_{0,\widehat\omega}}(\,\cdot\mid H_y<\zeta),
 \qquad
 {\widehat P_0}(\,\cdot\mid H_y<\zeta),
\]
respectively.
\endgroup

\begin{lemma}\label{nf-crossing}
  Let $d\ge2$. Assume that $\mathbb P$ is a uniformly elliptic,
non-nestling, non-flat i.i.d. environment law. There exist
{
deterministic constants $0<{C_3},{C_4}<\infty$, depending only on
$\mathbb P$ and $d$, such that}
\[
 {{\widehat E_0}[H_y\mid H_y<\zeta]\le {C_3}(|y|_1+1)}
 \qquad\text{for every }y\in\mathbb Z^d\setminus\{0\}.
\]
Moreover, for $\mathbb P$-almost every $\omega$, there exists a
finite constant $B(\omega)$ such that
\[
 {{E_{0,\widehat\omega}}[H_y\mid H_y<\zeta]\le {C_4}(|y|_1+1)+B(\omega)}
 \qquad\text{for every }y\in\mathbb Z^d\setminus\{0\}.
\]
\end{lemma}

\begingroup
{
We first deduce the radial affinity of Theorem
\ref{thm-backward-T}$(iii)$ from Lemma~\ref{nf-crossing} in the quenched
case, and then give the annealed argument. Fix an environment in the
event of full $\mathbb P$-probability on which the quenched large
deviation principle holds and the quenched estimate in
Lemma~\ref{nf-crossing} holds for every $y\in\mathbb Z^d\setminus\{0\}$.
Let $u\in\mathbb S^{d-1}$ and let $(y_m)_{m\ge1}\subset\mathbb Z^d$
satisfy $\sup_{m\ge1}|y_m-mu|_1<\infty$.}
By Lemma~\ref{nf-crossing},
\[
 E_{0,\widehat\omega}[H_{y_m}\mid H_{y_m}<\zeta]
 \le {C_4}(|y_m|_1+1)+B(\omega).
\]
Since $u\in\mathbb S^{d-1}$, we have $|y_m|_1=m|u|_1+O(1)\le\sqrt d\,m+O(1)$. {
Consequently, for all sufficiently large $m$, with the threshold
allowed to depend on $\omega$, $u$ and $(y_m)_{m\ge1}$,}
\[
 E_{0,\widehat\omega}[H_{y_m}\mid H_{y_m}<\zeta]
 \le ({C_4}+1)\sqrt d\,m.
\]
{
Choose the deterministic constant
${C_5}=2(\max\{{C_4},{C_3}\}+1)\sqrt d$, which is independent of $\omega$,
$u$ and $(y_m)_{m\ge1}$. Markov's inequality gives}
\[
 P_{0,\widehat\omega}(H_{y_m}>{C_5}m\mid H_{y_m}<\zeta)
 \le
 \frac{E_{0,\widehat\omega}[H_{y_m}\mid H_{y_m}<\zeta]}{{C_5}m}
 \le\frac12.
\]
Taking the complementary event yields
\begin{equation}\label{nf-fast}
 P_{0,\widehat\omega}(H_{y_m}\le {C_5}m\mid H_{y_m}<\zeta)
 \ge\frac12.
\end{equation}
{
Fix $0<t<1$ and $\varepsilon>0$, and take
$n=\lfloor m/t\rfloor$.} Suppose that, after
$n$ steps, the walk is still alive and is {in $B_1(y_m,\varepsilon n)$}. It can then reach $y_m$ by following
a shortest path of at most $\lceil\varepsilon n\rceil$ steps.
Uniform ellipticity gives
\[
 P_{0,\widehat\omega}(H_{y_m}<\zeta)
 \ge
 {\widehat\kappa}^{\lceil\varepsilon n\rceil}
 P_{0,\widehat\omega}
 \bigl({Y_n\in B_1(y_m,\varepsilon n)},\ \zeta>n\bigr).
\]

Since $y_m/n\to tu$ and $n/m\to1/t$, the quenched large deviation
lower bound, followed by $\varepsilon\downarrow0$, gives
\[
 \limsup_{m\to\infty}-\frac1m
 \log P_{0,\widehat\omega}(H_{y_m}<\zeta)
 \le \frac{J_q(tu)}t.
\]
This holds for every $t>0$ sufficiently small. Letting
$t\downarrow0$, we obtain
\begin{equation}\label{nf-limsup}
 \limsup_{m\to\infty}-\frac1m
 \log P_{0,\widehat\omega}(H_{y_m}<\zeta)
 \le D_uJ_q(0).
\end{equation}
On the other hand, \eqref{nf-fast} implies
\[
 \begin{aligned}
 \tfrac12 {P_{0,\widehat\omega}(H_{y_m}<\zeta)}
 &\le\sum_{1\le n\le {C_5}m}P_{0,\widehat\omega}(H_{y_m}=n<\zeta)\\
 &\le\sum_{1\le n\le {C_5}m}
 P_{0,\widehat\omega}\left(Y_n=y_m,\ \zeta>n\right).
 \end{aligned}
\]
There are only $O(m)$ summands, and any nonzero one has
$n\ge\norm{y_m}$. Choose a subsequence realizing
$\liminf_m-m^{-1}\log {P_{0,\widehat\omega}(H_{y_m}<\zeta)}$, and for each $m$ a time
maximizing a summand in the last sum. Passing to a further subsequence,
we may assume $n/m\to s\in[1,{C_5}]$.
The quenched endpoint LDP upper bound on fixed closed neighborhoods of
$u/s$, then shrinking those neighborhoods, gives
\[
 \liminf_m-\frac1m\log {P_{0,\widehat\omega}(H_{y_m}<\zeta)}
 \ge\inf_{1\le s\le {C_5}}sJ_q(u/s)
 ={C_5} J_q(u/{C_5}).
\]
Together with \eqref{nf-limsup}, this gives
\[
 \begin{aligned}
 {C_5} J_q(u/{C_5})
 &\le\liminf_m-\frac1m\log {P_{0,\widehat\omega}(H_{y_m}<\zeta)}\\
 &\le\limsup_m-\frac1m\log {P_{0,\widehat\omega}(H_{y_m}<\zeta)}
 \le D_uJ_q(0).
 \end{aligned}
\]
Convexity and $J_q(0)=0$ give the reverse inequality
${C_5} J_q(u/{C_5})\ge D_uJ_q(0)$. Therefore
\[
 J_q(tu)=tD_uJ_q(0),\qquad 0\le t\le {C_5}^{-1}.
\]

For the annealed case, Markov's inequality and the annealed estimate
{
in Lemma~\ref{nf-crossing} give, with the same deterministic ${C_5}$,}
\[
 \widehat P_0(H_{y_m}\le {C_5}m\mid H_{y_m}<\zeta)\ge\tfrac12
\]
{
for all sufficiently large $m$. For $0<t<1$ and $\varepsilon>0$,
take $n=\lfloor m/t\rfloor$.} Averaging the corresponding quenched lower bound gives
\[
 \widehat P_0(H_{y_m}<\zeta)\ge{\widehat\kappa}^{\lceil\varepsilon n\rceil}
 \widehat P_0
 \bigl({Y_n\in B_1(y_m,\varepsilon n)},\ \zeta>n\bigr),
\]
while the preceding bound on the arrival time gives
\[
 \begin{aligned}
 \tfrac12 {\widehat P_0(H_{y_m}<\zeta)}
 &\le\sum_{1\le n\le {C_5}m}\widehat P_0(H_{y_m}=n<\zeta)\\
 &\le\sum_{1\le n\le {C_5}m}
 \widehat P_0\left(Y_n=y_m,\ \zeta>n\right).
 \end{aligned}
\]
Applying the annealed endpoint LDP to these two comparisons, then
letting $\varepsilon\downarrow0$ and $t\downarrow0$ as in the quenched
case, yields
\[
 \begin{aligned}
 {C_5} J_a(u/{C_5})
 &\le\liminf_m-\frac1m\log {\widehat P_0(H_{y_m}<\zeta)}\\
 &\le\limsup_m-\frac1m\log {\widehat P_0(H_{y_m}<\zeta)}
 \le D_uJ_a(0).
 \end{aligned}
\]
Convexity therefore gives
\[
 J_a(tu)=tD_uJ_a(0),\qquad 0\le t\le {C_5}^{-1}.
\]
Using \eqref{nf-J} proves \eqref{nonflat-radial-affinity}, with
Euclidean radius $r_0={C_5}^{-1}$.
{
The preceding argument gives the limits below for every
$u\in\mathbb S^{d-1}$ and every sequence
$(y_m)_{m\ge1}\subset\mathbb Z^d$ satisfying
$\sup_{m\ge1}|y_m-mu|_1<\infty$. The quenched limits hold
for these choices on the same event of full
$\mathbb P$-probability.}
\begin{equation}\label{nf-hitting-limit}
 \begin{aligned}
 \lim_{m\to\infty}-\frac1m\log {P_{0,\widehat\omega}(H_{y_m}<\zeta)}
 &=D_uJ_q(0),\qquad\mathbb P\text{-a.s.},\\
 \lim_{m\to\infty}-\frac1m\log {\widehat P_0(H_{y_m}<\zeta)}
 &=D_uJ_a(0).
 \end{aligned}
\end{equation}
\endgroup

\subsection{Occupation estimates}
\label{subsec-nonflat-occupation}
\begingroup
In this subsection we prove a lemma which will be used in the next
two subsections to establish Lemma~\ref{nf-crossing}. We bound the
time spent in cubes containing a site where the killing probability
is at least $\delta$, and the time spent in one finite connected
component of the remaining cubes, conditional on visiting $y$ before
being killed.

Let $L\in\mathbb N$ and partition $\mathbb Z^d$ into cubes
{
\begin{equation}\label{nf-cubes}
 \begin{aligned}
 B_z&=Lz+\{0,\ldots,L-1\}^d\\
    &=B_\infty\!\left(Lz+\tfrac{L-1}{2}(1,\ldots,1),\tfrac L2\right),\qquad z\in\mathbb Z^d.
 \end{aligned}
\end{equation}
}
Two cubes are adjacent if their indices are nearest neighbors.
With $\delta$ and $p$ as in \eqref{nf-traps}, we call a cube
\emph{occupied} if it contains a site $x$ with $r(x)\ge\delta$,
and \emph{empty} otherwise. Define
\[
 O:=\bigcup_{\substack{z\in\mathbb Z^d:\ B_z\text{ is occupied}}}B_z.
\]
For each $y\in\mathbb Z^d$, on $\{H_y<\zeta\}$, let
$T_O:=\sum_{n<H_y}\one_{\{Y_n\in O\}}$ be the time spent in $O$
before visiting $y$.

For $0<p<1$, the indicators of empty cubes are independent Bernoulli
variables with parameter
\[
 q_L=(1-p)^{L^d}=e^{-\beta L^d},
 \qquad \beta:=-\log(1-p)>0.
\]

\begin{lemma}\label{nf-occupation-lemma}
For every integer $L\ge1$, there exist deterministic constants
${C_6(L)},{c_4(L)}>0$, with ${c_4(L)}=O(L)$ as $L\to\infty$, such that the
following estimates hold.
\begin{enumerate}[$(i)$]
\item For $\mathbb P$-almost every $\omega$,  for
every $y\in\mathbb Z^d$,
\begin{equation}\label{nf-occupied}
 \begin{aligned}
 E_{0,\widehat\omega}[T_O\mid H_y<\zeta]
 &\le {C_6(L)}(|y|_1+1),\\
 \widehat E_0[T_O\mid H_y<\zeta]
 &\le {C_6(L)}(|y|_1+1).
 \end{aligned}
\end{equation}
\item For $\mathbb P$-almost every $\omega$,  for
every integer $N\ge1$, every finite connected component of empty
cubes whose union $D$ consists of $N$ cubes, and every
$y\in\mathbb Z^d$,
\begin{equation}\label{nf-component}
 \sup_{x\in D\setminus\{y\}}
 E_{x,\widehat\omega}\left[
 \sum_{n<H_y}\one_{\{Y_n\in D\}}
 \,\middle|\,H_y<\zeta\right]
 \le {C_6(L)}N e^{{c_4(L)}N}=:W_L(N).
\end{equation}
\end{enumerate}
\end{lemma}

\begin{proof} {\it Proof of part $(i)$.}
For $y=0$, we have $T_O=H_0=0$, so $(i)$ holds.
For arbitrary $y\in\mathbb Z^d\setminus\{0\}$, let $x\in O$
be arbitrary. Choose a site $z$ in that cube with $r(z)\ge\delta$, and a
path inside the cube from $x$ to $z$ of length at most ${c_5}L$,
where ${c_5}$ is a positive integer depending only on $d$.
Following this path and then being killed at $z$ gives
\[
 P_{x,\widehat\omega}(\zeta\le {c_5}L+1)\ge\delta{\widehat\kappa}^{{c_5}L}.
\]
Starting with the first visit to $O$, consider successively the first
visit to $O$ at least ${c_5}L+1$ steps after the preceding such visit.
On $\{H_y<\zeta,\ T_O\ge ({c_5}L+1)k\}$, there are at least $k$ of these
visits before $H_y$. After each of the first $k-1$, the walk must
avoid both visiting $y$ and being killed for ${c_5}L+1$ steps.
Applying the Markov property successively gives
\begin{equation}\label{nf-occupied-unconditioned}
 P_{0,\widehat\omega}(H_y<\zeta,\ T_O\ge ({c_5}L+1)k)
 \le(1-\delta{\widehat\kappa}^{{c_5}L})^{k-1},\qquad k=1,2,\ldots.
\end{equation}
Uniform ellipticity gives
$P_{0,\widehat\omega}(H_y<\zeta)\ge{\widehat\kappa}^{|y|_1}$, so
\[
 P_{0,\widehat\omega}(T_O\ge ({c_5}L+1)k\mid H_y<\zeta)
 \le\min\{1,{\widehat\kappa}^{-|y|_1}(1-\delta{\widehat\kappa}^{{c_5}L})^{k-1}\}.
\]
The same bound holds under
$\widehat P_0(\,\cdot\mid H_y<\zeta)$, by integrating
\eqref{nf-occupied-unconditioned} and using
$\widehat P_0(H_y<\zeta)\ge{\widehat\kappa}^{|y|_1}$.
To bound the conditional expectation, we use
\[
 E_{0,\widehat\omega}[T_O\mid H_y<\zeta]
 =\sum_{n=1}^{\infty}
 P_{0,\widehat\omega}(T_O\ge n\mid H_y<\zeta).
\]
Choose the smallest integer $k_0\ge1$ such that
\[
 {\widehat\kappa}^{-|y|_1}(1-\delta{\widehat\kappa}^{{c_5}L})^{k_0-1}\le1,
\]
and define
\[
 {C_7(L)}:=2+\frac{\log(1/{\widehat\kappa})}
 {-\log(1-\delta{\widehat\kappa}^{{c_5}L})}.
\]
Taking logarithms gives
\[
 \begin{aligned}
 k_0
 &=1+\left\lceil
 \frac{|y|_1\log(1/{\widehat\kappa})}
 {-\log(1-\delta{\widehat\kappa}^{{c_5}L})}
 \right\rceil\\
 &\le2+\frac{|y|_1\log(1/{\widehat\kappa})}
 {-\log(1-\delta{\widehat\kappa}^{{c_5}L})}
 \le {C_7(L)}(|y|_1+1).
 \end{aligned}
\]
The terms with $1\le n\le({c_5}L+1)k_0$ are each bounded by $1$,
so their sum is at most $({c_5}L+1)k_0$.
For every integer $j\ge0$ and every integer $n$ satisfying
\[
 ({c_5}L+1)(k_0+j)<n\le({c_5}L+1)(k_0+j+1),
\]
we have
\[
 \begin{aligned}
 &P_{0,\widehat\omega}(T_O\ge n\mid H_y<\zeta)\\
 &\qquad\le P_{0,\widehat\omega}
 \bigl(T_O\ge({c_5}L+1)(k_0+j)\mid H_y<\zeta\bigr)\\
 &\qquad\le{\widehat\kappa}^{-|y|_1}
 (1-\delta{\widehat\kappa}^{{c_5}L})^{k_0+j-1}
 \le(1-\delta{\widehat\kappa}^{{c_5}L})^j.
 \end{aligned}
\]
There are exactly ${c_5}L+1$ integers $n$ in this interval.
Define
\[
 {C_6(L)}:=({c_5}L+1)
 \left({C_7(L)}+\frac1{\delta{\widehat\kappa}^{{c_5}L}}\right).
\]
Summing gives
\[
 \begin{aligned}
 E_{0,\widehat\omega}[T_O\mid H_y<\zeta]
 &\le({c_5}L+1)k_0
 +({c_5}L+1)\sum_{j=0}^{\infty}(1-\delta{\widehat\kappa}^{{c_5}L})^j\\
 &=({c_5}L+1)
 \left(k_0+\frac1{\delta{\widehat\kappa}^{{c_5}L}}\right)\\
 &\le {C_6(L)}(|y|_1+1).
 \end{aligned}
\]
The last inequality uses $k_0\le {C_7(L)}(|y|_1+1)$ and
$|y|_1+1\ge1$. The same calculation, with $\widehat P_0$ and
$\widehat E_0$, proves the annealed bound in $(i)$.
If $p=1$, then $O=\mathbb Z^d$ and $T_O=H_y$ on
$\{H_y<\zeta\}$, so $(i)$ proves Lemma~\ref{nf-crossing} in this case.

\begingroup

\medskip

\noindent {\it Proof of part $(ii)$.} Fix $y\in\mathbb Z^d$ and let $D$ be the union
of the $N$ cubes of a finite connected component of empty cubes.
Every cube outside $D$ and adjacent to it is occupied.
Any two sites in $D$ can be joined inside $D$ by a path of length
at most ${c_6}N(L+1)${, where $c_6=2d+1$.}
Fix $z\in D\setminus\{y\}$ and let
$H_z^+:=\inf\{n\ge1:Y_n=z\}$ be the first return time to $z$.
A simple path from $z$ of length at most ${c_6}N(L+1)$ reaches a site
with killing probability at least $\delta$ in an adjacent occupied
cube. Following this path and then being killed at that site
gives
\[
 P_{z,\widehat\omega}(\zeta<H_z^+)\ge\delta{\widehat\kappa}^{{c_6}N(L+1)}.
\]
The strong Markov property at $H_z^+$ gives
\[
 \begin{aligned}
 P_{z,\widehat\omega}(H_z^+<H_y\mid H_y<\zeta)
 &=P_{z,\widehat\omega}(H_z^+<H_y,\ H_z^+<\zeta)\\
 &\le P_{z,\widehat\omega}(H_z^+<\zeta)
 \le1-\delta{\widehat\kappa}^{{c_6}N(L+1)}.
 \end{aligned}
\]
Indeed, after returning to $z$, the probability of reaching $y$
before being killed is again $P_{z,\widehat\omega}(H_y<\zeta)$,
which cancels with the denominator of the conditional probability.
Applying this argument at successive returns to $z$ gives
\[
 P_{z,\widehat\omega}\left(
 \sum_{n<H_y}\one_{\{Y_n=z\}}\ge k
 \,\middle|\,H_y<\zeta\right)
 \le(1-\delta{\widehat\kappa}^{{c_6}N(L+1)})^{k-1},
 \qquad k=1,2,\ldots.
\]
For every $x\in D\setminus\{y\}$, the strong Markov property at
the first visit to $z$ and summation over $k$ give
\[
 E_{x,\widehat\omega}\left[
 \sum_{n<H_y}\one_{\{Y_n=z\}}
 \,\middle|\,H_y<\zeta\right]
 \le\sum_{k=1}^{\infty}(1-\delta{\widehat\kappa}^{{c_6}N(L+1)})^{k-1}
 =\delta^{-1}{\widehat\kappa}^{-{c_6}N(L+1)}.
\]
Choose
\begin{equation}\label{nf-a-L}
 {c_4(L)}:=2{c_6}L\log(1/{\widehat\kappa})+d\log L+\log(1/\delta)=O(L).
\end{equation}
Since $L+1\le2L$ and ${C_6(L)}\ge1$, summing over
$z\in D\setminus\{y\}$ gives, for every $x\in D\setminus\{y\}$,
\[
 \begin{aligned}
 E_{x,\widehat\omega}\left[
 \sum_{n<H_y}\one_{\{Y_n\in D\}}
 \,\middle|\,H_y<\zeta\right]
 &\le L^dN\delta^{-1}{\widehat\kappa}^{-{c_6}N(L+1)}\\
 &\le {C_6(L)}N e^{{c_4(L)}N}.
 \end{aligned}
\]
This proves $(ii)$.
\endgroup
\end{proof}
\endgroup

\subsection{The quenched conditional hitting-time estimate}
\label{subsec-nonflat-quenched}
\begingroup
In this subsection we prove the quenched bound in
Lemma~\ref{nf-crossing} by combining Lemma~\ref{nf-occupation-lemma}
with the following estimates for connected sets of cubes. These
estimates bound the sizes of the empty components met by the walk
and the number of occupied cubes it visits.

{
We start with a preliminary lemma.

\begin{lemma}\label{nf-connected-set-count}
For every integer $m\ge1$,
\[
 \left|\left\{A\subset\mathbb Z^2:
  0\in A,\quad |A|=m,\quad
  A\text{ is nearest-neighbor connected}\right\}\right|
 \le 16^m.
\]
\end{lemma}

\begin{proof}
Let $N_m$ denote the number of connected sets $A\subset\mathbb Z^2$
containing $0$, with $|A|=m$. For $m=1$, we have $N_1=1$.
Suppose $m\ge2$, and set
\[
 V=\{-m,\ldots,m\}^2.
\]
Every such $A$ and its boundary $\partial A$ lie in $V$. Each point
of $A$ has at least one neighbor in $A$, hence at most three outside
$A$. Therefore,
\[
 |\partial A|\le3m.
\]

For each $A$, we count the subsets $F\subset V$ satisfying
\[
 A\subset F,\qquad F\cap\partial A=\varnothing.
\]
Every such $F$ has the unique form
\[
 F=A\cup G,
 \qquad G\subset V\setminus(A\cup\partial A).
\]
We may choose any subset $G$ of the remaining
\[
 |V|-|A|-|\partial A|
\]
points. Each point may be included or excluded, giving exactly
\[
 2^{|V|-|A|-|\partial A|}
 \ge2^{|V|-4m}
\]
choices.

The families of subsets $F$ corresponding to different sets $A$
are disjoint, because $A$ is exactly the connected component of $F$
containing $0$. Since $V$ has $2^{|V|}$ subsets,
\[
 N_m\,2^{|V|-4m}\le2^{|V|}.
\]
Consequently,
\[
 N_m\le2^{4m}=16^m.
\]
\end{proof}

Here is the main result of this section.
}

\begin{lemma}\label{nf-connected-cubes}
Let $d\ge2$ and assume $0<p<1$. Let $a>0$ and let the integer
$L\ge1$ satisfy
\begin{equation}\label{nf-bchoice}
 -\log({(2d)^2}q_L)>4d(a+1),\qquad 2{(2d)^2}\sqrt{q_L}<1.
\end{equation}
\begin{enumerate}[$(i)$]
\item All connected components of empty cubes are finite,
$\mathbb P$-almost surely.
\item {
In what follows we will call $\mathcal C$ the collection of all
connected components of empty cubes. We identify each $C\in\mathcal C$ with the set
of cube indices $z$ for which $B_z$ belongs to it; each component of empty cubes
$C$ is counted once in the sums below. There are a deterministic
constant ${{C_8(a,L)}}<\infty$ and nonnegative random variables $B_a,B_0$,
finite $\mathbb P$-almost surely, such that, for $\mathbb P$-almost
every $\omega$,  for every finite connected set of cube indices
$A\subset\mathbb Z^d$ containing $0$,
\begin{equation}\label{nf-weighted}
 \sum_{C\in\mathcal C:C\cap A\ne\varnothing}
 |C|e^{a|C|}
 \le {{C_8(a,L)}}|A|+B_a(\omega),
\end{equation}
and
\begin{equation}\label{nf-density}
 |A|\le2{\bigl|\{z\in A:B_z\text{ is occupied}\}\bigr|}+B_0(\omega).
\end{equation}
}
\end{enumerate}
\end{lemma}

\begingroup
\begin{proof}
{{\it Part $(i)$.}}
Declare $z\in\mathbb Z^d$ open if the cube $B_z$ is empty.
The corresponding indicators are independent Bernoulli variables
with parameter $q_L$. Thus the connected components of empty
cubes correspond to the open clusters of independent
nearest-neighbor site percolation on $\mathbb Z^d$.
Since $q_L=(1-p)^{L^d}\to0$ as $L\to\infty$, this percolation
is subcritical for sufficiently large $L$. {Moreover,
\eqref{nf-bchoice} gives $q_L<1/(2d-1)$, so this applies to
every $L$ in the statement.} Almost surely every
open cluster is therefore finite, and hence every connected
component of empty cubes is finite.

\medskip

\begingroup
\noindent {\it Part $(ii)$. Proof of \eqref{nf-weighted}.}
As in part $(i)$, regard $z\in\mathbb Z^d$ as open when $B_z$
is empty. Throughout the proof, $|C|$ denotes the number
of empty cubes in the component $C\in\mathcal C$.

\noindent {\it Step 1. Proof of \eqref{nf-weighted} from two estimates.}
We first deduce \eqref{nf-weighted} from two estimates, which we
prove in Steps 2 and 3. Both estimates hold for $\mathbb P$-almost
every $\omega$, for all sufficiently large integers $m$,
for every finite connected set
$A\subset\mathbb Z^d$ containing $0$ with $|A|=m$.
The cubes $\{B_z:z\in A\}$ may be empty or occupied.

{The estimates are the following ones:

  \medskip

  \begin{itemize}

    \item[$(i)$] Every connected
component of empty cubes containing at least one empty cube
$B_z$ with $z\in A$ contains at most
$\lceil\log m/[2(a+1)]\rceil$ empty cubes.

\item[$(ii)$] $\mathbb P$-almost surely, there exists a finite
integer $m_0(\omega)\ge2$ such that, for every integer
$m\ge m_0(\omega)$, the following bound holds for
every finite nearest-neighbor connected set of cube indices
$A\subset\mathbb Z^d$ containing $0$ with $|A|=m$ and every integer
$n$ satisfying $1\le n\le\lceil\log m/[2(a+1)]\rceil$:

\begin{equation}\label{nf-component-count-bound}
 \begin{aligned}
 &\bigl|\{C\in\mathcal C:C\cap A\ne\varnothing,
                       \ |C|\ge n\}\bigr|\\
 &\qquad\le4em({(2d)^2}q_L)^{n/(2d)}
       +\frac{8\log m}{-n\log({(2d)^2}q_L)}+1.
 \end{aligned}
\end{equation}
\end{itemize}
}

\medskip

For any $m\ge m_0$ and a set $A$ such that $|A|=m$,
\[
 \begin{aligned}
 &\sum_{C\in\mathcal C:C\cap A\ne\varnothing}
             |C|e^{a|C|}\\
 &\qquad\le
 \sum_{n=1}^{\lceil\log m/[2(a+1)]\rceil}
 ne^{an}{\bigl|\{C\in\mathcal C:C\cap A\ne\varnothing,
                          \ |C|\ge n\}\bigr|}.
 \end{aligned}
\]

Substituting \eqref{nf-component-count-bound}, the contribution
proportional to $m$ is bounded by
\[
 4em\sum_{n=1}^{\infty}ne^{an}({(2d)^2}q_L)^{n/(2d)}.
\]
This series converges under \eqref{nf-bchoice}. The remaining
contribution is
\[
 O\!\left((\log m)^2m^{a/[2(a+1)]}\right)=o(m).
\]
Thus a deterministic ${{C_8(a,L)}}<\infty$ gives \eqref{nf-weighted} for
all sufficiently large connected sets $A$ containing $0$. There
are only finitely many remaining such sets. Their sums are finite
by part $(i)$, so a finite nonnegative $B_a(\omega)$ covers them.

\medskip

\noindent {\it Step 2. Proof of the first estimate.}
For every integer $n\ge1$ and every $z\in\mathbb Z^d$,
if $B_z$ belongs to a component of empty cubes containing at least
$n$ empty cubes, we can select a connected collection of exactly $n$ empty
cubes containing $B_z$. There are at most ${(2d)^{2n}}$ choices, and
for each prescribed choice, independence gives probability
$q_L^n$ that all the selected cubes are empty. Thus
\[
 \mathbb P\left(
 \begin{gathered}
 B_z\text{ belongs to a component of empty cubes}\\
 \text{containing at least }n\text{ empty cubes}
 \end{gathered}\right)\le({(2d)^2}q_L)^n.
\]

For every integer $m\ge2$, every connected set $A$ containing
$0$, with $|A|=m$, lies in
${B_1(0,m)}$. By the preceding bound, the probability that there exists an empty
cube $B_z$ with ${z\in B_1(0,m)}$ belonging to a component of at least
$\lceil\log m/[2(a+1)]\rceil$ empty cubes is at most
\[
 (2m+1)^d({(2d)^2}q_L)^{\log m/[2(a+1)]}\le3^dm^{-d}.
\]
Here we used \eqref{nf-bchoice}. These probabilities are summable
because $d\ge2$.

Borel--Cantelli therefore gives the first estimate, for
$\mathbb P$-almost every $\omega$, for all sufficiently large
integers $m$, for every connected $A$ containing
$0$ with $|A|=m$.

\medskip

\noindent {\it Step 3. Proof of the second estimate.}
Fix integers $m,n\ge1$ and $1\le k\le m$.
Let $z_1,\ldots,z_k\in\mathbb Z^d$ be distinct cube indices.
If their cubes belong to distinct
empty components, each containing at least $n$ empty cubes, we can
select, within each component of empty cubes, a connected collection of exactly
$n$ empty cubes containing the specified cube. These $k$
collections of empty cubes are disjoint. There are at most ${(2d)^{2nk}}$ possible
choices, and, for each disjoint choice, independence gives
probability $q_L^{nk}$ that all its cubes are empty. Consequently,
\begin{equation}\label{nf-distinct-components}
 \mathbb P\left(
 \begin{gathered}
 B_{z_1},\ldots,B_{z_k}\text{ belong to distinct empty components,}\\
 \text{each containing at least }n\text{ empty cubes}
 \end{gathered}\right)
 \le({(2d)^2}q_L)^{nk}.
\end{equation}
We now estimate the probability that there exists a connected
collection of $m$ distinct cubes containing $B_0$, which contains
empty cubes from at least $k$ distinct components of empty cubes, each
containing at least $n$ empty cubes. The collection of $m$ cubes
may contain both empty and occupied cubes.
Suppose such a collection exists, and let $A\subset\mathbb Z^d$
be its set of indices. Thus $0\in A$, $|A|=m$, and $A$ is
connected by nearest-neighbor steps. Select $k$ of these
components of empty cubes and choose, from each one, an empty cube belonging to the
collection.

A nearest-neighbor walk on the lattice of cube indices, starting
at $0$, can visit all indices in $A$ in at most $2(m-1)$ steps. Denote the indices of the chosen
empty cubes by $z_1,\ldots,z_k$, in the order of their first visits
along this walk, and put $z_0=0$. The distance between consecutive
chosen indices is at most the number of steps taken between
their first visits. Consequently,
\[
 \sum_{i=1}^k|z_i-z_{i-1}|_1\le2(m-1)\le2m.
\]
We bound the number of ordered tuples satisfying this inequality
by counting their increments. Since $z_0=0$, the increments
determine the tuple. Their $dk$ absolute coordinate values are
nonnegative integers with sum at most $2m$. Adding one further
coordinate equal to $2m$ minus this sum gives $dk+1$ nonnegative
integers summing to $2m$. Hence there are
\[
 \binom{2m+dk}{dk}
\]
possible lists of absolute coordinate values. Each list admits
at most $2^{dk}$ choices of signs. Counting also tuples with
repeated points, we obtain the upper bound
\[
 \begin{aligned}
 2^{dk}\binom{2m+dk}{dk}
 &\le\left[2e\left(1+\frac{2m}{dk}\right)\right]^{dk}\\
 &\le\left[2e\left(1+\frac{m}{k}\right)\right]^{dk}
 \le\left(\frac{4em}{k}\right)^{dk},
 \end{aligned}
\]
where $d\ge2$ and $k\le m$.

Every collection under consideration yields a tuple of distinct
indices satisfying the distance bound. Applying
\eqref{nf-distinct-components} to each such tuple and taking a
union bound gives
\begin{equation}\label{nf-BK}
 \begin{aligned}
 &\mathbb P\left(
 \begin{gathered}
 \exists\, A\subset\mathbb Z^d\text{ finite and connected},\
 0\in A,\ |A|=m:\\
 {\bigl|\{C\in\mathcal C:C\cap A\ne\varnothing,
                       \ |C|\ge n\}\bigr|}\ge k
 \end{gathered}\right)\\
 &\qquad\le
 \left[(4em/k)^d({(2d)^2}q_L)^n\right]^k.
 \end{aligned}
\end{equation}

Estimate \eqref{nf-BK} holds for every $m,n\ge1$ and
$1\le k\le m$. For $m\ge2$, consider the condition
\begin{equation}\label{nf-component-count-threshold}
 k\ge4em({(2d)^2}q_L)^{n/(2d)}
       +\frac{8\log m}{-n\log({(2d)^2}q_L)}.
\end{equation}
For fixed integers $m\ge2$ and $n\ge1$, denote the right-hand
side of \eqref{nf-component-count-threshold} by $T$. We show
that the probability that \eqref{nf-component-count-bound}
fails for at least one finite nearest-neighbor connected set
of cube indices $A\subset\mathbb Z^d$, containing $0$ with
$|A|=m$, is at most $m^{-4}$.

 If $T\le m$, choose $k=\lceil T\rceil$.
Since $m$ is an integer and $T>0$, we have $1\le k\le m$,
so \eqref{nf-BK} applies. Moreover, $k\ge T$ implies
\[
 (4em/k)^d({(2d)^2}q_L)^n\le({(2d)^2}q_L)^{n/2},
 \qquad
 \frac{nk}{2}\bigl[-\log({(2d)^2}q_L)\bigr]\ge4\log m.
\]
Thus \eqref{nf-BK} bounds the probability that the left-hand
side of \eqref{nf-component-count-bound} is at least $k$
for some such $A$ by
\[
 \left[(4em/k)^d({(2d)^2}q_L)^n\right]^k
 \le
 \exp\!\left\{-\frac{nk}{2}\bigl[-\log({(2d)^2}q_L)\bigr]\right\}
 \le m^{-4}.
\]
On the complementary event, the left-hand side of
\eqref{nf-component-count-bound} is less than $k\le T+1$
for every such $A$, so \eqref{nf-component-count-bound} holds.

If $T>m$, the left-hand side of
\eqref{nf-component-count-bound} is at most $m$. Indeed,
choose one empty cube $B_z$, with $z\in A$, from each
connected component of empty cubes being counted. These
indices are distinct because the components are disjoint,
and $|A|=m$. Since the right-hand side of
\eqref{nf-component-count-bound} is $T+1>m$,
\eqref{nf-component-count-bound} holds for every such $A$.
Its probability of failure is therefore zero.

For each $m\ge2$, let $E_m$ be the event that
\eqref{nf-component-count-bound} fails for at least one
such set $A$ and at least one integer
\[
 1\le n\le\left\lceil\frac{\log m}{2(a+1)}\right\rceil.
\]
The two cases above bound the probability of failure for
each fixed $m,n$ by $m^{-4}$. Taking the union over these
integers $n$ gives
\[
 \mathbb P(E_m)
 \le
 \sum_{n=1}^{\lceil\log m/[2(a+1)]\rceil}m^{-4}
 =
 \left\lceil\frac{\log m}{2(a+1)}\right\rceil m^{-4}.
\]
Consequently,
\[
 \sum_{m=2}^{\infty}\mathbb P(E_m)<\infty.
\]
By Borel--Cantelli, almost surely there exists a finite
integer $m_0(\omega)\ge2$ such that no $E_m$ occurs for
$m\ge m_0(\omega)$. Thus \eqref{nf-component-count-bound}
holds for every $m\ge m_0(\omega)$, every finite
nearest-neighbor connected set of cube indices $A$
containing $0$ with $|A|=m$, and every integer $n$ in the
stated range.
\endgroup

\medskip

{\noindent {\it Part $(iii)$. Proof of \eqref{nf-density}.}}
Finally, for every integer $m\ge1$, independence and a union bound
give
\[
 \mathbb P\left(
 \begin{gathered}
 \exists\,A\subset\mathbb Z^d\text{ finite and connected},\
 0\in A,\ |A|=m:\\
 {\bigl|\{z\in A:B_z\text{ is empty}\}\bigr|}\ge m/2
 \end{gathered}\right)
 \le {(2d)^{2m}}2^mq_L^{m/2}.
\]
These probabilities are summable because
$2{(2d)^2}\sqrt{q_L}<1$. For $\mathbb P$-almost every $\omega$, {for every
sufficiently large connected set $A$ containing $0$, at least half
of the cubes $B_z$, $z\in A$, are occupied.} The finitely many remaining
sets are covered by a finite nonnegative $B_0(\omega)$, giving
\[
 |A|\le2{\bigl|\{z\in A:B_z\text{ is occupied}\}\bigr|}+B_0(\omega).
\]
{This proves \eqref{nf-density}.}
\end{proof}
\endgroup

\begin{proof}[Proof of the quenched bound in Lemma~\ref{nf-crossing}]
If $p=1$, almost surely every site has killing probability at
least $\delta$. Every cube is therefore occupied, and $T_O=H_y$
on $\{H_y<\zeta\}$. Thus Lemma~\ref{nf-occupation-lemma}$(i)$
gives the quenched bound. We therefore assume $0<p<1$
for the rest of the proof.

Choose a deterministic integer $L$ satisfying \eqref{nf-bchoice}
with $a={c_4(L)}${, where
${c_4(L)}=2{c_6}L\log(1/{\widehat\kappa})+d\log L+\log(1/\delta)$ was
defined in \eqref{nf-a-L}}. This is possible because ${c_4(L)}=O(L)$, whereas
$-\log({(2d)^2}q_L)=\beta L^d-2\log(2d)$ and $d\ge2$.
Fix $\omega$ in the intersection of the events of
full $\mathbb P$-probability in Lemmas~\ref{nf-occupation-lemma}
and \ref{nf-connected-cubes} for these fixed $L,{c_4(L)}$.

For every $y\in\mathbb Z^d\setminus\{0\}$, let $A_y$ be the set
of {cube indices} $z$ such that the walk visits $B_z$ up to and including
$H_y$. On $\{H_y<\zeta\}$, this is a finite connected set
containing $0$, and {at most $T_O+1$ cubes $B_z$
with $z\in A_y$ are occupied.}
Thus \eqref{nf-density} and \eqref{nf-occupied} give
\[
 \begin{aligned}
 E_{0,\widehat\omega}[|A_y|\mid H_y<\zeta]
 &\le2E_{0,\widehat\omega}[T_O\mid H_y<\zeta]+2+B_0(\omega)\\
 &\le2{C_6(L)}(|y|_1+1)+2+B_0(\omega)<\infty.
 \end{aligned}
\]
{
The strong Markov property at the first entrance into
$\bigcup_{z\in C}B_z$, for each $C\in\mathcal C$ containing at least
one empty cube visited before $H_y$, together with \eqref{nf-component} and
\eqref{nf-weighted}, gives}
\[
 \begin{aligned}
 &E_{0,\widehat\omega}\left[
 \sum_{n<H_y}\one_{\{Y_n\notin O\}}
 \,\middle|\,H_y<\zeta\right]\\
 &\quad\le {C_6(L)} E_{0,\widehat\omega}\left[
 {\sum_{C\in\mathcal C:C\cap A_y\ne\varnothing}
 |C|e^{{c_4(L)}|C|}}
 \,\middle|\,H_y<\zeta\right]\\
 &\quad\le {C_6(L)} {{C_8(c_4(L),L)}}E_{0,\widehat\omega}[|A_y|\mid H_y<\zeta]
             +{C_6(L)}B_{{c_4(L)}}(\omega).
 \end{aligned}
\]
{The sums over components of empty cubes are justified by monotone convergence.}
On $\{H_y<\zeta\}$,
$H_y=T_O+\sum_{n<H_y}\one_{\{Y_n\notin O\}}$.
Combining these estimates with \eqref{nf-occupied}, we can choose
a deterministic constant ${C_4}<\infty$ and a finite nonnegative
random variable $B(\omega)$, neither depending on $y$, such that
\[
 E_{0,\widehat\omega}[H_y\mid H_y<\zeta]
 \le {C_4}(|y|_1+1)+B(\omega),
 \qquad y\in\mathbb Z^d\setminus\{0\}.
\]
For every $\omega$ in the fixed event of full probability, this
bound holds for all such $y$.
\end{proof}
\endgroup

\subsection{The annealed conditional hitting-time estimate}
\label{subsec-nonflat-annealed}
\begingroup
In this subsection we prove the annealed bound in
Lemma~\ref{nf-crossing}. We first deduce it from two lemmas,
whose proofs are given in Steps 2 and 3. {We recall the definition of the hitting times in
\eqref{hitting-time-notation} at the end of Section~\ref{section-nr}.} The case $p=1$ follows
from Lemma~\ref{nf-occupation-lemma}$(i)$, since every cube is
then occupied and $H_y=T_O$ on $\{H_y<\zeta\}$. We assume
$0<p<1$ for the rest of the proof.

\noindent {\it Step 1. Proof of the annealed bound assuming two lemmas.} {{Fix} $y\in\mathbb Z^d\setminus\{0\}$ and a deterministic
integer $L$ which is the length of the sides of the cubes $\{B_z\}$
partitioning $\mathbb Z^d$ defined in ({\ref{nf-cubes}}).} By Lemma~\ref{nf-connected-cubes}$(i)$, every connected component of empty cubes is finite, $\mathbb P$-almost surely. We define entrance times and conditioning $\sigma$-fields as follows. {We start with $\tau_1=0$ and $R_0=\varnothing$. Since $Y_0=0$, the first cube is $B_0$, so $z_1=0$.

\noindent {\it $(i)$ Define $R_1$ and $D_1$.} If $B_0$ is occupied, set
\[
 R_1=\{0\},\qquad D_1=\varnothing.
\]
If $B_0$ is empty, let $D_1$ be the union of all empty cubes in the connected component of empty cubes containing $B_0$. Then $R_1$ is defined as the set of indices of all these empty cubes and adjacent occupied cubes.

\noindent {\it $(ii)$ Define $\tau_2$.} It is the first time after $0$, before reaching $y$ or being killed, at which the walk enters a cube whose index is outside $R_1$:
\[
 \tau_2=\inf\bigl\{n>0:n<H_y\wedge\zeta,\
 Y_n\in B_z\text{ for some }z\notin R_1\bigr\}.
\]
If there is no such time, set $\tau_2=\infty$.

\noindent {\it $(iii)$ Continue the construction.} If $\tau_2<\infty$, let $z_2$ be the unique index satisfying $Y_{\tau_2}\in B_{z_2}$. If $B_{z_2}$ is occupied, set $D_2=\varnothing$ and $R_2=R_1\cup\{z_2\}$. If it is empty, let $D_2$ be the union of the empty cubes in the connected component of empty cubes containing $B_{z_2}$, and obtain $R_2$ by adding to $R_1$ the indices of all empty cubes in that component and all adjacent occupied cubes. Then $\tau_3$ is defined in the same way, using $R_2$. More generally, on $\{\tau_j<H_y\wedge\zeta\}$, define $z_j$, $D_j$ and $R_j$ by the same rule, and set
\[
 \tau_{j+1}
 =\inf\{n>\tau_j:n<H_y\wedge\zeta,\
          Y_n\in B_z\text{ for some }z\notin R_j\},
 \qquad j\ge1.
\]
The infimum of the empty set is $\infty$. If $\tau_j=\infty$, set $D_j=\varnothing$, $R_j=R_{j-1}$ and $\tau_{j+1}=\infty$. For every $j\ge1$, let $\mathcal G_j$ be the $\sigma$-field generated by $\tau_j$, $R_{j-1}$, the path stopped at $\tau_j\wedge H_y\wedge\zeta$, and the transition vectors $(\widehat\omega(x,e))_{e\in U}$ at every site $x\in\bigcup_{w\in R_{j-1}}B_w$.
}
These definitions give $z_j\notin R_{j-1}$ whenever $\tau_j<\infty$.
 All the indices of the empty cubes forming $D_j$ and of the occupied
 cubes adjacent to these empty cubes  are included in $R_j$, and the
 path before the next entrance uses transition probabilities only in
 cubes with indices in $R_j$. Independence at different sites
 therefore implies that, given $\mathcal G_j$, the transition vectors
 at sites outside $\bigcup_{w\in R_{j-1}}B_w$ have their original
 product distribution. Let $\mu_{\mathcal G_j}$ be the conditional law
 of the environment under $\widehat P_0$ given $\mathcal G_j$, so that
 under this probability measure the law of the environment at sites
 indexed by $R_{j-1}$ {is deterministic}, while those outside are
 independent with a
 one-site {marginal law} given by $\mathbb P(\omega(0)\in\cdot)$. The strong Markov property gives, for every nonnegative measurable $f:\Omega\to[0,\infty]$, on $\{\tau_j<H_y\wedge\zeta\}$,
\begin{equation}\label{nf-posterior-exact}
 \widehat E_0[f(\omega)\mid\mathcal G_j,\ H_y<\zeta]
 =
 \frac{\int f(\omega){P_{Y_{\tau_j},\widehat\omega}(H_y<\zeta)}\,
                    \mu_{\mathcal G_j}(d\omega)}
      {\int {P_{Y_{\tau_j},\widehat\omega}(H_y<\zeta)}\,
                    \mu_{\mathcal G_j}(d\omega)}.
\end{equation}
We will use this formula and {also the following} two lemmas.

\medskip

\begin{lemma}\label{nf-local-hitting-comparison}
Let $L,N\ge1$ be integers and let $D$ be a connected union of $N$
cubes of sides of length $L$. Let $\omega,\omega'$ be two
environments such that
${\omega(x)},{\omega'(x)}\in\mathcal K_{\mathbb P}$
for every $x\in\mathbb Z^d$, and assume that they agree at every
site outside $D$. Assume that every cube outside $D$ adjacent
to a cube contained in $D$ is occupied. Then there exists a
constant ${c_7}>0$, depending only on $d$, such that, for every
$z\in D$ and every $y\in\mathbb Z^d$,
\begin{equation}\label{nf-comparison}
 {P_{z,\widehat\omega}(H_y<\zeta)}
 \le(\delta{\widehat\kappa}^{{c_7}L})^{-1}
       {\widehat\kappa}^{-{c_7}N(L+1)}
       {P_{z,\widehat{\omega'}}(H_y<\zeta)}.
\end{equation}
\end{lemma}

\medskip

\noindent The cubes forming $D$ in this lemma may be empty or
occupied.

To state the second lemma, let $V_j$ be the total time the walk
spends in $D_j$ from time $\tau_j$ until it hits $y$ or is killed. More precisely, on
$\{\tau_j<H_y\wedge\zeta\}$, set
\[
 V_j:=\sum_{\tau_j\le n<H_y\wedge\zeta}\one_{\{Y_n\in D_j\}},
\]
and set $V_j:=0$ otherwise. Let
\[
 N_{\mathrm{ent}}:=\bigl|\{j\ge1:\tau_j<H_y\wedge\zeta\}\bigr|
\]
be the number of entrance times before the walk hits $y$ or is killed.

\medskip

\begin{lemma}\label{nf-annealed-component-occupation}
For every sufficiently large  integer $L$, there exists a  constant ${C_{9}(L)}<\infty$, such that, for every $y\in\mathbb Z^d\setminus\{0\}$ and every integer $j\ge1$,
\[
 \widehat E_0[V_j\mid\mathcal G_j,\ H_y<\zeta]\le {C_{9}(L)},
\]
$\widehat P_0(\,\cdot\mid H_y<\zeta)$-almost surely on $\{\tau_j<H_y\wedge\zeta\}$.
\end{lemma}

\medskip

Assuming these lemmas, we complete the proof of the annealed
bound. On $\{H_y<\zeta\}$, we have
\begin{equation}\label{nf-annealed-occupation-identity}
 H_y=T_O+\sum_{j=1}^{N_{\mathrm{ent}}}V_j.
\end{equation}
The number of entrances into occupied cubes is at most $T_O$. Counted entrances into empty cubes concern distinct connected components of empty cubes and are separated by visits to occupied cubes, so their number is at most $T_O+1$. Consequently, $N_{\mathrm{ent}}\le2T_O+1$. Taking conditional expectations given $H_y<\zeta$ in Lemma~\ref{nf-annealed-component-occupation} gives
\begin{equation}\label{nf-annealed-entrance-expectation}
 \widehat E_0[V_j\mid H_y<\zeta]
 \le {C_{9}(L)}\,\widehat P_0(\tau_j<H_y\wedge\zeta\mid H_y<\zeta).
\end{equation}
Summing \eqref{nf-annealed-entrance-expectation} over $j$, applying
monotone convergence, and using \eqref{nf-annealed-occupation-identity}
and \eqref{nf-occupied} of part~$(i)$ of
Lemma~\ref{nf-occupation-lemma}, we obtain
\[
 \begin{aligned}
 \widehat E_0[H_y\mid H_y<\zeta]
 &\le \widehat E_0[T_O\mid H_y<\zeta]
       +{C_{9}(L)}\widehat E_0[N_{\mathrm{ent}}\mid H_y<\zeta]\\
 &\le(1+2{C_{9}(L)})\widehat E_0[T_O\mid H_y<\zeta]+{C_{9}(L)}\\
 &\le {C_3}(|y|_1+1)
 \end{aligned}
\]
for a deterministic constant ${C_3}<\infty$.

\noindent {\it Step 2. Proof of Lemma~\ref{nf-local-hitting-comparison}.} Fix $L,N,\omega,\omega',z,y$ as in the statement, and let $D$ be the connected union of $N$ cubes of sides of length $L$ specified there. Suppose first that $y\notin D$. For $b\in{\partial D}$, the probability
$P_{b,\widehat\omega}(H_y<H_D\wedge\zeta)$ depends only on the
transition probabilities outside $D$ and equals $1$ if $b=y$. Every
exit from $D$ lands in an occupied cube. From that site, follow a path
inside the occupied cube to a site where the killing probability is at
least $\delta$. This shows that the probability of being killed
before returning to $D$ is at least $\delta{\widehat\kappa}^{{c_7}L}$.
Set $\sigma_0=0$ and define the sequence of successive exit times
from $D$ by
\[
 \sigma_i:=\inf\bigl\{n>\sigma_{i-1}:
 n<\zeta,\ n\le H_y,\ Y_{n-1}\in D,\ Y_n\notin D\bigr\},
 \qquad i\ge1,
\]
with $\inf\varnothing=\infty$. The number of exits is
\[
 N_{\rm ex}:=\bigl|\{i\ge1:\sigma_i<\infty\}\bigr|.
\]
An exit landing on $y$ is counted. The strong Markov property gives, for every integer $i\ge1$,
\[
 P_{z,\widehat\omega}(N_{\rm ex}\ge i)
 \le(1-\delta{\widehat\kappa}^{{c_7}L})^{i-1},
 \qquad
 E_{z,\widehat\omega}N_{\rm ex}
 \le(\delta{\widehat\kappa}^{{c_7}L})^{-1}.
\]
On $\{H_y<\zeta\}$, there is exactly one exit from $D$ after which the walk reaches $y$ without returning to $D$. Applying the strong Markov property at the exit times therefore yields
\[
 \begin{aligned}
 {P_{z,\widehat\omega}(H_y<\zeta)}
 &=E_{z,\widehat\omega}\left[
     \sum_{i=1}^{N_{\rm ex}}
     P_{Y_{\sigma_i},\widehat\omega}(H_y<H_D\wedge\zeta)\right]\\
 &\le\frac{\max_{b\in{\partial D}}
                 P_{b,\widehat\omega}(H_y<H_D\wedge\zeta)}
                {\delta{\widehat\kappa}^{{c_7}L}}.
 \end{aligned}
\]
Choose $b\in{\partial D}$ attaining the maximum in the last display. A path from $z$ through $D$ to $b$ has length at most ${c_7}N(L+1)${, with $c_7=2d+1$.} Under $\omega'$, following this path and then reaching $y$ before returning to $D$ gives
\[
 {P_{z,\widehat{\omega'}}(H_y<\zeta)}
 \ge {\widehat\kappa}^{{c_7}N(L+1)}\max_{b\in{\partial D}}
                 P_{b,\widehat\omega}(H_y<H_D\wedge\zeta).
\]
Combining the last two bounds proves \eqref{nf-comparison}. If $y\in D$, use ${P_{z,\widehat\omega}(H_y<\zeta)}\le1$ and prescribe a path from $z$ to $y$ inside $D$ to obtain ${P_{z,\widehat{\omega'}}(H_y<\zeta)}\ge{\widehat\kappa}^{{c_7}N(L+1)}$. This also proves \eqref{nf-comparison}.

\noindent {\it Step 3. Proof of
  Lemma~\ref{nf-annealed-component-occupation}.}
Fix an entrance time $\tau_j<H_y\wedge\zeta$ and condition on
$\mathcal G_j$. Write $z=Y_{\tau_j}$. Let $N\ge1$ and let $D$ be a
connected union of $N$ cubes containing $z$, all of whose indices lie
outside $R_{j-1}$. Let $\mu_D$ be the law of $(\omega(x))_{x\in D}$
under $\mathbb P$, that is, the product over $x\in D$ of the one-site
law $\mathbb P(\omega(0)\in\cdot)$. Let $E_D$ be the event that all $N$
cubes in $D$ are empty. By independence, $\mu_D(E_D)=q_L^N$.
Fix the environment $\omega_{D^c}$ outside $D$ and assume that every
cube intersecting ${\partial D}$ is occupied. For two choices
$\eta$ and $\eta'$ of the environment inside $D$,
Lemma~\ref{nf-local-hitting-comparison} gives
\[
P_{z,\widehat{(\eta,\omega_{D^c})}}(H_y<\zeta)
\le
(\delta{\widehat\kappa}^{{c_7}L})^{-1}{\widehat\kappa}^{-{c_7}N(L+1)}
P_{z,\widehat{(\eta',\omega_{D^c})}}(H_y<\zeta).
\]
Integrate over $\eta\in E_D$ and over all $\eta'$ with respect to
$\mu_D(d\eta)$ and $\mu_D(d\eta')$, respectively. The left-hand side
is independent of $\eta'$, and the right-hand side is independent
of $\eta$. Thus
\[
\int_{E_D}
P_{z,\widehat{(\eta,\omega_{D^c})}}(H_y<\zeta)\,\mu_D(d\eta)
\le
(\delta{\widehat\kappa}^{{c_7}L})^{-1}{\widehat\kappa}^{-{c_7}N(L+1)}q_L^N
\int
P_{z,\widehat{(\eta',\omega_{D^c})}}(H_y<\zeta)\,\mu_D(d\eta').
\]
The event $\{D_j=D\}$ requires all cubes of $D$ to be empty and every adjacent exterior cube to be occupied. Integrate the preceding inequality over the conditional law of the exterior environment given $\mathcal G_j$, retaining this occupied-boundary condition on the left and dropping it on the right. Formula \eqref{nf-posterior-exact} then gives, $\widehat P_0(\,\cdot\mid H_y<\zeta)$-almost surely at this entrance,
\begin{equation}\label{nf-posterior}
 \widehat P_0(D_j=D\mid\mathcal G_j,\ H_y<\zeta)
 \le
 (\delta{\widehat\kappa}^{{c_7}L})^{-1}
       {\widehat\kappa}^{-{c_7}N(L+1)}q_L^N.
\end{equation}
{
On $\{D_j=D\}$, the walk is at $z=Y_{\tau_j}\in D$ at time $\tau_j$
and has not yet reached $y$. For a fixed environment, the strong Markov
property at $\tau_j$ gives the conditional expectation of $V_j$, given
the path up to $\tau_j$ and $H_y<\zeta$, as
\[
 E_{z,\widehat\omega}\left[
  \sum_{n<H_y}\one_{\{Y_n\in D\}}
  \,\middle|\,H_y<\zeta
 \right].
\]
Since $D$ is the union of a connected component of $N$ empty cubes and
$z\ne y$, \eqref{nf-component} bounds this expectation by ${C_6(L)}N e^{{c_4(L)}N}$
for $\mathbb P$-almost every environment. Averaging over the environment conditional on
$\mathcal G_j$ and $H_y<\zeta$, and using \eqref{nf-posterior}, we obtain
\[
 \begin{aligned}
 &\widehat E_0\!\left[V_j\one_{\{D_j=D\}}
     \,\middle|\,\mathcal G_j,\ H_y<\zeta\right]\\
 &\qquad\le {C_6(L)}N e^{{c_4(L)}N}\,
    \widehat P_0(D_j=D\mid\mathcal G_j,\ H_y<\zeta)\\
 &\qquad\le {C_6(L)}N e^{{c_4(L)}N}
    (\delta{\widehat\kappa}^{{c_7}L})^{-1}{\widehat\kappa}^{-{c_7}N(L+1)}q_L^N.
 \end{aligned}
\]
The entrance cube $B_{z_j}$ is known given $\mathcal G_j$. Every
possible value of $D_j$ consisting of $N$ empty cubes is the union
of a connected collection of $N$ cubes containing $B_{z_j}$. There
are at most ${(2d)^{2N}}$ such collections. Since $V_j=0$ when
$D_j=\varnothing$, summing the preceding bound over the possible
values of $D_j$ for each $N$, and then over $N\ge1$, yields
\[
 \begin{aligned}
 &\widehat E_0[V_j\mid\mathcal G_j,\ H_y<\zeta]\\
 &\qquad\le {C_6(L)}(\delta{\widehat\kappa}^{{c_7}L})^{-1}
 \sum_{N\ge1}N\left[{(2d)^2}q_L{\widehat\kappa}^{-{c_7}(L+1)}e^{{c_4(L)}}\right]^N.
 \end{aligned}
\]
Since $q_L=e^{-\beta L^d}$, ${c_4(L)}=O(L)$, and $d\ge2$, the expression
in brackets tends to zero as $L\to\infty$. Fix $L$ sufficiently large
that it is less than one. The right-hand side is then a finite
deterministic constant ${C_{9}(L)}$, independent of $j$, $y$, and the path and
transition probabilities specified by $\mathcal G_j$. This proves
Lemma~\ref{nf-annealed-component-occupation} and completes the proof of
the annealed bound in Lemma~\ref{nf-crossing}.}
\endgroup

\begingroup
\subsection{Conical singularities}
\label{subsec-nonflat-cone-estimate}
In this subsection we complete the proof of Theorem~\ref{thm-backward-T}$(iii)$.
In Section~\ref{subsec-nonflat-affinity} we proved that both rate
functions are affine along every ray from the origin in a neighborhood
of zero. We now show that both subdifferentials at zero have nonempty
interior. We first deduce this from a bound on the annealed probability
of reaching a given site before killing, which we prove in Step 2.

\noindent {\it Step 1. Proof of the conical singularities from an
annealed hitting bound.} Suppose there exist deterministic constants
${C_{10}},{c_8}>0$ such that, for every $y\in\mathbb Z^d\setminus\{0\}$,
\begin{equation}\label{nf-annealed-hit-decay}
 \widehat P_0(H_y<\zeta)\le {C_{10}}e^{-{c_8}|y|_1}.
\end{equation}
For $u\in\mathbb S^{d-1}$, take $y_m\in\mathbb Z^d$ at bounded
distance from $mu$. Then $|y_m|_1/m\to|u|_1$, so the annealed
limit in \eqref{nf-hitting-limit} and \eqref{nf-annealed-hit-decay} give $D_uJ_a(0)\ge{c_8}|u|_1$.
For $x\ne0$, take $u=x/|x|_2$. By convexity and $J_a(0)=0$,
we have $J_a(x)\ge |x|_2D_uJ_a(0)\ge{c_8}|x|_1$.
Using \eqref{nf-J}, we obtain
\begin{equation*}
 I_a(x)\ge I_a(0)+\theta_*\cdot x+{c_8}|x|_1,
 \qquad x\in\mathbb R^d.
\end{equation*}
Since $I_q\ge I_a$ and $I_q(0)=I_a(0)$, the same bound holds for
$I_q$. For every $\xi\in{\overline{B_\infty(0,{c_8})}}$ we have
$\xi\cdot x\le{c_8}|x|_1$ for all $x\in\mathbb R^d$. Therefore
$\theta_*+{\overline{B_\infty(0,{c_8})}}$ is contained in both
subdifferentials at zero. Together with \eqref{nonflat-radial-affinity},
this proves Theorem~\ref{thm-backward-T}$(iii)$.

\noindent {\it Step 2. Proof of the annealed hitting bound (\ref{nf-annealed-hit-decay}).} Recall that the
{cubes $B_z$ are given by \eqref{nf-cubes}}, and that two cubes
are adjacent if their indices are nearest neighbors. A cube is
occupied if it contains a site at which the probability of being
killed is at least $\delta$. Otherwise it is empty. The indicators
of empty cubes are independent, and the probability that a cube
is empty is $q_L=(1-p)^{L^d}$, where $p$ is given by \eqref{nf-traps}.
Recall from Section~\ref{subsec-nonflat-quenched} that there are
at most ${(2d)^{2n}}$ connected collections of $n$ cubes containing $B_0$.
Since $p>0$, we may fix $L$ large enough that
$2{(2d)^2}\sqrt{q_L}\le1/2$. Let $O$ be the union of the occupied cubes. On $\{H_y<\zeta\}$,
$T_O$ counts the times $0\le n<H_y$ at which the walk is in $O$. Starting from any site
in an occupied cube, the walk can reach a site with killing
probability at least $\delta$ by following a path of length at
most ${c_5}L$ within the cube. Thus each visit to an occupied cube
gives a probability of at least $\delta{\widehat\kappa}^{{c_5}L}$ of being
killed within the next ${c_5}L+1$ steps. By \eqref{nf-occupied-unconditioned}, there are deterministic constants ${C_{11}},{c_9}>0$
such that, for $\mathbb P$-almost every $\omega$, every
$y\in\mathbb Z^d\setminus\{0\}$ and every $t\ge0$, choosing in
\eqref{nf-occupied-unconditioned} $k=\lfloor t/({c_5}L+1)\rfloor$,
\begin{equation}\label{nf-occupied-tail}
 P_{0,\widehat\omega}(H_y<\zeta,\ T_O\ge t)\le {C_{11}} e^{-{c_9} t}.
\end{equation}

A path to a distant site must visit many cubes. If it spends little
time in occupied cubes, then many of the cubes it visits must be
empty. To make this precise, fix $y\in\mathbb Z^d$ with
$|y|_1\ge2dL$. On $\{H_y<\zeta\}$, the collection of cubes
visited up to and including $H_y$ is connected and contains $B_0$
and the cube $B_z$ containing $y$. Its indices contain a
nearest-neighbor path without repetitions from $0$ to $z$, so
the collection contains at least $|z|_1+1$ cubes. Since
$|y|_1\le L|z|_1+d(L-1)$, it contains at least $|y|_1/(2L)$ cubes.
Every occupied cube in this collection except possibly $B_z$
contributes at least one visit to $T_O$. Hence on
$\{H_y<\zeta,\ T_O<|y|_1/(4L)-1\}$ there exists a connected collection
of at least $\lceil |y|_1/(2L)\rceil$ cubes containing $B_0$ in which
fewer than half the cubes are occupied.

For any fixed collection of $n$ cubes, the probability that at
least half are empty is at most $2^nq_L^{n/2}$.
Indeed, if at least half of the $n$ cubes are empty, then some subset of
exactly $\lceil n/2\rceil$ cubes consists entirely of empty cubes.
By independence, the probability that all the cubes in any fixed
such subset are empty is $q_L^{\lceil n/2\rceil}$. The remaining
cubes may be empty or occupied. A union bound over the subsets gives
\[
 \mathbb P(\text{at least half of the cubes are empty})
 \le \binom{n}{\lceil n/2\rceil}q_L^{\lceil n/2\rceil}
 \le 2^n q_L^{n/2},
\]
Summing over the connected collections containing $B_0$
and over their sizes gives
\begin{equation}\label{nf-density-tail}
 \widehat P_0(H_y<\zeta,\ T_O<|y|_1/(4L)-1)
 \le \sum_{n\ge\lceil |y|_1/(2L)\rceil}(2{(2d)^2}\sqrt{q_L})^n
 \le 2^{1-\lceil |y|_1/(2L)\rceil}.
\end{equation}
Averaging \eqref{nf-occupied-tail} at $t=|y|_1/(4L)-1$ and adding
\eqref{nf-density-tail} gives
\[
 \widehat P_0(H_y<\zeta)
 \le {C_{11}} e^{-{c_9}(|y|_1/(4L)-1)}+2^{1-\lceil |y|_1/(2L)\rceil}.
\]
Both terms decay exponentially in $|y|_1$. {Choosing the prefactor $C_{10}$}
to cover the finitely many sites with $0<|y|_1<2dL$ proves
\eqref{nf-annealed-hit-decay}.
\endgroup
\endgroup

\section{Proof of Theorem \ref{thm-nonflat-strict-inequality}}
\label{sec-strict-inequality}

Here we will prove Theorem \ref{thm-nonflat-strict-inequality},
showing that in dimension $d=2$, for non-nestling and non-flat environmental laws, there is a punctured neighborhood ${B_2(0,\delta)}-\{0\}$ of
the origin where the strict inequality $I_q(x)>I_a(x)$ is satisfied.

\smallskip

\subsection{Heuristic mechanism of the strict {inequality}}
\label{subsec-strict-heuristic}
Here we will give a heuristic justification for the strict inequality
of
Theorem \ref{thm-nonflat-strict-inequality}. Let us first give a very {qualitative}
description of the mechanism producing this behavior.
To achieve a large deviation decay, the random walk {has to behave} in a way
which {has} the largest probability among those producing the
unlikely
large deviation event. In the quenched case the random walk has the
 freedom of choosing its best strategy of movement{, whereas} in the
 annealed
 case, it has the additional freedom of modifying the environment
 around
 {its trajectory}. The additional freedom of the annealed random walk
 can be seen as an interplay between the {\it gain} obtained from
 modifying
 the environment versus the {\it cost} of modifying the environment
 and moving in a constrained way. Let us give a more precise
 description of this gain-cost interplay.

 Let $x\in\mathbb R^d$, $x\ne 0$. We want to {examine} the decay
 rate
 of the annealed probability

 \begin{equation}
   \label{ap}
P_0(X_n=nx).
\end{equation}
If we obtain a lower bound for this decay of the form
$P_0(X_n=nx)\ge e^{-n (I_q(x)\mathbin{-}{\delta})}${ for some $\delta>0$},
this would give us the inequality $I_a(x)<I_q(x)$ we want to prove. So
we need to find an event which bounds from below the probability
in (\ref{ap}) giving the right decay. We will do this through the
following
events: an event $A$ restricting the movement of the random walk, and
an event $B$ restricting the environment. Then, use the lower bound:

$$
P_0(X_n=nx)\ge \int_B P_{0,\omega}(A)d\mathbb P.
$$
The following choices will be made:

\smallskip

\begin{itemize}

  \item $A$ will be chosen as the event that the random walk does not
    exit the tube {around the segment $[0,nx]$} of width
    $L$ {up to time $n$ and that $X_n=nx$}, where $L$ will be chosen.

    \item $B$ is the event that the environment {in the tube} {\it looks like an
        environment with a more favorable quenched large deviation
        rate function}, where {the one-site law has been
      reweighted by a small parameter $\epsilon$}.

    \end{itemize}

    \smallskip

    A rough estimate for the {multiplicative} cost of these {constraints} is first for
    {the confinement}
    event $A$,

    $$
e^{n {c_{10}}L^{-2}}
$$
and for the environment modification{, since the relative
entropy is of order $\epsilon^2$ per site and the tube contains on the
order of $nL^{d-1}$ sites,}

$$
e^{n {c_{11}}\epsilon^2 L^{d-1} }.
$$
So at the exponential level the cost per unit time is

$$
{c_{10}} L^{-2}+{c_{11}}\epsilon^2 L^{d-1} .
$$
The $L$ which minimizes this quantity should satisfy
$L\mathrel{\asymp}{\epsilon^{-2/(d+1)}}$ which gives an optimal cost per unit time of

$$
{c_{12}}\epsilon^{4/(d+1)}.
$$
    A rough estimate for the gain in the rate function is

    $$
e^{-n(I_q(x)\mathbin{-}{c_{13}}\epsilon)},
$$
{which gives} a gain per unit time at the exponential level of

$$
{c_{13}}\epsilon.
$$
Here, an essential observation is that {there is room for
this gain for $x$ arbitrarily close to $0$. Indeed, $I_q(0)=J_{p^*}(0)$,
where $p^*$ is a point of realization
{and $J_{p^*}$ is defined in \eqref{jotp}}.
By the conical lower bound,
$I_q$ rises at least linearly above the common supporting plane at
$0$, while $J_{p^*}$ rises only quadratically. Thus $I_q(x)>J_{p^*}(x)$
for small nonzero $x$.}
Whenever the cost is smaller than the gain, it will be convenient for
the random walk to modify its environment to obtain an annealed large
deviation
rate function strictly smaller than the quenched one:

\begin{equation*}
{c_{12}}\epsilon^{4/(d+1)}<{c_{13}}\epsilon,
\end{equation*}
which happens in dimension $d=2$ for $\epsilon$ small enough.
Making this {heuristic} rigorous is challenging.
{In the proof, the entropy per unit time of the sequence
of boxes occupied by the walk at intervals of $L$ steps is $o(1/L)$
in the limits used below and plays the role of the confinement cost.
In the heuristic calculation in dimension $d=2$, replacing $O(1/L^2)$
by $o(1/L)$ gives, after optimizing in $L$,}

$$
o(\epsilon)<{{c_{13}}}\epsilon,
$$
{which is enough} to obtain the strict {inequality}
between the quenched and annealed large deviation rate functions.

\smallskip

\subsection{Proof of strict inequality under a perturbation hypothesis}
\label{subsec-strict-entropy}
Here we show that if for each $\epsilon>0$ one is able to find a
perturbation
$\mathbb P_\epsilon$ of the
environmental
law $\mathbb P$ which is at a distance closer than $\epsilon$ to
$\mathbb P$ and which defines a quenched large deviation rate function
smaller than the unperturbed quenched large deviation rate function by $\epsilon$ times a constant, then one has strict inequality between the
annealed and the quenched {rate functions} in a ring centered at the
origin in dimension $d=2$. It turns out that in general this perturbed
environmental law will not be i.i.d. Nevertheless it will be
i.i.d. for
blocks of a certain size.

Let us define then the concept of {\it block product} probability measure.
We say that an environmental law $\mathbb Q$ is a {\it block product
probability measure at scale $K$} for $K\in\mathbb N$ if
 there is a partition of $\mathbb Z^d$, given by the disjoint sets

$$
\left(B_x:=B_\infty\left(xK,\frac{K}{2}\right)\right)_{x\in\mathbb Z^d},
$$
such that the random variables

$$
\omega_{B_x}:=(\omega(z))_{z\in B_x},
$$
are i.i.d. under $\mathbb Q$.
As mentioned in the introduction, note that a random walk in an
ergodic random
environment satisfies
a quenched large deviation principle \cite{V03}. An environment whose
law is a block product law is not ergodic under the action of $\mathbb
Z^d$.
Nevertheless, as explained in the following lemma, it is easy to
see that it still satisfies a quenched large deviation principle.
In what follows, we will say that a sequence $(y_n)$ in $\mathbb Z^d$ is {\it
  admissible}
if there is an $N$ such that for all $n\ge N$,

{
\begin{equation}\label{def-admissible-sequence}
|y_n|_1=n\qquad ({\rm mod}\ 2).
\end{equation}
}

\smallskip

\begin{lemma}
  \label{ergo}
  Consider a random walk in a random environment with
  a law $\mathbb P$ which is uniformly elliptic, stationary
  and ergodic under the action of a finite index subgroup $\Gamma\subset
  \mathbb Z^d$. Then the random walk satisfies a quenched large
  deviation principle with a deterministic rate function
  \(I_q^{\mathbb P}\). Moreover, for \(x\in\mathbb D^\circ\) and an
  admissible sequence \(y_n\) in the sense of
  \eqref{def-admissible-sequence} satisfying \(\sup_n|y_n-nx|_1<\infty\),
  we have $\mathbb P$-a.s.
\[
-\frac1n\log P_{0,\omega}(X_n=y_n)
\longrightarrow I_q^{\mathbb P}(x).
\]
  \end{lemma}

\begin{proof}
Let $F$ be a set of coset representatives for
$\mathbb Z^d/\Gamma$, containing $0$, and let $t_z$ denote
translation of the environment by $z$ (see (\ref{tauz}).
As in \cite[Section~2, p.~1667]{DRSZ26}, define
\[
\overline{\mathbb P}
:=\frac1{|F|}\sum_{z\in F}\mathbb P\circ t_z^{-1}.
\]
This law is uniformly elliptic, stationary under all lattice
translations and ergodic.
The quenched large deviation principle and point-to-point limit under
$\overline{\mathbb P}$ follow from
\cite[Theorem~2.3]{V03} and
\cite[Theorem~4.3]{RS14}, respectively.
Furthermore, by the uniform ellipticity assumption, we can
take the point-to-point limit along an admissible sequence
as defined in \eqref{def-admissible-sequence},
satisfying the closeness requirement.
Finally, since $0\in F$,
\[
\mathbb P\le |F|\,\overline{\mathbb P}.
\]
Both conclusions therefore hold
with the same  rate function.
\end{proof}
\smallskip

\noindent Lemma \ref{ergo} will be used to prove the following
proposition.

\smallskip

\begin{proposition}\label{si-entropy-criterion}
  Suppose $d=2$ and $\mathbb P$ is i.i.d. and uniformly elliptic.
  Let $x\in\mathbb D^o$. Assume that
there exist $g>0$ and $\epsilon_0>0$ and a $K>0$, such that
for every $0<\epsilon<\epsilon_0$
there is a block product  probability measure $\mathbb P_\epsilon$ at
scale $K$
such that

\begin{enumerate}[(i)]

  \item For every finite $A\subset\mathbb Z^2$ there is a constant
    $C_{12}(A)>0$
    such that for every $0<\epsilon<\epsilon_0$,

    $$
    \left\|\frac{d\mathbb P^{A}_\epsilon}{d\mathbb
        P^{A}}-1\right\|_{L^\infty(\mathbb P^{A})}\le
    C_{12}(A)\epsilon,
    $$

  \item For every $0<\epsilon<\epsilon_0$,
    \begin{equation}
      \label{si-rate-decrease}
      I_q^{\mathbb P}(x)-I_q^{\mathbb P_\epsilon}(x)\ge g\epsilon.
      \end{equation}

\end{enumerate}
Then

$$I_q^{\mathbb P}(x)>I_a^{\mathbb P}(x).$$
\end{proposition}

\begin{proof}
Set $C_{12}:=C_{12}(B_0)$.
We follow the heuristic argument of Section~\ref{subsec-strict-heuristic}.
The gain is given by \eqref{si-rate-decrease}: the perturbation lowers
the quenched rate function by at least a constant times the size of
the perturbation. To estimate the cost, we use a space-time coarse
graining at scale $L$, grouping the paths according to the boxes
they occupy at regularly spaced times. Each sequence of boxes
determines a tube containing the corresponding paths. We change
the environment law separately in each tube and sum over all sequences,
thereby retaining all paths that reach the endpoint. The resulting
bound \eqref{si-box-comparison} has two costs: one for changing the
environment law inside a tube and one controlled by the entropy of
the sequence of boxes. In dimension two, we can choose the scale
of the coarse graining so that the sum of these costs is smaller
than the gain.

  \smallskip
  \noindent\textit{Step 1. Sausage decomposition.}
  Here we will define a space-time coarse-graining which will enable us
to decompose {the paths} of the random walks into disjoint groups of
paths,
each one corresponding to the event that the random walk is
constrained to move inside a given {\it sausage}, which
is {essentially a space-time} set of points ending at $nx$ at time $n$,
and following a sequence of space points chosen
 at times $0,L,2L,\ldots, mL$, {with} $m=\lfloor n/L\rfloor$.
Fix integers $n\ge L\ge1$ and
 $u\in\{0,\ldots,L-1\}^d$ and define
the boxes
\[
 B_z(u)=Lz-u+\{0,\ldots,L-1\}^d,\qquad z\in\mathbb Z^d.
\]
    Here $B_z(u)=B_z-u$, where the
cubes $B_z$ were defined in \eqref{nf-cubes}.
Also  for $j=0,1,\ldots, m${,}
we define $x_j$ as the index of the box {containing} $X_{jL}$, so that

$$
X_{jL}\in B_{x_j}(u),\qquad x_0=0.
$$
Now define

$$
\Gamma:=(\mathbb Z^d)^m,
$$
as the set of $m$-tuples in which the random $m$-tuple
$\gamma:=(x_1,\ldots,x_m)$ takes values.
For each $\gamma=(x_1,\ldots, x_m)$, we define a {\it sausage} centered
at $Lx_0,\ldots,Lx_m$ as
the set
of sites at a distance smaller than or equal to $2L$ from one of these
points in the $\ell^\infty$ norm,

$$
\mathcal T_\gamma=\{y\in\mathbb Z^d: |y-Lx_j|_\infty\le 2L, \ {\rm
  for}\ {\rm some}\ 0\le j\le m\}.
$$
Now, for $\gamma=(x_1,\ldots,x_m)\in\Gamma$ and $r\ge 2d$, set
\[
 Z_\gamma(\omega):=L^{-d}\sum_{u\in\{0,\ldots,L-1\}^d}P_{0,\omega}
 \bigl(X_n\in B_2(nx,r),\ X_{jL}\in B_{x_j}(u)\text{ for }0\le j\le m\bigr).
\]
Note that
\begin{equation}
  \label{zg}
 P_{0,\omega}(X_n\in B_2(nx,r))
 =\sum_{\gamma\in\Gamma}Z_\gamma(\omega).
\end{equation}
Furthermore,
$Z_\gamma$ depends only on the environment at sites
in $\mathcal T_\gamma$, and
\[
 |\mathcal T_\gamma|\le 5^dnL^{d-1}+5^dL^d.
\]

\medskip
\noindent\textit{Step 2.} Let \(\mathbb P_\epsilon\) be the block
probability measure of the assumption of the statement of the proposition, and write \(\mathbb E_\epsilon\) for expectation with respect to \(\mathbb P_\epsilon\).
Here we will use the sausage decomposition to prove that for all sufficiently small
$\epsilon>0$, every $\eta>0$, and all integers $n\ge L\ge1$,

\begin{equation}\label{si-finite-comparison}
\begin{aligned}
\log P_0(X_n\in B_2(nx,r))
\ge{}&\mathbb E_\epsilon\log P_{0,\omega}(X_n\in B_2(nx,r))\\
&-\mathbb E_\epsilon\sum_{\gamma\in\Gamma}
     \pi_\omega(\gamma)\log R_\gamma,
\end{aligned}
\end{equation}
where
\begin{equation}
  \label{pir}
 \pi_\omega(\gamma)=
 \frac{Z_\gamma(\omega)}{P_{0,\omega}(X_n\in B_2(nx,r))},
 \qquad
R_\gamma(\omega)
=
\prod_{y\in\mathbb Z^d, B_y\cap\mathcal T_\gamma\ne 0}
\frac{d\mathbb P_\epsilon^{B_y}}{d\mathbb P^{B_y}}(\omega_{B_y}),
\end{equation}
To prove (\ref{si-finite-comparison}), first note that since $Z_\gamma$ depends only on the
environment in $\mathcal T_\gamma$,
$\mathbb E Z_\gamma=\mathbb E_\epsilon[Z_\gamma/R_\gamma]$.
Therefore, by the definition (\ref{pir}) of $\pi_\omega$ and \eqref{zg},
\[
 P_0(X_n\in B_2(nx,r))
 =\mathbb E_\epsilon\sum_{\gamma\in\Gamma}
 \pi_\omega(\gamma)\frac{P_{0,\omega}(X_n\in B_2(nx,r))}{R_\gamma}.
\]
Apply Jensen's inequality first to the expectation and then to the
sum with weights $\pi_\omega(\gamma)$. This gives
\[
 \log P_0(X_n\in B_2(nx,r))
 \ge\mathbb E_\epsilon\sum_{\gamma\in\Gamma}
       \pi_\omega(\gamma)\log
       \frac{P_{0,\omega}(X_n\in B_2(nx,r))}{R_\gamma}.
\]
Since $\sum_\gamma\pi_\omega(\gamma)=1$, this proves
\eqref{si-finite-comparison}.

\medskip
\noindent\textit{Step 3.} We now prove that there is a constant $C_{13}>0$
such that, for all sufficiently small $\epsilon>0$, every $\eta>0$,
and all integers $n\ge L\ge1$,
\begin{equation}\label{si-box-comparison}
\begin{aligned}
\log P_0(X_n\in B_2(nx,r))
\ge{}&\mathbb E_\epsilon\log P_{0,\omega}(X_n\in B_2(nx,r))\\
&-\underbrace{\sum_\gamma q_{n,L,\epsilon}(\gamma)\,
    |\mathcal T_\gamma|\,H(\mathbb
    P^{B_0}_\epsilon\mid\mathbb P^{B_0})}_{A_1}\\
&-\underbrace{\frac{S(q_{n,L,\epsilon})}{\eta}}_{A_2}
-\underbrace{C_{13}\eta\epsilon^2\sum_\gamma q_{n,L,\epsilon}(\gamma)
     |\mathcal T_\gamma|}_{A_3},
\end{aligned}
\end{equation}
where $q_{n,L,\epsilon}(\gamma)=\mathbb E_\epsilon\pi_\omega(\gamma)$.
To prove \eqref{si-box-comparison}, it suffices by
\eqref{si-finite-comparison} to bound
$\mathbb E_\epsilon\sum_\gamma\pi_\omega(\gamma)\log R_\gamma$.
For $q_{n,L,\epsilon}(\gamma)>0$, Jensen's inequality with density
$\pi_\omega(\gamma)/q_{n,L,\epsilon}(\gamma)$ gives
\[
\begin{aligned}
q_{n,L,\epsilon}(\gamma)\log\mathbb E_\epsilon R_\gamma^\eta
&\ge \mathbb E_\epsilon\left[
\pi_\omega(\gamma)
\log\frac{q_{n,L,\epsilon}(\gamma)R_\gamma^\eta}
         {\pi_\omega(\gamma)}\right]\\
&=\eta\mathbb E_\epsilon[\pi_\omega(\gamma)\log R_\gamma]
 -\mathbb E_\epsilon\left[
 \pi_\omega(\gamma)
 \log\frac{\pi_\omega(\gamma)}{q_{n,L,\epsilon}(\gamma)}
 \right].
\end{aligned}
\]
Summing over $\gamma$ and using
\[
\mathbb E_\epsilon\sum_\gamma\pi_\omega(\gamma)
\log\frac{\pi_\omega(\gamma)}{q_{n,L,\epsilon}(\gamma)}
=S(q_{n,L,\epsilon})-\mathbb E_\epsilon S(\pi_\omega)
\le S(q_{n,L,\epsilon}),
\]
we obtain
\[
\mathbb E_\epsilon\sum_\gamma\pi_\omega(\gamma)\log R_\gamma
\le \frac{S(q_{n,L,\epsilon})}{\eta}
 +\frac{1}{\eta}\sum_\gamma q_{n,L,\epsilon}(\gamma)
                    \log\mathbb E_\epsilon R_\gamma^\eta.
                  \]
                  Notice the presence of the power $\eta$ in the
                  second term of the right-hand side. We will remove
                  it in what follows. Write

                  $$
                  r_\epsilon=\frac{d\mathbb P^{B_0}_\epsilon}{d\mathbb P^{B_0}}
                  $$
                  and set
\[
 f_\epsilon(t)=\log\int r_\epsilon^t\,d\mathbb P^{B_0}_\epsilon,\qquad t\ge0.
\]
Then $f_\epsilon(0)=0$. Also note that
\[
 f_\epsilon'(0)=H(\mathbb P^{B_0}_\epsilon\mid\mathbb P^{B_0}).
\]
The second derivative $f_\epsilon''(t)$ is the variance of
$\log r_\epsilon$ under the probability measure
\[
 \frac{r_\epsilon^t\,d\mathbb P^{B_0}_\epsilon}
      {\int r_\epsilon^t\,d\mathbb P^{B_0}_\epsilon}.
\]
Since $|\log r_\epsilon|\le C_{14}\epsilon$ with $C_{14}:=2C_{12}$ for sufficiently small $\epsilon$, we have
$f_\epsilon''(t)\le C_{13}\epsilon^2$ for all $t\ge0$ with $C_{13}:=C_{14}^2$. Thus
\[
 f_\epsilon'(t)\le f_\epsilon'(0)+C_{13}t\epsilon^2
 =H(\mathbb P^{B_0}_\epsilon\mid\mathbb P^{B_0})+C_{13}t\epsilon^2.
\]
Averaging over $[0,\eta]$ and using block independence gives
\[
 \frac{1}{\eta}\log\mathbb E_\epsilon R_\gamma^\eta
 =\frac{\#\{y\in\mathbb Z^d:B_y\cap\mathcal T_\gamma\ne\varnothing\}}{\eta}
    \int_0^\eta f_\epsilon'(t)\,dt.
\]
The blocks are disjoint, and each block counted in this formula
contains at least one site of $\mathcal T_\gamma$. Hence the number
of blocks is at most $|\mathcal T_\gamma|$, and we obtain
\[
 \frac{1}{\eta}\log\mathbb E_\epsilon R_\gamma^\eta
 \le |\mathcal T_\gamma|
 \bigl(H(\mathbb P^{B_0}_\epsilon\mid\mathbb P^{B_0})
       +C_{13}\eta\epsilon^2\bigr).
\]
Inserting this bound in the estimate of the weighted sum of
$\log R_\gamma$ gives \eqref{si-box-comparison}.

\medskip
\noindent\textit{Step 4. Bound on $A_3$.}
The volume bound in Step 1 and $n\ge L$ give
$|\mathcal T_\gamma|\le 50nL$ in dimension two. Since
$\sum_\gamma q_{n,L,\epsilon}(\gamma)=1$, we obtain
\begin{equation}\label{si-bound-a3}
A_3=C_{13}\eta\epsilon^2\sum_\gamma q_{n,L,\epsilon}(\gamma)
|\mathcal T_\gamma|
\le nC_{15}\eta\epsilon^2 L,\qquad C_{15}:=50C_{13}.
\end{equation}

\medskip

\noindent\textit{Step 5. Bound on the relative entropy term $A_1$.}
Using $\log r_\epsilon\le r_\epsilon-1$,
note that

$$
H(\mathbb P^{B_0}_\epsilon|\mathbb P^{B_0}) =\int r_\epsilon\log r_\epsilon\,d\mathbb P^{B_0}
 \le\int r_\epsilon(r_\epsilon-1)\,d\mathbb P^{B_0}
 =\int(r_\epsilon-1)^2\,d\mathbb P^{B_0}
 \le C_{16}\epsilon^2,\qquad C_{16}:=C_{12}^2.
$$
The volume bound in Step 1 and $n\ge L$ give
$|\mathcal T_\gamma|\le 50nL$ in dimension two. Since
$\sum_\gamma q_{n,L,\epsilon}(\gamma)=1$, we obtain
\begin{equation}\label{si-bound-a1}
 A_1
 =H(\mathbb P^{B_0}_\epsilon\mid\mathbb P^{B_0})
  \sum_\gamma q_{n,L,\epsilon}(\gamma)|\mathcal T_\gamma|
 \le 50n C_{16}\epsilon^2 L.
\end{equation}

\medskip
{\noindent\textit{Step 6. Bound on the Shannon entropy term $A_2$.}
  Here we will obtain an upper bound on the Shannon entropy term
  $A_2=S(q_{n,L,\epsilon})/\eta$ in
  \eqref{si-box-comparison}.}
 Fix an integer \(k\ge4\). There is a fixed \(\eta\ge1\) such that,
 for arbitrarily small \(\epsilon>0\),
\[
L=\left\lfloor\frac{g}{200(C_{13}+C_{16})\eta\epsilon}\right\rfloor
\]
we have that
\begin{equation}
  \label{si-bound-a2}
\liminf_{n\to\infty}
\frac{A_2(n)}{ n}
\le
\frac{C_{17}(d)}{\eta L}\frac{\log(k+1)}{\sqrt{k}},
\end{equation}

\noindent We  will subdivide the proof of \eqref{si-bound-a2} into four
steps.

\medskip

\noindent {\it Substep 6(a). Construction of stationary increments.}
Define for $1\le i\le n$ the increments:

$$
\Delta X_i:=X_i-X_{i-1}.
  $$
  Under the  law
  $$
  \mathbb E_\epsilon [P_{0,\omega}(\cdot |X_n\in
  B_2(nx,r))],
  $$ these increments are not stationary. As a way of
  reducing
  the size of the Shannon entropy, we will need to extract a
  stationary
  sequence of increments from this sequence. First, we sample
  them uniformly on a long time interval. To do this, fix $l\ge 1$
  and let $T_n$ be uniform on $\{0,1,\ldots, n-l\}$ but independent of
  $\mathbb P_\epsilon$. Now look at the random variable

  $$
(\Delta X_{T_n+1},\ldots, \Delta X_{T_n+l})
$$
under the joint law of $T_n$ and the conditional law of the
increments.
By compactness, their joint law is convergent along a subsequence
$(n_j)$. By {diagonalization} we can assume this subsequence converges
to a law $\mu_\epsilon$. We will call $(Y_1,Y_2,\ldots)$ the canonical
process under this law. Due to the fact that the times $T_n$ are
chosen
uniformly, we can see that this process is stationary under
$\mu_\epsilon$.

\medskip

\noindent {\it Substep 6(b). Shannon entropy reduction.} Now let $U_L$
be a uniform random variable on $\{0,\ldots, L-1\}^d$. Let
$m=\lfloor n/L\rfloor$. We define
for each time $ 0\le j\le  n$, the random variable ${I(j)}$ by
${I(j)}=z$ if and only if $X_j\in B_z(U_L)$. Equivalently,

$$
{I(j)}=\left\lfloor\frac{X_j+U_L}{L}\right\rfloor.
$$
Call $\pi_\omega(\gamma)$ the probability of the event
$({I(L),\ldots,I(mL)})=\gamma$, where the random walk is
distributed according to $P_{0,\omega}(\cdot |X_n\in B_2(nx,r))$ and
as it was
said before $U_L$ is uniform on $\{0,\ldots, L-1\}^d$.
Note that $q_{n,L,\epsilon}(\gamma)=\mathbb E_\epsilon
[\pi_\omega(\gamma)]$.
Therefore, averaging over $\mathbb P_\epsilon$ shows that
$({I(L),\ldots,I(mL)})$ has law $q_{n,L,\epsilon}$, so that

$$
S(q_{n,L,\epsilon})=S({I(L),\ldots,I(mL)}).
$$
(see the definitions (\ref{shannon}) and  (\ref{shannon2})).
Define now

$${\Delta I_j=I(jL)-I((j-1)L)}
$$
for $1\le j\le m$. Note that since
${I(0)}=0$, we can recover the box indices from the differences by
${I(jL)}=\sum_{i=1}^j{\Delta I_i}$. Therefore

$$
S({I(L),\ldots,I(mL)})=S({\Delta I_1,\ldots,\Delta I_m}).
$$
\medskip

\noindent {\it Substep 6(c). Limiting law of consecutive box index
  differences.}
Define:

\[
Y^{(L)}:=Y_{U_L}=
\left(
\left\lfloor
\frac{U_L+\sum_{h=1}^{(j+1)L}Y_h}{L}
\right\rfloor
-
\left\lfloor
\frac{U_L+\sum_{h=1}^{jL}Y_h}{L}
\right\rfloor
\right)_{j=0}^{k-1}.
\]
{
For $i\ge0$ and $j\ge1$ with $jL+i\le n$, define
\[
 \Delta I_j(i):=I(jL+i)-I((j-1)L+i).
\]
}
Note that under the joint law of $T_n$, $U_L$ and the expectation
under $\mathbb E_\epsilon$ of the conditioned quenched law of the
random walk, we have that as $n\to\infty$,
\[
\bigl({\Delta I_j(T_n)}\bigr)_{j=1}^k
\to
Y^{(L)},
\]
where the convergence is in distribution.

\noindent {\it Substep 6(d). Subadditivity of Shannon entropy.}
\begingroup
Let $n\ge kL$, and let $M$ be an integer with
$1\le M\le 1+\lfloor L/2\rfloor$. We will later average over
$i=0,\ldots,M-1$. Write $X=(X_0,\ldots,X_n)$ and denote the joint law
of $X,U_L,T_n$ by $\pr$, where
\[
\pr=
\mathbb E_\epsilon\!\left[
P_{0,\omega}\bigl(X\in\,\cdot\mid X_n\in B_2(nx,r)\bigr)
\right]
\otimes\operatorname{Unif}\bigl(\{0,\ldots,L-1\}^d\bigr)
\otimes\operatorname{Unif}\bigl(\{0,\ldots,n-kL\}\bigr).
\]
Here $\operatorname{Unif}$ denotes the uniform law on the indicated
set. The entropies of variables constructed from $X,U_L,T_n$ are
taken under this law.
For $i=0,\ldots,M-1$ and $0\le j\le m-1$, set
$Z_j(i)=I(jL+i)-I(jL)$. For $1\le j\le m-1$, we have
\[
\begin{aligned}
\Delta I_j(i)-\Delta I_j
&=\bigl[I(jL+i)-I(jL)\bigr]
  -\bigl[I((j-1)L+i)-I((j-1)L)\bigr]\\
&=Z_j(i)-Z_{j-1}(i).
\end{aligned}
\]
Thus $\Delta I_1(i),\ldots,\Delta I_{m-1}(i)$ and
$Z_0(i),\ldots,Z_{m-1}(i)$ determine
$\Delta I_1,\ldots,\Delta I_{m-1}$. Note that both $\Delta I_m$
and each $\Delta I_j(i)$ take values in $\{-1,0,1\}^d$, so that

\begin{equation}
  \label{sdel}
S(\Delta I_m)\le d\log 3 \qquad {\rm and}\qquad S(\Delta I_j(i))\le
d\log 3.
\end{equation}
Hence, applying subadditivity, we obtain
\begin{equation}\label{si-entropy-shift-comparison}
\begin{aligned}
S(\Delta I_1,\ldots,\Delta I_m)
\le{}&S\bigl(\Delta I_1(i),\ldots,\Delta I_{m-1}(i)\bigr)\\
&+\sum_{j=0}^{m-1}S(Z_j(i))+d\log 3.
\end{aligned}
\end{equation}

Fix $i$ and $\ell\in\{1,\ldots,k\}$. In the sequence
$\Delta I_1(i),\ldots,\Delta I_{m-1}(i)$, there are $m-\ell$
terms starting at index $\ell$. Set $q=\lfloor(m-\ell)/k\rfloor$.
For each $r=0,\ldots,q-1$, take the tuple
\[
\bigl(\Delta I_{\ell+rk}(i),\Delta I_{\ell+rk+1}(i),\ldots,
\Delta I_{\ell+(r+1)k-1}(i)\bigr).
\]
The indices outside these tuples are
\[
\underbrace{1,\ldots,\ell-1}_{\ell-1\ {\rm terms}}
\qquad\text{and}\qquad
\underbrace{\ell+qk,\ldots,m-1}_{m-\ell-qk\ {\rm terms}}.
\]
The first count is at most $k-1$. The second is the remainder upon
dividing $m-\ell$ by $k$, so it is also at most $k-1$.
By subadditivity, the entropy of the whole sequence is at most
the sum of the tuple entropies and the entropies of the individual
differences left aside. There are at most $2(k-1)$ differences, so by (\ref{sdel})
 their contribution is at most $2(k-1)d\log 3$.
For each $\ell=1,\ldots,k$, we therefore have
\[
\begin{aligned}
S\!\left(\bigl(\Delta I_j(i)\bigr)_{j=1}^{m-1}\right)
&\le
\sum_{\substack{1\le j\le m-k\\ j\equiv\ell\pmod{k}}}
 S\!\left(\bigl(\Delta I_{j+h}(i)\bigr)_{h=0}^{k-1}\right)
 +2(k-1)d\log 3.
\end{aligned}
\]
We sum these inequalities over $\ell=1,\ldots,k$ and divide by $k$.
Each tuple starting at
$j\in\{1,\ldots,m-k\}$ appears in exactly one bound, namely the one
with $j\equiv\ell\pmod{k}$. This gives
{
\begin{equation}\label{si-entropy-block-average}
\begin{aligned}
&S\!\left(\bigl({\Delta I_j(i)}\bigr)_{j=1}^{m-1}\right)\\
&\quad\le
\frac1k\sum_{j=1}^{m-k}
S\!\left(
\bigl({\Delta I_{j+h}(i)}\bigr)_{h=0}^{k-1}
\right)
+2(k-1)d\log 3,
\end{aligned}
\end{equation}
\par
}We now average the first term of the right-hand side of (\ref{si-entropy-block-average}) over $i=0,\ldots,M-1$.
The term involving the $k$-tuple entropies is
\[
\frac1{kM}\sum_{i=0}^{M-1}\sum_{j=1}^{m-k}
S\bigl((\Delta I_{j+h}(i))_{h=0}^{k-1}\bigr).
\]
For each pair $(i,j)$, put $s=(j-1)L+i$. Then
\[
\Delta I_{j+h}(i)=\Delta I_{h+1}(s),\qquad 0\le h\le k-1.
\]
Each $s$ occurs at most once. Indeed, if $(j-1)L+i=(j'-1)L+i'$,
then $L(j-j')=i'-i$. Since $|i'-i|<L$, we have $i=i'$ and $j=j'$.
Also,
\[
s+kL=(j+k-1)L+i\le(m-1)L+M-1\le n.
\]
Reindexing the double sum by $s$ gives
\[
\begin{aligned}
&\frac1{kM}\sum_{i=0}^{M-1}\sum_{j=1}^{m-k}
 S\bigl((\Delta I_{j+h}(i))_{h=0}^{k-1}\bigr)\\
&\quad=\frac1{kM}
 \sum_{s\in\displaystyle\bigcup_{j=1}^{m-k}
 \{(j-1)L,\ldots,(j-1)L+M-1\}}
 S\bigl((\Delta I_h(s))_{h=1}^{k}\bigr)\\
&\quad\le\frac1{kM}\sum_{s=0}^{n-kL}
 S\bigl((\Delta I_h(s))_{h=1}^{k}\bigr).
\end{aligned}
\]
The last inequality follows from nonnegativity of entropy.

We now combine \eqref{si-entropy-shift-comparison} and
\eqref{si-entropy-block-average}{.}
By concavity, the average of the
entropies over the range of $T_n$, which is $s=0,\ldots,n-kL$, is at most the entropy of the tuple
starting at $T_n$. This gives
\[
\begin{aligned}
S(\Delta I_1,\ldots,\Delta I_m)
\le{}&\frac{n-kL+1}{kM}
 S\bigl(\Delta I_1(T_n),\ldots,\Delta I_k(T_n)\bigr)\\
&+\frac1M\sum_{i=0}^{M-1}\sum_{j=0}^{m-1}S(Z_j(i))
 +(2k-1)d\log 3.
\end{aligned}
\]
By Substep 6(b), the left-hand side is $\eta A_2(n)$. We divide by
$\eta n$ and pass to the limit along the subsequence of Substep 6(a)
with $k,L,M$ fixed. By Substep 6(c), the entropy of the tuple
starting at $T_n$ converges to $S(Y^{(L)})$ since the tuple takes
values in a finite set. Therefore,
\begin{equation}\label{si-entropy-average-shifts}
\liminf_{n\to\infty}\frac{A_2(n)}{n}
\le \frac{S(Y^{(L)})}{\eta kM}
 +\limsup_{n\to\infty}\frac1{\eta nM}
   \sum_{i=0}^{M-1}\sum_{j=0}^{m-1}S(Z_j(i)).
\end{equation}

To bound the last term, fix $i,j$ and condition on $X$. In coordinate
$s$, set $h_s=|(X_{jL+i})_s-(X_{jL})_s|$. After adding the $s$-th
coordinate of $U_L$, the smaller coordinate has a uniform remainder
modulo $L$. The box indices differ in that coordinate exactly when
the remainder is one of $L-h_s,\ldots,L-1$. Summing over the
coordinates gives
\[
\pr(Z_j(i)\ne0\mid X)
\le \frac1L\sum_{s=1}^d h_s
=\frac{|X_{jL+i}-X_{jL}|_1}{L}
\le \frac{i}{L}.
\]
Averaging over $X$ gives
\[
p:=\pr(Z_j(i)\ne0)
=\int \pr(Z_j(i)\ne0\mid X)\,d\pr
\le \frac{i}{L}\le\frac{M-1}{L}.
\]
The mass at zero is $1-p$. Since $i<L$, the remaining mass $p$ is
distributed over at most $3^d-1$ values. For $p>0$, separating the
zero value in the definition of entropy gives
\[
S(Z_j(i))=-p\log p-(1-p)\log(1-p)
+p\,S\bigl(\mathcal L(Z_j(i)\mid Z_j(i)\ne0)\bigr),
\]
where $\mathcal L(Z_j(i)\mid Z_j(i)\ne0)$ is the conditional law under
$\pr$. Its entropy is at most $\log(3^d-1)$. Set
\[
b_d(u)=-u\log u-(1-u)\log(1-u)+u\log(3^d-1),
\qquad 0\le u\le\tfrac12,
\]
with $0\log0=0$. Since $b_d$ is increasing on this interval,
\begin{equation}\label{si-entropy-index-correction}
S(Z_j(i))\le b_d\!\left(\frac{M-1}{L}\right).
\end{equation}
The bound also holds when $p=0$, in which case $S(Z_j(i))=0$.
Since $m/n\to 1/L$, \eqref{si-entropy-index-correction} gives
\[
\limsup_{n\to\infty}\frac1{\eta nM}
\sum_{i=0}^{M-1}\sum_{j=0}^{m-1}S(Z_j(i))
\le \frac1{\eta L}b_d\!\left(\frac{M-1}{L}\right).
\]

In the next substep, we bound $S(Y^{(L)})$ by a constant times
$\log(k+1)$ at the required scale. After taking out $1/(\eta L)$,
the coefficient of $S(Y^{(L)})$ is $L/(kM)$, and the correction term
is bounded using
$b_d(u)\le u(\log(1/u)+1+\log(3^d-1))$ for $0<u\le 1/2$.
Balancing $L/(kM)$ and $M/L$, we take
\[
M=\left\lfloor\frac{L}{\sqrt{k}}\right\rfloor+1.
\]
Then $L/(kM)\le 1/\sqrt{k}$ and $(M-1)/L\le 1/\sqrt{k}\le 1/2$.
Using the bound on the last term in \eqref{si-entropy-average-shifts},
we obtain
\[
\liminf_{n\to\infty}\frac{A_2(n)}{n}
\le
\frac{S(Y^{(L)})+\tfrac12\log k+1+\log(3^d-1)}
{\eta L\sqrt{k}}.
\]
\par
\endgroup

\medskip
\begingroup
\noindent\textit{Step 7. Bound on the entropy of $Y^{(L)}$.} Fix $k\ge4$.
For each $\epsilon$, let $(Y_h)_{h\ge1}$ have the stationary law of
Substep 6(a). Define
\[
F_\epsilon(t)=\epsilon\sum_{h=1}^{t/\epsilon}Y_h,
\qquad t\in\epsilon\mathbb Z_{\ge0},
\]
with the empty sum at $t=0$ equal to zero, and interpolate linearly
between these times. Each interval of duration $\epsilon$ contributes
a displacement $\epsilon Y_h$, so $F_\epsilon$ is $1$-Lipschitz in
the $\ell^1$ norm. By compactness for uniform convergence on compact
intervals, we can choose a sequence of positive values of $\epsilon$
tending to zero along which $F_\epsilon$ converges in distribution to
a process $F$ with $1$-Lipschitz paths. All limits as
$\epsilon\downarrow0$ below are along this sequence.

For $a\ge0$, stationarity of $(Y_h)$ implies that the path
$F_\epsilon(\epsilon\lfloor a/\epsilon\rfloor+\cdot)
-F_\epsilon(\epsilon\lfloor a/\epsilon\rfloor)$ has the law of
$F_\epsilon$. Replacing $\epsilon\lfloor a/\epsilon\rfloor$ by $a$
changes the path by at most $2\epsilon$ in the $\ell^1$ norm.
Passing to the limit gives
\[
\bigl(F(a+t)-F(a)\bigr)_{t\ge0}
\ \stackrel{\mathrm{law}}{=}\
\bigl(F(t)\bigr)_{t\ge0}.
\]
Since $F$ is Lipschitz, almost every time is a point of differentiability
of almost every path, by Fubini's theorem. The probability that $F$
has a right derivative at $a$ is constant in $a$ by stationarity of
the increments. Thus $V=F'_+(0)$ exists almost surely.

Fix $s>0$ and put $L=\lfloor s/\epsilon\rfloor$. Since $\epsilon L\to s$
as $\epsilon\downarrow0$, the definition of $F_\epsilon$ gives
\[
\left(\frac1L\sum_{h=1}^{jL}Y_h\right)_{j=0}^{k}
=
\left(\frac{F_\epsilon(j\epsilon L)}{\epsilon L}\right)_{j=0}^{k}
\ \xrightarrow{\mathrm{law}}\
\left(\frac{F(js)}s\right)_{j=0}^{k}.
\]
Here the increments on the left have the law corresponding to
$\epsilon$. The independent shift $U_L/L$ converges in distribution to
$U_\infty$, uniform on $[0,1)^d$ and independent of $F$. Define
\[
Y(s)=
\left(
\left\lfloor U_\infty+\frac{F(js)}s\right\rfloor
-
\left\lfloor U_\infty+\frac{F((j-1)s)}s\right\rfloor
\right)_{j=1}^{k}.
\]
Conditional on $F$, each coordinate of $U_\infty+F(js)/s$ has probability
zero of being an integer. Thus taking the integer parts gives
convergence in distribution of $Y^{(L)}$ to $Y(s)$. The tuples take
values in the fixed finite set $(\{-1,0,1\}^d)^k$, so
\[
\lim_{\epsilon\downarrow0}S(Y^{(L)})=S(Y(s)).
\]

As $s\downarrow0$, we have $F(js)/s\to jV$ almost surely for
$0\le j\le k$. The same argument for the integer parts gives
$S(Y(s))\to S(Y(0))$, where
\[
Y(0)=
\bigl(\lfloor U_\infty+jV\rfloor-\lfloor U_\infty+(j-1)V\rfloor\bigr)_{j=1}^{k}.
\]

In one coordinate, the vector $(\lfloor u+jv\rfloor)_{j=0}^{k}$ is
constant on each region cut out by the lines $u+jv=z$, with $z$ an
integer, in $[0,1)\times[-1,1]$. For each $j$, at most $2j+2$ such
lines intersect this rectangle. The total number of lines is therefore
at most $(k+1)(k+2)$. An arrangement of $N$ lines has at most
$1+N(N+1)/2$ regions, since the $r$-th line splits at most $r$
existing regions. Thus there are at most $9(k+1)^4$ possible vectors
in each coordinate outside the lines. The lines have probability zero
because $U_\infty$ is continuous and independent of $V$. Since the
vectors of integer parts in the $d$ coordinates determine $Y(0)$,
we obtain
\[
S(Y(0))\le 4d\log(k+1)+d\log9.
\]

Choose $\eta\ge1$ sufficiently large that
\[
s=\frac{g}{200(C_{13}+C_{16})\eta}
\qquad\text{satisfies}\qquad
S(Y(s))\le S(Y(0))+1.
\]
Keep $\eta$ fixed. For all sufficiently small $\epsilon$ along the
chosen sequence, convergence at this fixed $s$ yields
\[
S(Y^{(L)})\le S(Y(s))+1
\le 4d\log(k+1)+d\log9+2.
\]
Since $L=\lfloor g/[200(C_{13}+C_{16})\eta\epsilon]\rfloor$, this is
the required $O_d(\log(k+1))$ bound for arbitrarily small $\epsilon$
at the prescribed scale.
\par
\endgroup

\medskip
\noindent\textit{Step 8. Conclusion of the proof.}
Combining \eqref{si-box-comparison} of Step 3 with
\eqref{si-bound-a3} of Step 4 and \eqref{si-bound-a1} of Step 5,
dividing by $n$, and using   the entropy bound
\eqref{si-bound-a2} of Step 6, we obtain
\begin{equation*}
I_a^{\mathbb P}(x)
\le I_q^{\mathbb P_\epsilon}(x)
+50(C_{13}+C_{16})\eta L\epsilon^2
+\frac{C_{17}(d)}{\eta L}\frac{\log(k+1)}{\sqrt{k}}.
\end{equation*}
Here the fixed-radius quenched endpoint limit follows from
Lemma~\ref{ergo}.
Uniform ellipticity allows passage to expectations.
We also used $C_{15}=50C_{13}$ and $\eta\ge1$.

First choose $k\ge4$ large enough that
\[
\frac{400C_{17}(d)(C_{13}+C_{16})}{g}
\frac{\log(k+1)}{\sqrt{k}}\le \frac g4.
\]
Then fix $\eta\ge1$ so that, with
\[
L=\left\lfloor\frac{g}{200(C_{13}+C_{16})\eta\epsilon}\right\rfloor,
\]
the entropy limit along the sequence in Step 7 satisfies
\[
\lim_{\epsilon\downarrow0}S(Y^{(L)})\le S(Y(0))+1.
\]
Step 7 guarantees this choice of $\eta$.

With $\eta$ fixed, choose $\epsilon>0$ among the arbitrarily small
values for which the bound in Step 6 holds. Choose it small enough
that the formula for $L$ gives
\[
\frac{g}{400(C_{13}+C_{16})\epsilon}
\le \eta L
\le \frac{g}{200(C_{13}+C_{16})\epsilon}.
\]
The upper bound on $\eta L$ gives an environment cost of at most
$g\epsilon/4$. The lower bound on $\eta L$ and the choice of $k$
give an entropy cost of at most $g\epsilon/4$. By the gain hypothesis
\eqref{si-rate-decrease},
\[
I_a^{\mathbb P}(x)
\le I_q^{\mathbb P_\epsilon}(x)+\frac{g\epsilon}{2}
\le I_q^{\mathbb P}(x)-\frac{g\epsilon}{2}
< I_q^{\mathbb P}(x).
\]
\end{proof}

\medskip
\subsection{Variational expression of the quenched large deviation
  rate function}
\label{subsec-variational-representation}

Following Zerner \cite{Z98}, we establish the identity
\eqref{lyapunov-rate-representation} presented in
Section~\ref{section-nr}, giving a variational expression for the
quenched large deviation rate function in terms of the quenched
Lyapunov exponents.
\medskip
\begin{lemma}
\label{lem-variational-representation}
Consider a random walk in a random environment with law
$\mathbb P$ which is uniformly elliptic,
stationary and ergodic under translations by a subgroup
$\Gamma\subset\mathbb Z^d$ of finite index.
Let $(\beta_\lambda)_{\lambda\ge 0}$ denote the quenched Lyapunov
exponents defined by \eqref{lyapunov-exponent-definition}. Then
\[
 I_q(x)
 =I_q(0)+\sup_{\lambda\ge0}
       \{\beta_\lambda(x)-\lambda\},
 \qquad |x|_1<1.
\]
\end{lemma}

\begingroup

\begin{proof}
Put $c:=I_q(0)$ and write
\[
  p_k(u,v):=P_{u,\omega}(X_k=v),
  \]

and recall the definition \eqref{z-hitting-notation} for $Z_{\lambda,y}$,
\[
 Z_{\lambda,y}
 =E_{0,\omega}[e^{(c-\lambda)H_y};\,H_y<\infty].
\]
\medskip
\noindent\textit{Step 1.}
Here we note that, for every $\lambda>0$,
$y\in\mathbb Z^d$ and integer $N\ge0$,
\begin{equation}
\label{vr-endpoint-comparison}
 \sup_{k\ge0}e^{(c-\lambda)k}p_k(0,y)
 \le Z_{\lambda,y}
 \le\sum_{k\ge0}e^{(c-\lambda)k}p_k(0,y),
\end{equation}
and
\begin{equation}
\label{vr-time-tail}
 \sum_{k\ge N}e^{(c-\lambda)k}p_k(0,y)
 \le
 \frac{\exp\!\left\{(\log(1/\kappa)-c)|y|_1-\lambda N\right\}}
 {1-e^{-\lambda}}.
\end{equation} The upper bound in the first identity \eqref{vr-endpoint-comparison} follows by
decomposing $\{H_y<\infty\}$ according to the value of $H_y$.
The lower bound follows from the strong Markov property and
the return estimate $p_j(y,y)\le e^{-cj}$.
The second one (\ref{vr-time-tail}) follows from the quenched
large deviation principle of Lemma~\ref{ergo}
and uniform ellipticity which give
\[
 \kappa^{|y|_1}p_k(0,y)
 \le p_{k+|y|_1}(0,0)
 \le e^{-c(k+|y|_1)}.
\]
Multiplying by $e^{(c-\lambda)k}$ and summing over $k\ge N$
proves \eqref{vr-time-tail}.

\medskip
\noindent\textit{Step 2.}
Here we will establish that, for every $\lambda>0$ and nonzero
rational $x$ with $|x|_1<1$,
\begin{equation}
\label{vr-time-infimum}
 \beta_\lambda(x)
 =\inf_{t>0}
 \left\{t[I_q(x/t)-c]+\lambda t\right\},
\end{equation}
where $I_q$ is infinite outside $\{|v|_1\le1\}$.
Take $n$ such that $nx\in\mathbb Z^d$.
The point-to-point limit of Lemma~\ref{ergo},
together with uniform ellipticity, gives
\[
 -\frac1n\log\!\left[
 e^{(c-\lambda)k}p_k(0,nx)
 \right]
 \longrightarrow
 t[I_q(x/t)-c]+\lambda t
\]
whenever $k/n\to t>|x|_1$, along times $k$ satisfying
$|nx|_1\equiv k\pmod 2$, as in \eqref{def-admissible-sequence}.
The Laplace principle gives

\[
\begin{aligned}
&\lim_{n\to\infty}
-\frac1n\log\!\left(
\sup_{0\le k\le Tn}
e^{(c-\lambda)k}p_k(0,nx)
\right)\\
&\qquad=
\lim_{n\to\infty}
-\frac1n\log\!\left(
\sum_{0\le k\le Tn}
e^{(c-\lambda)k}p_k(0,nx)
\right)\\
&\qquad=
\inf_{|x|_1\le t\le T}
\{t[I_q(x/t)-c]+\lambda t\}.
\end{aligned}
\]
Apply the comparison \eqref{vr-endpoint-comparison} from Step 1
with $y=nx$. The tail bound \eqref{vr-time-tail}, with
$N=\lceil Tn\rceil$, controls the terms with $k\ge Tn$ and
permits $T\to\infty$. Taking logarithmic limits gives
\eqref{vr-time-infimum}.

\medskip
\noindent\textit{Step 3.}
The assertion follows from the preceding identity and the
biconjugation
theorem \cite[Theorem 12.2]{Rock70}, applied to the lower semicontinuous convex function \(F_x(t):=t[I_q(x/t)-I_q(0)]\) for \(t>0\), extended by \(+\infty\) for \(t\le0\). Since \(F_x\) is nonincreasing, the supremum can be restricted to \(\lambda\ge0\), with \(\lambda=0\) included by continuity.
\end{proof}
\endgroup

\medskip

\subsection{A block perturbation decreasing the quenched rate function}
\label{subsec-strict-block-perturbation}
Here we verify the perturbation hypothesis of Proposition
\ref{si-entropy-criterion}.  To do this we will construct a block
product law {satisfying} the required properties of this proposition.
Here we will show how to define for $\epsilon>0$ small enough a
family of block product probability measures $\mathbb P_\epsilon$ at
scale $K$, where $K$ will be a constant independent of $\epsilon$.
To get an idea about how the perturbation is performed we list some
properties
of these block product measures: $(i)$ the only sites which suffer a
perturbation
in the measure $\mathbb P$ will be the centers of the blocks of size
$K$; $(ii)$ therefore the law of the environment at points different
from the center will be an i.i.d. law under $\mathbb P_\epsilon$;
$(iii)$
the perturbation of the centers will occur only when the sites
different from the center have a configuration which is close, in a
sense that will be made precise, to realizers of the quenched rate
function at $0$.

\medskip

\begin{proposition}\label{si-block-gain-proposition}
Let $d=2$, and let $\mathbb P$ be an i.i.d. uniformly elliptic,
non-nestling and non-flat environmental law. There exist
$\epsilon_0,r_0>0$ and a $K>0$ such that for every
$0<\epsilon<\epsilon_0$
there is a block product probability measure
$\mathbb P_\epsilon$ at scale $K$, such that the following assertions hold.

\begin{itemize}

  \item[(i)]  For every finite $A\subset\mathbb Z^2$, there is a {constant}
    $C_{18}(A)>0$ such that for every $0<\epsilon<\epsilon_0$,

\begin{equation}\label{si-block-density-bound}
 \left\|\frac{d\mathbb P_\epsilon^{A}}{d\mathbb P^{A}}-1
 \right\|_\infty\le C_{18}(A)\epsilon.
\end{equation}

\item[(ii)] There is a constant $c_{14}>0$ such that for every $0<\epsilon\le\epsilon_0$ and
$0<|x|_1<r_0$,
\begin{equation}\label{si-block-rate-gain}
 I_q^{\mathbb P}(x)-I_q^{\mathbb P_\epsilon}(x)
 \ge c_{14}\epsilon|x|_1.
\end{equation}

\end{itemize}
\end{proposition}

\begin{proof}
We use $\theta_*,L_*$ and $c=-\log L_*>0$ from Section
\ref{subsec-nonflat-preliminaries}{.}
{Recall also the definition of $\Lambda_p$ in \eqref{lambdap}.}
Thus

\begin{equation}
  \label{plambda}
  \Lambda_p(\theta_*)\le L_*\qquad {\rm for}\  p\in{\mathcal S_{\mathbb P}}.
\end{equation}
 All walk expectations below are
under the  quenched laws $(P_{x,\omega})_{x\in\mathbb Z^d}$ of the
random walk.

\medskip
\noindent\textit{Step 1. Definition of the perturbed law at the first spatial scale.}
By non-flatness, choose $\delta>0$ such that
${\mathbb P(\Lambda_{{\omega(0)}}(\theta_*)\le(1-\delta)L_*)}>0$.
Fix

\begin{equation}
  \label{taukd}
  0<\tau<\kappa\delta/4
\end{equation}
and define
\[
 \mathcal A_+=\{p\in\mathcal S_{\mathbb P}:
                   \Lambda_p(\theta_*)>(1-\tau)L_*\},\qquad
 \mathcal A_-=\{p\in{\mathcal S_{\mathbb P}}:
                   \Lambda_p(\theta_*)\le(1-\delta)L_*\}.
\]
{We have $\mathbb P({\omega(0)}\in\mathcal A_\pm)>0$}: for $\mathcal A_+$ this
follows from $\max_{p\in{\mathcal S_{\mathbb P}}}
\Lambda_p(\theta_*)=L_*$, and for $\mathcal A_-$ from the choice
of $\delta$.

Let $R\ge1$ be an integer {  and let $\alpha>0$. We will choose $R$
and $\alpha$ in Step 2.}

{Write a point of realization as
$p^*=\sum_{i=1}^N t_i p_i$, where
$p_i\in{\mathcal S_{\mathbb P}}$, $t_i>0$, and $\sum_i t_i=1$.
Every $p_i$ satisfies $\Lambda_{p_i}(\theta_*)=L_*$, since their
weighted average has this value and none has a larger value.
The coefficients
\[
 a_i(e)=L_*^{-1}e^{\theta_*\cdot e}p_i(e),\qquad
 a(e)=\sum_i t_i a_i(e)
\]
sum to one. Moreover,
$a(e_j)=a(-e_j)=\sqrt{p^*(e_j)p^*(-e_j)}/L_*$.
Let $f$ be the potential kernel of the homogeneous planar walk
with transition probabilities $a(e)$. It is nonnegative, vanishes
at zero, tends to infinity, and satisfies
\begin{equation}
  \label{fkernel}
 \sum_e a(e)f(z+e)=f(z),\qquad z\ne0;
\end{equation}
see \cite[Section 4.4.1]{LL10}. For each $z\ne0$, choose
$p_z$ among $p_1,\ldots,p_N$ so that
\begin{equation}
  \label{harmo}
 \sum_e L_*^{-1}e^{\theta_*\cdot e}p_z(e)f(z+e)\le f(z).
\end{equation}
By (\ref{fkernel}) such a choice exists. Set $p_0=p_1$ and

\begin{equation}
  \label{omegas}
  \omega^*(z)=p_z
  \end{equation} for every $z$.}

Define
\[
 E=\bigcap_{z\in {{B_\infty(0,R)}}\setminus\{0\}}
       \{\|{\omega(z)}-\omega^*(z)\|_\infty<\alpha\}.
\]
For any such choice, $E$ has positive probability and does not
involve the transition vector at zero.
Choose an odd $K$ with ${B_\infty(0,R)}\subset
  B_0$. Note that

\begin{equation}
  \label{identityp}
  \mathbb P_\epsilon^{B_0}=\mathbb P^{B_0}+\epsilon\bigl(
 \mathbb P^{B_0}(\,\cdot\mid E,\ {\omega(0)}\in\mathcal A_+)-
 \mathbb P^{B_0}(\,\cdot\mid E,\ {\omega(0)}\in\mathcal A_-)\bigr).
\end{equation}
Therefore the density of $\mathbb P_\epsilon^{B_0}$ with respect to ${\mathbb P^{B_0}}$ is $1+\epsilon\psi$, where
\[
 \psi=\frac{\mathbf1_E}{{\mathbb P^{B_0}(E)}}
 \left(\frac{\mathbf1_{\{{\omega(0)}\in\mathcal A_+\}}}{{\mathbb P({\omega(0)}\in\mathcal A_+)}}
       -\frac{\mathbf1_{\{{\omega(0)}\in\mathcal A_-\}}}{{\mathbb P({\omega(0)}\in\mathcal A_-)}}\right).
\]
Set
$C_{18}={\mathbb P^{B_0}(E)}^{-1}\max\{{\mathbb P({\omega(0)}\in\mathcal A_+)}^{-1},{\mathbb P({\omega(0)}\in\mathcal A_-)}^{-1}\}$ and
$\epsilon_0=(2C_{18})^{-1}$.
For $0\le\epsilon\le\epsilon_0$, this density lies between $1/2$ and
$3/2$. Define $\mathbb P_\epsilon$ by requiring that the random vectors
\[
 \bigl({\omega(Ky+z)}\bigr)_{z\in B_0},\qquad y\in\mathbb Z^2,
\]
are independent and have common law ${\mathbb P_\epsilon^{B_0}}$. Write $\mathbb E_\epsilon$
for expectation under $\mathbb P_\epsilon$.
{
For a finite set $A$, let $m(A)$ be the number of blocks meeting $A$.
By block independence, integrating out the environment variables at sites
outside $A$ in these blocks gives
\[
\left\|\frac{d\mathbb P_\epsilon^A}{d\mathbb P^A}-1\right\|_\infty
\le (1+C_{18}\epsilon)^{m(A)}-1
\le m(A)C_{18}(3/2)^{m(A)-1}\epsilon.
\]
This proves \eqref{si-block-density-bound} with
$C_{18}(A)=m(A)C_{18}(3/2)^{m(A)-1}$.
}
Also, note that the joint law at all noncentral sites remains the original product
law.

\medskip
\noindent\textit{Step 2. The local comparison on $E$.}
{
We recall the notation $Z^V_{\lambda,y}$ and $Z_{\lambda,y}$
introduced in \eqref{z-hitting-notation}, at
{the end of Section}~\ref{section-nr}}:
{for $\lambda\ge0$ and $y\in\mathbb Z^2$, and for $V\subset\mathbb Z^2$, define
\begin{equation}\label{defup}
\begin{gathered}
 Z^V_{\lambda,y}(\omega)
 =E_{0,\omega}[L_*^{-H_y}e^{-\lambda H_y};\ H_y<T_V],
 \qquad Z_{\lambda,y}=Z^{\mathbb Z^2}_{\lambda,y}.
\end{gathered}
\end{equation}}
\noindent  We will now choose an odd $K$ with
 ${{B_\infty(0,R)}}\subset B_0$,
 and also choose  $\alpha$ (the tolerance in
$||\omega(z)-p_z||_\infty\le\alpha$) {and} $\lambda_0$,
independently of $\epsilon$ {and $V$} so that on the event $E$,
{for every subset $V\subseteq\mathbb Z^2$ satisfying $B_\infty(0,R)\subseteq V$,}
for every $p_+\in\mathcal A_+$,
$p_-\in\mathcal A_-$, $0\le\lambda\le\lambda_0$ and {$y\in V\setminus B_\infty(0,R)$ such that there is a nearest-neighbor path
from $0$ to $y$ contained in $V$} we have that

\begin{equation}
  \label{upp}
{\frac{Z^V_{\lambda,y}(\omega^{0,p_+})}
{Z^V_{\lambda,y}(\omega^{0,p_-})}\ge 2}.
\end{equation}
{To prove (\ref{upp}), first note} that for $\lambda\ge0$, the inequality (\ref{plambda}) for $\Lambda_p$ makes
$L_*^{-n}e^{-\lambda n+\theta_*\cdot X_n}$ a nonnegative
supermartingale {under} $P_{z,\omega}$ for all $z\in\mathbb Z^d$.
Note on the other hand that for the environment $\omega^*$ defined in
(\ref{omegas}), it is a martingale under $P_{z,\omega^*}$
for all $z\in\mathbb Z^d$.

{We recall the definition of the exit times in
\eqref{exit-time-notation} at the end of Section~\ref{section-nr}.
Throughout this section we adopt the convention
\[
 T_R:=T_{{B_\infty(0,R)}}.
\]
We recall the definition of the hitting times in
\eqref{hitting-time-notation} at the end of Section~\ref{section-nr}.}
For $\sigma_R=H_0\wedge T_R$, since $L_*^{-n}e^{-\lambda
  n+\theta_*\cdot X_n}$ is a martingale under $P_{e,\omega^*}${,} the
optional stopping
theorem and (\ref{harmo}) give
\begin{equation}
  \label{firstid}
 e^{-\theta_*\cdot e}
 E_{e,\omega^*}[L_*^{-\sigma_R}e^{\theta_*\cdot X_{\sigma_R}}]=1
\end{equation}
and

\begin{equation}
  \label{secondid}
 e^{-\theta_*\cdot e}
 E_{e,\omega^*}[L_*^{-\sigma_R}e^{\theta_*\cdot X_{\sigma_R}}
                    f(X_{\sigma_R})]\le f(e).
\end{equation}
Here we also used   that $\sigma_R<\infty$ a.s.
Now,
since $f(X_{H_0})=f(0)=0$, in (\ref{secondid}) the
expectation becomes,

\[
e^{-\theta_*\cdot e}
E_{e,\omega^*}\!\left[
L_*^{-T_R}e^{\theta_*\cdot X_{T_R}}f(X_{T_R});
\,T_R<H_0
\right]\le f(e).
\]
But note that $f(X_{T_R})\ge
\min_{v\in\partial^+B_\infty(0,R)}f(v)$, which implies that

\[
e^{-\theta_*\cdot e}
E_{e,\omega^*}\!\left[
L_*^{-T_R}e^{\theta_*\cdot X_{T_R}};\,T_R<H_0
\right]
\le
\frac{f(e)}
{\min_{v\in\partial^+B_\infty(0,R)}f(v)}.
\]
Using (\ref{firstid}) we obtain

\[
 e^{-\theta_*\cdot e}
 E_{e,\omega^*}[L_*^{-H_0};\ H_0<T_R]
 \ge 1-\frac{f(e)}{\min_{v\in{\partial}{{B_\infty(0,R)}}}f(v)}
 \longrightarrow1.
\]
We can then conclude that there is an {$R$},
a deterministic time $T$, a number $\alpha>0$, and $\lambda_0>0$ such that,
on the event $E$ defined in Step 1,
\begin{equation}\label{si-block-return-estimate}
 e^{-\theta_*\cdot e}
 E_{e,\omega}[L_*^{-H_0}e^{-\lambda(H_0+1)};
                \ H_0<T\land {T_R}]\ge1-\tau,
 \qquad {\rm for}\ {\rm all}\ e\in U,\quad 0\le\lambda\le\lambda_0.
\end{equation}
Now, for each $p\in\mathcal S_{\mathbb P}$ we define the environment
$\omega^{z,p}$  by replacing
only the transition vector at $z$ by $p$, so that

$$
\omega^{z,p}(x)=
\begin{cases}
  \omega(x) &\qquad {\rm for}\ x\ne z\\
  p(z) &\qquad {\rm for}\ x=z
\end{cases}
$$
Suppose $y\notin {{B_\infty(0,R)}}$.
Define
\[
 R_e=E_{e,\omega}[L_*^{-H_0}e^{-\lambda H_0};\ H_0<H_y{\wedge T_V}],\qquad
 F_e=E_{e,\omega}[L_*^{-H_y}e^{-\lambda H_y};\ H_y<H_0{\wedge T_V}].
\]
     Now, note that in the definition of ${Z^V_{\lambda,y}(\omega^{0,p})}$ in (\ref{defup}), the first jump gives a
     factor
     of $L_*^{-1}e^{-\lambda}$. After this jump, the random walk will
     {start}
     afresh from one of the nearest neighbor sites $e\in U$: either it
     reaches $y$ before coming back to $0$, {in which case} the
     remaining
     factor of the expectation is $F_e$, or it reaches $0$ before
     reaching $y$, {in which case} the remaining factor in the
     expectation is ${R_e Z^V_{\lambda,y}(\omega^{0,p})}$.
     {If the walk exits $V$ before either of these hits, its
     contribution to $Z^V_{\lambda,y}$ is zero.} Hence,

     \begin{equation}
       \label{si-block-return-decomposition}
{Z^V_{\lambda,y}(\omega^{0,p})
=L_*^{-1}e^{-\lambda}\sum_{e\in U}p(e)
\bigl(F_e+R_eZ^V_{\lambda,y}(\omega^{0,p})\bigr)}.
     \end{equation}
{From (\ref{si-block-return-decomposition}) we obtain}
\[
 {Z^V_{\lambda,y}(\omega^{0,p})
 =\frac{L_*^{-1}e^{-\lambda}\sum_e p(e)F_e}
            {1-L_*^{-1}e^{-\lambda}\sum_e p(e)R_e}}.
\]
Applying again the optional stopping theorem to the exponential
supermartingale $L_*^{-n}e^{-\lambda n+\theta_*\cdot X_n}$, we  can
prove that
$$
R_e\le e^{\theta_*\cdot e}.
$$
On the other hand, from \eqref{si-block-return-estimate} we see that
on the event $E$,

{
\[
 \{H_0<T\wedge T_R\}\subset\{H_0<H_y\wedge T_V\}.
\]
}
$$
e^{-\lambda}R_e\ge(1-\tau)e^{\theta_*\cdot e}
$$
Consequently, for $p_+\in\mathcal A_+$ and $p_-\in\mathcal A_-$,
the two denominators satisfy
\[
 1-L_*^{-1}e^{-\lambda}\sum_e p_+(e)R_e\le2\tau,\qquad
 1-L_*^{-1}e^{-\lambda}\sum_e p_-(e)R_e\ge\delta.
\]
Uniform ellipticity also gives
$\sum_e p_+(e)F_e\ge\kappa\sum_e p_-(e)F_e$.
Thus, from the condition (\ref{taukd}) of Step 1 on $\tau$ and $\delta$, we see
that
${\frac{Z^V_{\lambda,y}(\omega^{0,p_+})}
{Z^V_{\lambda,y}(\omega^{0,p_-})}\ge\kappa\delta/(2\tau)\ge2}$.
This proves (\ref{upp}).

\medskip
\noindent\textit{Step 3. A second spatial scale.}
We keep $K$ as chosen in Step 2.
Let $M$ be an odd integer.
Partition $\mathbb Z^2$ into the larger blocks
\[
\mathcal B_z
=B_\infty(KMz,KM/2)
=\bigcup_{y\in B_\infty(Mz,M/2)}B_y,
\qquad z\in\mathbb Z^2.
\]
We will call these blocks {\it second scale blocks} and
the blocks of the previous partition with side $K$, {\it
  first scale blocks}.
Each second scale block $\mathcal B_z$ contains
exactly $M^2$ first scale blocks. Call $\mathcal B_z$
occupied if $J_y$ occurs for at least one of its constituent first
scale
blocks.
Our objective here is to prove that

$$
q_\epsilon:=\mathbb P_\epsilon(\mathcal B_0\ {\rm is}\ {\rm not}\ {\rm
  occupied})
\le\frac{1}{4096}.
$$
To do this we will show that
\[
\mathbb P_\epsilon\left(
\bigcup_{y\in B_\infty(0,M/2)}J_y
\right)
\ge 1-\frac1{4096}
\]
for every $0\le\epsilon\le\epsilon_0$, where
\[
E_y=
\bigcap_{\substack{z\in\mathbb Z^2\\0<|z|_\infty<R}}
\left\{\|\omega(Ky+z)-p_z\|_\infty<\alpha\right\},
\qquad
J_y=E_y\cap\{\omega(Ky)\in\mathcal A_-\}.
\]
Here $Ky$ is the central site of $B_y$. Thus $J_y$ requires that the
surrounding environment satisfy the conditions of Step 2 and that
the transition vector at the center belong to $\mathcal A_-$.

Set
\[
m_0=\mathbb P(J_0)>0.
\]
By the construction of $\mathbb P_\epsilon$,
\[
\mathbb P_\epsilon(J_y)=m_0-\epsilon\ge\frac{m_0}{2},
\qquad 0\le\epsilon\le\epsilon_0.
\]
Choose an odd integer $M$ so large that
\[
(1-m_0/2)^{M^2}\le\frac1{4096},
\]
 Independence of the environments in the first scale blocks gives
\[
\begin{aligned}
\mathbb P_\epsilon\left(
\bigcup_{y\in B_\infty(0,M/2)}J_y
\right)
&=1-(1-m_0+\epsilon)^{M^2}
\ge1-(1-m_0/2)^{M^2}
\ge\frac1{4096},
\end{aligned}
\]
which proves the asserted bound.

\medskip
\noindent\textit{Step 4. The first-passage percolation count.}
Let us consider the first passage percolation model defined by the
second scale blocks. For each $z\in\mathbb Z^2$, we declare $z$
occupied if the second scale box $\mathcal B_z$ is occupied. Let us
define the random variable $t_z$ equal to $1$ if $z$ is occupied and
$0$
otherwise. For any nearest neighbor path $\pi=(z_0,\ldots,z_n)$ we
define the first passage time from $0$ to $z$ as

$$
T(0,z):=\inf_{\pi=(z_0,\ldots,z_l)\in\Pi(0,z)}\sum_{j=0}^l t_{z_j},
$$
where $\Pi(0,z)$ is the set of nearest neighbor paths defined in
(\ref{nnp2}).
By {Kingman's} subadditive ergodic theorem {\cite{K68}} and
{\cite[Section~11, p.~209]{M12}} we know that there exists a norm $\mu$ defined
on $\mathbb R^2$ such that

$$
\lim_{n\to\infty}\frac{T(0,nz)}{n}=\mu_\epsilon(z),
$$
exists $\mathbb P_\epsilon$-a.s. It follows that
$\mathbb P_\epsilon$-a.s.

$$
\sum_{j=0}^l t_{z_j}\ge \frac{1}{2} \mu_\epsilon(z),
$$
for $|z|_1$ sufficiently large.
Let \(\mu_*\) be the time constant for a first passage percolation
model
where the time costs are Bernoulli random variables of parameter
\(1-1/4096\).
By the bound \(q_\epsilon\le1/4096\) from Step~3 and stochastic
comparison we get that
\[
\mu_\epsilon(z)\ge\mu_*(z).
\]
For a walk trajectory reaching \(y\), let \(M_y\) count the distinct occupied second scale blocks visited before \(H_y\), excluding the block containing \(y\). Write \(z(y)\) for the index of that block. Deleting portions between repeated visits to the same block produces a nearest-neighbor path of indices from \(0\) to \(z(y)\), whose cost is at most \(M_y\). Hence
\[
M_y\ge T(0,z(y)).
\]
Moreover, \(|z(y)|_1\ge |y|_1/(KM)-1\). Consequently, since by
{\cite[Section~11, p.~209]{M12}}, $\mu_*$ is a norm, we conclude that for each \(\epsilon\), \(\mathbb P_\epsilon\)-a.s. there exists \(R_\epsilon(\omega)<\infty\) such that, for every \(|y|_1\ge R_\epsilon(\omega)\) and every path from \(0\) to \(y\),
\[
M_y\ge
\frac{|y|_1}{4KM}
\min_{|u|_1=1}\mu_*(u)>0.
\]

\medskip
\begingroup
\noindent\textit{Step 5. Comparison of block and center visits.}
Let $N_y$ count the number of centers $(Kx)_{x\in\mathbb Z^2}$ visited before $H_y$
for which the event $J_x$ occurs

$$
N_y=\sum_{z\in\mathcal J-\mathcal B_{z(y)}} {\bf 1}(H_z<H_y),
$$
where $\mathcal J=\{xK: x\in\mathbb Z^2, J_x\ {\rm occurs}\}$
, excluding centers in the second scale block
containing $y$. Let
\[
 V=\bigcup_{|v|_\infty\le j}\mathcal B_v,
\]
with $j$ large enough that $y\in V$, and let $T_V$ be its exit time.
For $\lambda\ge0$, define
\[
 Z^V_{\lambda,y}(\omega)
 =E_{0,\omega}[L_*^{-H_y}e^{-\lambda H_y};\ H_y<T_V].
\]
Our principal estimate is that there exists a deterministic constant
$c_{15}>0$ such that, for every $0\le\lambda\le\lambda_0$,
\begin{equation}\label{si-block-center-count}
 \frac{E_{0,\omega}[L_*^{-H_y}e^{-\lambda H_y}N_y;\ H_y<T_V]}
      {Z^V_{\lambda,y}}
 \ge c_{15}
 \frac{E_{0,\omega}[L_*^{-H_y}e^{-\lambda H_y}M_y;\ H_y<T_V]}
      {Z^V_{\lambda,y}}.
\end{equation}
Fix an occupied second scale block $\mathcal B_v\subset V$
not containing $y$. Choose a first scale block
$B_x\subset\mathcal B_v$ for which $J_x$ occurs.
Its center is $Kx$. For each $u\in\mathcal B_v$, fix a
nearest-neighbor path inside $\mathcal B_v$ from $u$ to $Kx$
and back to $u$, of length $\ell(u)\le4KM$.

For each \(u\in\mathcal B_v\), let \(A_u\) be the event that the walk
 follows a shortest path from \(u\) to \(Kx\) and then returns along the same path. Its total length is
\[
\ell(u)=2|u-Kx|_1\le4KM.
\]
By uniform ellipticity note that $P_{u,\omega}(A_u)\ge\kappa^{\ell(u)}$.
Since \(L_*<1\), for \(0\le\lambda\le\lambda_0\),
\[
P_{u,\omega}(A_u)L_*^{-\ell(u)}e^{-\lambda\ell(u)}
\ge(\kappa e^{-\lambda_0})^{4KM}
=:c_{15}>0.
\]
The Markov property at time \(\ell(u)\) gives
\[
\begin{aligned}
&E_{u,\omega}[L_*^{-H_y}e^{-\lambda H_y};
                 \,H_{Kx}<H_y<T_V]\\
&\quad\ge
E_{u,\omega}[L_*^{-H_y}e^{-\lambda H_y};
                 \,A_u,\ H_y<T_V]\\
&\quad=
P_{u,\omega}(A_u)L_*^{-\ell(u)}e^{-\lambda\ell(u)}
E_{u,\omega}[L_*^{-H_y}e^{-\lambda H_y};
                 \,H_y<T_V]\\
&\quad\ge c_{15}
E_{u,\omega}[L_*^{-H_y}e^{-\lambda H_y};
                 \,H_y<T_V].
\end{aligned}
\]
Applying the strong Markov property at \(H_{\mathcal B_v}\), on the event \(H_{\mathcal B_v}<H_y\wedge T_V\), therefore yields

\[
\begin{aligned}
&E_{0,\omega}[L_*^{-H_y}e^{-\lambda H_y}N_y;\ H_y<T_V]\\
&=\sum_v\sum_x
E_{0,\omega}[L_*^{-H_y}e^{-\lambda H_y};
 H_{Kx}<H_y<T_V]\\
&\ge c_{15}\sum_v\sum_x
E_{0,\omega}[L_*^{-H_y}e^{-\lambda H_y};
 H_{\mathcal B_v}<H_y<T_V]\\
&\ge c_{15}\sum_v
E_{0,\omega}[L_*^{-H_y}e^{-\lambda H_y};
 H_{\mathcal B_v}<H_y<T_V]\\
&=c_{15}
E_{0,\omega}[L_*^{-H_y}e^{-\lambda H_y}M_y;\ H_y<T_V].
\end{aligned}
\]
Dividing by $Z^V_{\lambda,y}$ proves
\eqref{si-block-center-count}.

\medskip
\noindent\textit{Step 6. The linear gain for the expected logarithm of $Z$.}
{We use $Z_{\lambda,y}$ defined in \eqref{defup}.}
Here we will prove that for every $0\le\lambda\le\lambda_0$ (where
$\lambda_0$
has been introduced in Step 2)
\begin{equation}\label{si-block-hitting-gain}
\begin{gathered}
 \mathbb E_\epsilon\log Z_{\lambda,y}
 -\mathbb E\log Z_{\lambda,y}
 \ge\epsilon\bigl(c_{14}|y|_1-C_{19}\bigr),
\end{gathered}
\end{equation}
where $c_{14}>0$ and $C_{19}<\infty$ will be specified below.

\medskip

\noindent\textit{Substep 6 $(i)$.} Here we note that it is enough to
prove that

\begin{equation}\label{si-block-hitting-gain2}
\begin{gathered}
 \mathbb E_\epsilon\log Z^V_{\lambda,y}
 -\mathbb E\log Z^V_{\lambda,y}
 \ge\epsilon\bigl(c_{14}|y|_1-C_{19}\bigr),
\end{gathered}
\end{equation}
{Indeed, for every $\lambda\ge0$, uniform ellipticity and a shortest path
from $0$ to $y$ contained in $V$ give
\begin{equation}\label{si-shortest-path-bound}
 Z_{\lambda,y}\ge Z^V_{\lambda,y}
 \ge\kappa^{|y|_1}L_*^{-|y|_1}e^{-\lambda|y|_1}
 =\exp\!\left\{-(\lambda+\log(1/\kappa)-I_q(0))|y|_1\right\}.
\end{equation}
}
Furthermore, since $(M_n)_{n\ge 0}$ with

$$
M_n=L^{-n}_*e^{-\lambda n+\theta_*\cdot X_n}
$$
is a supermartingale under $P_{0,\omega}$, we conclude that

$$
Z_{\lambda,y}\le e^{-\theta_*\cdot y},
$$
which implies the upper bound $Z_{\lambda,y}^V\le Z_{\lambda,y}\le
e^{-\theta_*\cdot y}$. By the bounded convergence theorem it follows
that
(\ref{si-block-hitting-gain2}) implies (\ref{si-block-hitting-gain}).

\medskip

\noindent\textit{Substep 6 $(ii)$.} To prove
(\ref{si-block-hitting-gain2})
note that it is enough to show that for every $0\le\epsilon\le
\epsilon_0$,
we have that

\begin{equation}
\label{si-block-hitting-gain3}
\frac{d}{d\epsilon}\mathbb E_\epsilon[\log Z^V_{\lambda,y}]\ge c_{14}|y|_1-C_{19}.
\end{equation}

\medskip

\noindent\textit{Substep 6 $(iii)$.} To prove
(\ref{si-block-hitting-gain3}),
we will first derive the lower bound

\begin{equation}
  \label{si-block-hitting-gain4}
\frac{d}{d\epsilon}\mathbb E_\epsilon[\log Z^V_{\lambda,y}]\ge
\sum_{x:B_x\subset V}\left(\mathbb E_\epsilon\left[\log
    Z_{\lambda,y}^V|
    E_x,\omega(Kx)\in\mathcal A_+\right]
  -
  E_\epsilon\left[\log
    Z_{\lambda,y}^V|
    E_x,\omega(Kx)\in\mathcal A_-\right]\right).
\end{equation}
First note that since

\begin{equation*}
\mathbb P_\epsilon^V
=\bigotimes_{x:B_x\subset V}\mathbb P_\epsilon^{B_x},
\end{equation*}
we have that

\[
\frac{d}{d\epsilon}\mathbb P_\epsilon^V
=
\sum_{x:B_x\subset V}
\left(\frac{d}{d\epsilon}\mathbb P_\epsilon^{B_x}\right)
\otimes
\bigotimes_{\substack{z:B_z\subset V\\z\ne x}}
\mathbb P_\epsilon^{B_z}.
\]
Therefore, using the identity (\ref{identityp}) of Step 1, we obtain
  (\ref{si-block-hitting-gain4}).

  \medskip
  {
\noindent\textit{Substep 6 $(iv)$.}
Fix a first scale block \(B_x\subset V\) not containing \(y\). Suppose that \(E_x\) occurs, and let \(p_\pm\in\mathcal A_\pm\). We will prove that
\[
\begin{aligned}
&\log Z^V_{\lambda,y}(\omega^{Kx,p_+})
-\log Z^V_{\lambda,y}(\omega^{Kx,p_-})\\
&\quad\ge(\log2)
\frac{
E_{0,\omega^{Kx,p_-}}
[L_*^{-H_y}e^{-\lambda H_y};\,H_{Kx}<H_y<T_V]
}{
Z^V_{\lambda,y}(\omega^{Kx,p_-})
}.
\end{aligned}
\]
The strong Markov property at \(H_{Kx}\) gives
\[
\begin{aligned}
&E_{0,\omega^{Kx,p_\pm}}
[L_*^{-H_y}e^{-\lambda H_y};\,H_{Kx}<H_y<T_V]\\
&\quad=
E_{0,\omega}
[L_*^{-H_{Kx}}e^{-\lambda H_{Kx}};
\,H_{Kx}<H_y\wedge T_V]\\
&\qquad\quad\times
E_{Kx,\omega^{Kx,p_\pm}}
[L_*^{-H_y}e^{-\lambda H_y};\,H_y<T_V].
\end{aligned}
\]
The first factor does not depend on \(p_\pm\). By \eqref{upp}, translated to \(Kx\), the second factor for \(p_+\) is at least twice the second factor for \(p_-\).
 Consequently,
\[
\frac{Z^V_{\lambda,y}(\omega^{Kx,p_+})}
     {Z^V_{\lambda,y}(\omega^{Kx,p_-})}
\ge
1+
\frac{
E_{0,\omega^{Kx,p_-}}
[L_*^{-H_y}e^{-\lambda H_y};\,H_{Kx}<H_y<T_V]
}{
Z^V_{\lambda,y}(\omega^{Kx,p_-})
}.
\]
The fraction on the right belongs to \([0,1]\). Since
\(\log(1+t)\ge t\log2\) for \(0\le t\le1\), this proves the asserted bound.
\par}

  \medskip

  {
\noindent\textit{Substep 6 $(v)$.}
Here we will prove that, for every first scale block \(B_x\subset V\),
\[
\begin{aligned}
&\mathbb P_\epsilon^V
\bigl(\,\cdot\mid E_x,\omega(Kx)\in\mathcal A_\pm\bigr)\\
&\quad=
\mathbb P_\epsilon^{V\setminus\{Kx\}}
\bigl(\,\cdot\mid E_x\bigr)
\otimes
\mathbb P^{\{Kx\}}
\bigl(\,\cdot\mid\omega(Kx)\in\mathcal A_\pm\bigr).
\end{aligned}
\]
Let \(A\) be any event determined by the environment in \(B_x\). Since \(\mathcal A_+\cap\mathcal A_-=\varnothing\), \eqref{identityp}, translated to \(B_x\), gives
\[
\begin{aligned}
&\mathbb P_\epsilon^{B_x}
\bigl(A\cap E_x\cap\{\omega(Kx)\in\mathcal A_\pm\}\bigr)\\
&\quad=
\Bigl[
\mathbb P^{B_x}\bigl(E_x\cap\{\omega(Kx)\in\mathcal A_\pm\}\bigr)
\pm\epsilon
\Bigr]\,
\mathbb P^{B_x}
\bigl(A\mid E_x,\omega(Kx)\in\mathcal A_\pm\bigr).
\end{aligned}
\]
Taking \(A\) to be the whole space shows that the coefficient in brackets is
\(\mathbb P_\epsilon(E_x,\omega(Kx)\in\mathcal A_\pm)\).
Dividing by this positive number, and then using site independence under \(\mathbb P\), we obtain
\[
\begin{aligned}
&\mathbb P_\epsilon^{B_x}
\bigl(\,\cdot\mid E_x,\omega(Kx)\in\mathcal A_\pm\bigr)\\
&\quad=
\mathbb P^{B_x}
\bigl(\,\cdot\mid E_x,\omega(Kx)\in\mathcal A_\pm\bigr)\\
&\quad=
\mathbb P^{B_x\setminus\{Kx\}}
\bigl(\,\cdot\mid E_x\bigr)
\otimes
\mathbb P^{\{Kx\}}
\bigl(\,\cdot\mid\omega(Kx)\in\mathcal A_\pm\bigr).
\end{aligned}
\]
The last equality uses the fact that \(E_x\) does not involve the center.
Finally, as noted at the end of Step 1,
\(\mathbb P_\epsilon^{B_x\setminus\{Kx\}}
=\mathbb P^{B_x\setminus\{Kx\}}\).
Moreover, the other blocks are independent of \(B_x\) under \(\mathbb P_\epsilon\), so their laws are unchanged by either conditioning. Combining these facts with the last display proves the asserted identity.
\par}

\medskip

\noindent\textit{Substep 6 $(vi)$.}
Here we will prove that
\[
\begin{aligned}
&\mathbb E_\epsilon
[\log Z^V_{\lambda,y}\mid E_x,\omega(Kx)\in\mathcal A_+]
-\mathbb E_\epsilon[\log Z^V_{\lambda,y}\mid E_x,\omega(Kx)\in\mathcal
A_-]\\
&\quad\ge
\frac{\log2}{m_0-\epsilon}
\mathbb E_\epsilon\!\left[
\mathbf1_{\{E_x,\omega(Kx)\in\mathcal A_-\}}
\frac{
E_{0,\omega}
[L_*^{-H_y}e^{-\lambda H_y};\,H_{Kx}<H_y<T_V]
}{
Z^V_{\lambda,y}(\omega)
}
\right].
\end{aligned}
\]
{By Substep~6(v), we may average the inequality in Substep~6(iv) over
$\mathbb P_\epsilon^{V\setminus\{Kx\}}(\,\cdot\mid E_x)$ and the two measures
$\mathbb P^{\{Kx\}}(\,\cdot\mid\omega(Kx)\in\mathcal A_\pm)$.} Therefore,
\[
\begin{aligned}
&\mathbb E_\epsilon
[\log Z^V_{\lambda,y}\mid E_x,\omega(Kx)\in\mathcal A_+]
-\mathbb E_\epsilon[\log Z^V_{\lambda,y}\mid E_x,\mathcal A_-]\\
&\quad\ge(\log2)\,
\mathbb E_\epsilon\!\left[
\left.
\frac{
E_{0,\omega}
[L_*^{-H_y}e^{-\lambda H_y};\,H_{Kx}<H_y<T_V]
}{
Z^V_{\lambda,y}(\omega)
}
\right|J_x
\right].
\end{aligned}
\]
Finally, the displayed identity in Step 3,
\[
\mathbb P_\epsilon(J_x)=m_0-\epsilon\ge\frac{m_0}{2},
\qquad 0\le\epsilon\le\epsilon_0,
\]
proves the asserted bound.

\medskip
{
\noindent\textit{Substep 6 $(vii)$.}
Let $B_x$ be the first scale block containing $y$. Here we will prove that
\begin{equation}\label{si-block-target-loss}
\begin{aligned}
&\mathbb E_\epsilon[\log Z^V_{\lambda,y}\mid E_x,\omega(Kx)\in\mathcal A_+]
-\mathbb E_\epsilon[\log Z^V_{\lambda,y}\mid E_x,\omega(Kx)\in\mathcal A_-]\\
&\qquad\ge-C_{20},
\qquad C_{20}:=2K\bigl(\lambda_0+\log(1/\kappa)+|\theta_*|_\infty\bigr).
\end{aligned}
\end{equation}
For every $u\in\mathbb Z^2$ and $\lambda\ge0$, the nonnegative supermartingale
$L_*^{-n}e^{-\lambda n+\theta_*\cdot X_n}$ of Step 2, under $P_{u,\omega}$, gives
\begin{equation}\label{si-original-hitting-bound}
 E_{u,\omega}[L_*^{-H_y}e^{-\lambda H_y};\ H_y<\infty]
 \le e^{\theta_*\cdot(u-y)}.
\end{equation}
For $u\in B_x$, a shortest path from $u$ to $y$ inside $B_x$ has
length at most $2K$. Uniform ellipticity, $L_*<1$ and
$0\le\lambda\le\lambda_0$ therefore give
\[
 (\kappa e^{-\lambda_0})^{2K}
 \le E_{u,\omega}[L_*^{-H_y}e^{-\lambda H_y};\ H_y<T_V]
 \le e^{2K|\theta_*|_\infty}.
\]
Suppose that $\omega$ and $\omega'$ agree outside $B_x$.
The strong Markov property at $H_{B_x}$ gives
\[
\begin{aligned}
 Z^V_{\lambda,y}(\omega)
 ={}&\sum_{u\in B_x}
 E_{0,\omega}[L_*^{-H_{B_x}}e^{-\lambda H_{B_x}};
                  \ H_{B_x}<T_V,\ X_{H_{B_x}}=u]\\
 &\qquad\times
 E_{u,\omega}[L_*^{-H_y}e^{-\lambda H_y};\ H_y<T_V].
\end{aligned}
\]
The first factor is unchanged when $\omega$ is replaced by $\omega'$.
The ratio of the second factors is at most
$e^{2K|\theta_*|_\infty}/(\kappa e^{-\lambda_0})^{2K}=e^{C_{20}}$.
Consequently, $Z^V_{\lambda,y}(\omega)\le e^{C_{20}}Z^V_{\lambda,y}(\omega')$.
Interchanging the environments and taking logarithms gives
\[
 \bigl|\log Z^V_{\lambda,y}(\omega)
       -\log Z^V_{\lambda,y}(\omega')\bigr|\le C_{20}.
\]
Averaging this bound using the conditional-law identity of
Substep 6(v) proves \eqref{si-block-target-loss}.
\par}

\medskip
{
\noindent\textit{Substep 6 $(viii)$.}
Here we will prove the derivative bound
\eqref{si-block-hitting-gain3} of Substep 6(ii), namely
\[
 \frac{d}{d\epsilon}\mathbb E_\epsilon\log Z^V_{\lambda,y}
 \ge c_{14}|y|_1-C_{19}.
\]
In the sum in \eqref{si-block-hitting-gain4} of Substep 6(iii), apply
Substep 6(vi) to the first scale blocks not containing $y$, and
\eqref{si-block-target-loss} to the block containing $y$.
The differences for blocks not containing $y$ are nonnegative.
We may therefore discard those corresponding to the other first
scale blocks inside the second scale block $\mathcal B_{z(y)}$
containing $y$.
By the definition of $N_y$ in Step 5,
\[
\begin{aligned}
 &\sum_{\substack{x:B_x\subset V\\Kx\notin\mathcal B_{z(y)}}}
 \mathbf1_{J_x}
 E_{0,\omega}[L_*^{-H_y}e^{-\lambda H_y};\ H_{Kx}<H_y<T_V]\\
 &\qquad=
 E_{0,\omega}[L_*^{-H_y}e^{-\lambda H_y}N_y;\ H_y<T_V].
\end{aligned}
\]
Hence
\begin{equation*}
\begin{aligned}
 \frac{d}{d\epsilon}\mathbb E_\epsilon\log Z^V_{\lambda,y}
 \ge{}&\frac{\log2}{m_0-\epsilon}
 \mathbb E_\epsilon\!\left[
 \frac{E_{0,\omega}[L_*^{-H_y}e^{-\lambda H_y}N_y;\ H_y<T_V]}
      {Z^V_{\lambda,y}}\right]-C_{20}.
\end{aligned}
\end{equation*}
The quotient is nonnegative, and $1/(m_0-\epsilon)\ge1/m_0$.
Using \eqref{si-block-center-count} of Step 5, we obtain
\[
\begin{aligned}
 \frac{d}{d\epsilon}\mathbb E_\epsilon\log Z^V_{\lambda,y}
 \ge{}&\frac{c_{15}\log2}{m_0}
 \mathbb E_\epsilon\!\left[
 \frac{E_{0,\omega}[L_*^{-H_y}e^{-\lambda H_y}M_y;\ H_y<T_V]}
      {Z^V_{\lambda,y}}\right]-C_{20}.
\end{aligned}
\]
The first passage time $T(0,z(y))$ of Step 4 includes the terminal
block, whereas $M_y$ excludes it. On $H_y<T_V$, deleting portions
between repeated visits to the same block, as in Step 4, gives
\[
 M_y\ge T(0,z(y))-1.
\]
Since $T(0,z(y))$ depends only on the environment,
\[
 \frac{E_{0,\omega}[L_*^{-H_y}e^{-\lambda H_y}M_y;\ H_y<T_V]}
      {Z^V_{\lambda,y}}
 \ge T(0,z(y))-1.
\]
Since the site costs in Step 4 belong to $\{0,1\}$, for every
$z\in\mathbb Z^2$ we have $0\le T(0,nz)\le n|z|_1+1$. Thus the almost sure convergence there
also holds in expectation. By subadditivity and the comparison
$\mu_\epsilon\ge\mu_*$ of Step 4,
\[
 \mathbb E_\epsilon T(0,z)
 \ge\lim_{n\to\infty}\frac{\mathbb E_\epsilon T(0,nz)}n
 =\mu_\epsilon(z)\ge\mu_*(z).
\]
It follows that
\[
 \frac{d}{d\epsilon}\mathbb E_\epsilon\log Z^V_{\lambda,y}
 \ge\frac{c_{15}\log2}{m_0}\bigl(\mu_*(z(y))-1\bigr)-C_{20}.
\]
Since $\mu_*$ is a norm and $|z(y)|_1\ge |y|_1/(KM)-1$, as given in Step 4,
\[
 \mu_*(z(y))\ge
 \left(\frac{|y|_1}{KM}-1\right)\min_{|u|_1=1}\mu_*(u).
\]
The desired derivative bound therefore holds with
\[
 c_{14}:=\frac{c_{15}\log2}{KMm_0}\min_{|u|_1=1}\mu_*(u)>0
\]
and
\[
 C_{19}:=C_{20}+\frac{c_{15}\log2}{m_0}
                    \left(1+\min_{|u|_1=1}\mu_*(u)\right).
\]
Integrating from $0$ to $\epsilon$ gives
\eqref{si-block-hitting-gain2}. Passing to $V\uparrow\mathbb Z^2$,
as justified in Substep 6(i), proves \eqref{si-block-hitting-gain}.
\par}

\medskip

\endgroup
\noindent\textit{Step 7. The decrease of the quenched rate function.}
{
The restrictions of $\mathbb P_\epsilon$ and $\mathbb P$ to every
finite set are equivalent and hence have the same support.
Varadhan's return-probability argument
\cite[Section~7, pp.~1237--1238]{V03} determines the quenched rate
at the origin from these finite-dimensional supports. The argument
applies here with translations in $K\mathbb Z^d$, under which both
laws are ergodic, and uniform ellipticity is preserved. Consequently,
\[
I_q^{\mathbb P_\epsilon}(0)=I_q^{\mathbb P}(0)
\qquad\text{for every }0\le\epsilon\le\epsilon_0.
\]
}
Then,
\[
  I_q^{\mathbb P_\epsilon}(x)\ge {I^{\mathbb P}_q(0)}+\theta_*\cdot x.
\]

For a starting point $u$, let $Z_\lambda(u,v)$ denote the same
weighted expectation as $Z_{\lambda,y}$, with start $u$ and
target $v$. The Markov property and the nonnegative exponential
supermartingale give
$Z_\lambda(u,v)Z_\lambda(v,w)\le Z_\lambda(u,w)$.
By the subadditive ergodic {theorem} \cite{K68}, we see that
for $z\in K\mathbb Z^2$,
\[
 \beta_\lambda^\epsilon(z)
 =\lim_{m\to\infty}-\frac1m\mathbb E_\epsilon\log Z_{\lambda,mz}
 =\inf_{m\ge1}\left\{-\frac1m\mathbb E_\epsilon\log Z_{\lambda,mz}\right\}.
\]
By homogeneity and continuity we can extend these functions to
$\mathbb R^2$. From \eqref{si-block-hitting-gain},
\begin{equation}\label{si-block-alpha-gain}
 \beta_\lambda^0(x)-\beta_\lambda^\epsilon(x)
 \ge c_{14}\epsilon|x|_1,
 \qquad 0\le\lambda\le\lambda_0.
\end{equation}
{
For $|x|_1<1$, {Lemma~\ref{lem-variational-representation}}, applied under $\mathbb P_\epsilon$, gives}
{
\begin{equation*}
 I_\epsilon(x)={I_q(0)}+\sup_{\lambda\ge0}\{\beta_\lambda^\epsilon(x)-\lambda\}.
\end{equation*}
}
{
By \eqref{si-original-hitting-bound} with $u=0$ and
\eqref{si-shortest-path-bound}, applying $-m^{-1}\mathbb E_\epsilon\log$
with $y=mz$ and passing to the limit defining $\beta_\lambda^\epsilon$
gives, for $\lambda\ge0$,
\begin{equation}\label{si-beta-bounds}
 \theta_*\cdot x\le\beta_\lambda^\epsilon(x)
       \le(\lambda+\log(1/\kappa)-{I_q(0)})|x|_1.
\end{equation}
}
Set
\[
 r_0=\frac{\lambda_0}
 {2(\lambda_0+{\log(1/\kappa)}-{I_q(0)}+|\theta_*|_\infty)}.
\]
For $|x|_1<r_0$, the upper bound in
{\eqref{si-beta-bounds}}
shows that every $\lambda\ge\lambda_0$ gives a value below
$\theta_*\cdot x\le\beta_0^\epsilon(x)$. Hence the supremum is restricted
to $[0,\lambda_0]$, uniformly in $\epsilon$. Taking suprema in
\eqref{si-block-alpha-gain} and cancelling the common ${I^{\mathbb P}_q(0)}$ proves
\eqref{si-block-rate-gain}.
\end{proof}

\medskip
\begingroup
\section{Non-ballistic results}
\label{sec-nonballistic}

In Section \ref{subsec-annealed-clt-origin} we prove Theorem
\ref{thm-annealed-clt-origin}, which gives differentiability at the
{
origin of both rate functions under a nondegenerate annealed central
limit theorem with zero centering.}
In Section \ref{subsec-isotropic-origin} we state and prove Theorem
\ref{lem-isotropic-origin}, which gives $I_q(x)=o(|x|_2)$ and
$I_a(x)=o(|x|_2)$ for sufficiently small isotropic perturbations
of simple random walk in dimensions $d\ge3$.
For the proof of Theorem \ref{thm-annealed-clt-origin} we will
show that the assumption that an annealed central limit theorem
with zero velocity is satisfied implies that the probability of
hitting
a site $y$ does not decay exponentially fast as a function of
$|y|_1$. This in turn translates to the assertion that the rate
functions
cannot decay exponentially fast.

We will first need to prove the following lemma.

\medskip

\begin{lemma}
  \label{betai} Let \(\mathbb P\) be an i.i.d. uniformly elliptic environmental law on \(\mathbb Z^d\), \(d\ge1\). Assume that \(I_q(0)=0\) and that the quenched Lyapunov exponents defined in \eqref{lyapunov-exponent-definition} satisfy
\[
\beta_0(e)=0,\qquad e\in U.
\]
Then
{
\begin{equation}\label{nb-zero-exponent-criterion}
I_q(x)=o(|x|_2),\qquad I_a(x)=o(|x|_2)
\quad\text{as }x\to0.
\end{equation}
}
\end{lemma}

\begin{proof}
{By Lemma~\ref{lem-variational-representation}, for} $0<t<1$ and
$e\in U$, $ I_q(te)=\sup_{\lambda\ge0}
       \{t\beta_\lambda(e)-\lambda\}$.
Fix $\delta>0$. By \eqref{lyapunov-exponent-properties}, for sufficiently small $t>0$,
\[
\begin{aligned}
 t\beta_\lambda(e)-\lambda
 &\le t\log(1/\kappa)-(1-t)\delta<0,
 &&\lambda\ge\delta,\\
 t\beta_\lambda(e)-\lambda
 &\le t\beta_\delta(e),
 &&0\le\lambda\le\delta.
\end{aligned}
\]
Together with the choice $\lambda=0$, these inequalities give
$\beta_0(e)\le I_q(te)/t\le\beta_\delta(e)$.
Now, taking  first the limit when $t$ goes to $0$ and then when
$\delta$
goes to $0$, and using the continuity of $\beta_\lambda(e)$ as a
function of $\lambda$ given in \eqref{lyapunov-exponent-properties}, we obtain for $e\in U$,

\begin{equation*}
 D_eI_q(0)=\lim_{t\downarrow0}\frac{I_q(te)}t=\beta_0(e),
 \end{equation*}
Since by assumption $\beta_0(e)=0$ for every $e\in U$, the convexity
of $I_q$ and the fact that $I_q(0)=0$ show that for $x=(x_1,\ldots,x_d)$,
\[
 0\le I_q(x)\le\frac1d\sum_{i=1}^d I_q(dx_i e_i)=o(|x|_2).
\]
Since $0\le I_a\le I_q$, this proves
{\eqref{nb-zero-exponent-criterion}}.
\end{proof}
\medskip

\subsection{Proof of Theorem \ref{thm-annealed-clt-origin}}
\label{subsec-annealed-clt-origin}

{}

\begingroup

\noindent\textit{Step 1. Hitting probabilities and their limits.}
For $\lambda\ge0$ and
$y\in\mathbb Z^d$, recall the definition \eqref{z-hitting-notation},
\[
 Z_{\lambda,y}(\omega)
 =E_{0,\omega}[e^{-\lambda H_y};\ H_y<\infty].
\]
 For $\lambda\ge0$ and
$z\in\mathbb Z^d$, we also recall the definition of the quenched
Lyapunov exponents given   in \eqref{lyapunov-exponent-definition},
\begin{equation}\label{nb-lyapunov-limit}
 \beta_\lambda(z)
 =\lim_{m\to\infty}-\frac1m\log Z_{\lambda,mz}
 =\lim_{m\to\infty}-\frac1m\mathbb E\log Z_{\lambda,mz}
 =\inf_{m\ge1}\left\{-\frac1m\mathbb E\log Z_{\lambda,mz}\right\}.
\end{equation}
We also recall the homogeneity, continuity and {monotonicity} properties
of (\ref{lyapunov-exponent-properties}) of Section~\ref{section-nr}: for  $x\in\mathbb R^d$,
\begin{equation}\label{nb-hitting-bounds}
\begin{aligned}
 \beta_\lambda(tx)&=t\beta_\lambda(x),&&t\ge0,\\
 0\le\beta_\lambda(x)&\le(\lambda+\log(1/\kappa))|x|_1,
       &&\lambda\ge0,\\
 \beta_\lambda(x)&\le\beta_\delta(x),&&0\le\lambda\le\delta,\\
 \lim_{\lambda\to 0}\beta_\lambda(x)&=\beta_0(x),&&.
\end{aligned}
\end{equation}

\medskip
\noindent\textit{Step 2. A bound for hitting probabilities in a ball.}
Fix $e\in U$ and suppose that $\beta_0(e)>0$.
Our objective is to show that there exists $0<\delta<1$ such that,
$\mathbb P$-almost surely, for all sufficiently large integers $L$,
\begin{equation}\label{nb-ball-hitting-bound}
 \sup_{y\in B_2(Le,\delta L)\cap\mathbb Z^d}Z_{0,y}
 \le e^{-\beta_0(e)L/2}.
\end{equation}
By \eqref{nb-lyapunov-limit} of Step 1, we have that
$\mathbb P$-a.s. $Z_{0,Le}\le e^{-3\beta_0(e)L/4}$ for all sufficiently large $L$.
After reaching $y$, the walk can follow a shortest path from $y$
to $Le$, with probability at least $\kappa^{|y-Le|_1}$.
The strong Markov property therefore gives
\[
 Z_{0,Le}\ge Z_{0,y}\kappa^{|y-Le|_1},
 \qquad
 Z_{0,y}\le Z_{0,Le} \kappa^{-|y-Le|_1}.
\]
Choose $0<\delta<1$ such that
$\sqrt d\,\delta\log(1/\kappa)<\beta_0(e)/4$.
For $y\in B_2(Le,\delta L)\cap\mathbb Z^d$,
$|y-Le|_1\le\sqrt d\,\delta L$, and hence
\[
 Z_{0,y}\le e^{-3\beta_0(e)L/4}e^{\beta_0(e)L/4}=e^{-\beta_0(e)L/2},
\]
which proves \eqref{nb-ball-hitting-bound}.

\medskip
\noindent\textit{Step 3. The CLT forces the hitting exponents to vanish.}
Here we will prove that
\begin{equation}\label{nb-zero-hitting-exponents}
 \beta_0(e)=0,\qquad e\in U.
\end{equation}
Suppose, for a contradiction, that $\beta_0(e)>0$ for some
$e\in U$, and take $\delta$ given by
\eqref{nb-ball-hitting-bound} of Step 2. Since
$P_{0,\omega}(X_{L^2}=y)\le Z_{0,y}$, $\mathbb P$-a.s. for all sufficiently large $L$,
\[
\begin{aligned}
 P_{0,\omega}(X_{L^2}\in B_2(Le,\delta L))
 &\le\sum_{y\in B_2(Le,\delta L)\cap\mathbb Z^d}Z_{0,y}\le C_{21}L^d e^{-\beta_0(e)L/2},
\end{aligned}
\]
where $C_{21}=3^d$. Hence,
\[
\lim_{L\to\infty} P_0(X_{L^2}\in B_2(Le,\delta L))=0.
\]
But by assumption, since the central limit theorem is satisfied,

  \begin{equation*}
    \nonumber
 P_0(X_{L^2}\in B_2(Le,\delta L))
\longrightarrow\mathcal N(0,\Sigma)(B_2(e,\delta)),
\end{equation*}
where the convergence is in distribution.
But the  last probability is strictly positive because by assumption $\Sigma$ is
positive definite. This contradiction proves
\eqref{nb-zero-hitting-exponents}.

\medskip
\noindent\textit{Step 4. From hitting exponents to rate functions.}
Since the assumed CLT gives \(v=0\), Varadhan's result \cite{V03}
implies \(I_q(0)=0\). The theorem now follows from Lemma \ref{betai}.

\endgroup

\medskip

\subsection{Proof of Theorem \ref{lem-isotropic-origin}}
\label{subsec-isotropic-origin}

Recall the definition of isotropic random environment given in Section
\ref{section-nr}.

\medskip

\begin{theorem}
\label{lem-isotropic-origin}
Let $d\ge3$. Consider a random walk in a uniformly elliptic
i.i.d. isotropic random environment. Assume that there exists $\varepsilon_0=\varepsilon_0(d)>0$ such
that the following holds.
\[
 \mathbb P\left(\max_{e\in U}
 \left|\omega(0,e)-\frac1{2d}\right|\le\varepsilon_0\right)=1.
\]
Then
\[
 I_q(0)=I_a(0)=0,\qquad
 I_q(x)=o(|x|_2),\qquad I_a(x)=o(|x|_2)
 \quad\text{as }x\to0.
\]
In particular, both rate functions are differentiable at $0$, with
gradient zero.
\end{theorem}

\medskip

\noindent To prove this theorem, we will need to use Theorem 1.3 part $(ii)$ of Baur and
Bolthausen \cite{BB15}
which we recall below.

\medskip

\begin{theorem} {\bf (Baur--Bolthausen 2015)}.
  \label{bb15}
Let \(d\ge3\). There exist \(\varepsilon_0,L_0>0\) such that, if \(\mathbb P\) is isotropic and
\[
\mathbb P\!\left(
\max_{e\in U}
\left|\omega(0,e)-\frac1{2d}\right|\le\varepsilon_0
\right)=1,
\]
then, for every \(L\ge L_0\), there is an event \(G_L\) satisfying
\[
\mathbb P(G_L^c)\le
\exp\!\left\{-\frac12(\log L)^2\right\}.
\]
On \(G_L\), for each \(0<\eta<1\),

\begin{equation}
  \label{iso1}
P_{x,\omega}\!\left(
X_{T_{B_2(L)}}\in A_{L,t}(z)
\right)=
P\!\left(
X_{T_{B_2(L)}}\in A_{L,t}(z)
\right)
\left(1+O((\log L)^{-5/2})\right),
\end{equation}
uniformly over $x\in B_2(\eta L)$, $z\in\partial B_2(L)$ and
$t\ge\frac{L}{(\log L)^6}$, where $P$ is the law of a simple symmetric
random walk starting from $x$ and

$$
A_{L,t}(z):=\partial B_2(0,L)\cap B_2(z,t).
$$
\end{theorem}
\begingroup
\begin{proof}
\begingroup
\noindent\textit{Step 1. A lower bound for the exit probability.}
Our objective is to obtain a positive lower bound  for the exit
probability from a ball of radius $L$ uniform in $L$.
Fix $e\in U$ and $0<\delta<1/4$.
{By Theorem~7.3, there is a number} $p_\delta>0$, independent of $L$, such that, {$\mathbb P$-{a.s.},} for all
sufficiently large integers $L$,
\begin{equation}\label{nb-isotropic-cap}
 P_{0,\omega}(X_{{T_{B_2(L)}}}\in {A_{L,\delta L}(Le)})\ge p_\delta{.}
\end{equation}
Indeed, by the isotropy assumption, we can apply (\ref{iso1})
of Theorem \ref{bb15}, and use the fact
that the probability of a simple symmetric random walk of exiting through
${A_{L,\delta L}(Le)}$ converges to the positive probability that Brownian
motion exits the unit ball through the corresponding part of its
boundary. Also, $\delta L\ge L/(\log L)^6$ for large $L$.
Since $\sum_L\mathbb P(G_L^c)<\infty$, Borel--Cantelli shows that
\eqref{nb-isotropic-cap} is satisfied.

\medskip
\noindent\textit{Step 2. A lower bound for the hitting probability.}
Here we will prove that, $\mathbb P$-{a.s.}, for all
sufficiently large integers $L$,
\begin{equation}\label{nb-isotropic-hitting-lower}
 Z_{0,Le}(\omega)\ge
 p_\delta\kappa^{\sqrt d(\delta L+1)}.
\end{equation}
For $y\in {A_{L,\delta L}(Le)}$, we have
\[
 |y-Le|_1\le\sqrt d(\delta L+1).
\]
Uniform ellipticity, applied along a shortest nearest-neighbor path
from $y$ to $Le$, gives
\[
 P_{y,\omega}(H_{Le}<\infty)
 \ge\kappa^{|y-Le|_1}
 \ge\kappa^{\sqrt d(\delta L+1)}.
\]
The strong Markov property at ${T_{B_2(0,L)}}$ and
\eqref{nb-isotropic-cap} imply that
\[
\begin{aligned}
 Z_{0,Le}(\omega)
 &\ge\sum_{y\in {A_{L,\delta L}(Le)}}
 P_{0,\omega}(X_{{T_{B_2(0,L)}}}=y)
 P_{y,\omega}(H_{Le}<\infty)\\
 &\ge p_\delta\kappa^{\sqrt d(\delta L+1)}.
\end{aligned}
\]

\medskip
\noindent\textit{Step 3. Vanishing Lyapunov exponents and conclusion.}
Here we prove that $\beta_0(e)=0$ for every $e\in U$ and apply
Lemma~\ref{betai}. Taking negative logarithms in
\eqref{nb-isotropic-hitting-lower} and dividing by $L$ gives,
$\mathbb P$-{a.s.} for all sufficiently large $L$,
\[
 0\le-\frac1L\log Z_{0,Le}(\omega)
 \le-\frac{\log p_\delta}{L}
 +\sqrt d\left(\delta+\frac1L\right)\log(1/\kappa).
\]
By the definition of $\beta_0(e)$ given in \eqref{lyapunov-exponent-definition}, letting $L\to\infty$
with $\delta$ fixed gives
\[
 0\le\beta_0(e)\le\sqrt d\,\delta\log(1/\kappa).
\]
Letting $\delta\downarrow0$ proves $\beta_0(e)=0$ for every
$e\in U$. The choice of $\varepsilon_0$ does not depend on $\delta$.
Since by isotropy we have that $I_q(0)=0$, by Lemma~\ref{betai}
we finish the proof.
\par
\endgroup
\end{proof}
\endgroup

\endgroup

\section{Directional transience implies condition \texorpdfstring{$(T)$}{(T)}}
\label{sec-transience-implies-T}

\begingroup

\begingroup

In this section we first prove condition $(P)_M$ in direction $e_1$
under directional transience in that direction, and then deduce
condition $(T)$ in the original direction of transience.
We use two conclusions of OpenAI \cite{OAI26}. Throughout, the
environment is i.i.d. and uniformly elliptic, $d\ge2$. For the
proposition below, assume that the walk is directionally transient
in direction $e_1$. By \cite[Theorem~1.1]{OAI26}, there is a
deterministic vector $v$ such that
\begin{equation}
  \label{openailln}
 \frac{X_n}{n}\longrightarrow v\quad P_0\text{-almost surely},
 \qquad v_1>0.
\end{equation}
\par
\endgroup
For $j\in\mathbb Z$, let
\[
 T_j:=\inf\{n\ge0:(X_n)_1=j\},
\]
and, for $x\in\mathbb Z^d$ and an integer $H\ge1$, put
\[
 a_H(x,\omega)
 :=P_{x,\omega}(T_{x_1+H}<T_{x_1-1}).
\]
The second input is \cite[Section~2.4, equation~(5)]{OAI26}: there
exists a fixed $\beta\in(0,1)$ such that, for every $D>0$,
\begin{equation}
 \label{OAI-crossing-estimate}
 \mathbb P\big(a_H(0,\omega)<H^{-\beta}\big)\le H^{-D}
\end{equation}
for all sufficiently large $H$. Translation invariance gives the same
bound at every $x\in\mathbb Z^d$, with the same threshold for $H$.
We first prove the spatial confinement estimate needed below, and
then establish condition $(P)_M$ of Berger, Drewitz and Ram\'irez
\cite{BDR14} for every $M>0$.
\par
\endgroup

\begingroup

\begin{proposition}
 \label{prop-OAI-PM}
 Assume that the walk is directionally transient in direction $e_1$,
 in the sense of Section \ref{section-nr}. Then, for every $M>0$,
 condition $(P)_M$ of \cite{BDR14} holds in direction $e_1$.
\end{proposition}
\endgroup

\begingroup

\begin{proof}
Fix $M>0$.

\begingroup

For  $N$ and $L$ integers, we introduce the rectangle
\begin{equation}
  \label{rectangle}
 B_{N,L}:=\left\{y\in\mathbb Z^d:
 |y_1|<N,\quad |y_j|<L,\ 2\le j\le d\right\}.
\end{equation}
By \cite{CR14}, it is enough to prove that, for $N$ large,
\begin{equation*}
 P_0\big((X_{T_{B_{N,N^3}}})_1<N\big)<N^{-M}.
\end{equation*}
This is condition $(P)_M$ at the initial scale, with $L_0=N$ and
$\widetilde L_0=N^3$.
\par
\endgroup

\medskip
\noindent\textit{Step 1.}
First note that by the {law of large numbers} (\ref{openailln}) we can
conclude {that} there are constants $C_{22}<\infty$ and
{$\delta>0$ such that, for all sufficiently large $W$,}
\begin{equation*}
 P_0\left(
 {Y(X_n)}\ge0\text{ for every }n\ge0,\quad
 \max_{0\le n\le T_{\lceil W\rceil+1}}|X_n|_\infty\le C_{22}W
 \right)\ge\delta,
\end{equation*}
{where

  $$
  Y(x):=x_2+bx_1
  $$
  and $b\ge1$ is a fixed integer chosen
so that $v_2+bv_1>0$.}

\medskip
\noindent\textit{Step 2.}
\begingroup

Here we will prove that there are constants $C_{23},c_{16}>0$ such
that, for $W\ge1$, if
\[
 \sigma_W:=\inf\{n\ge0:|(X_n)_1|\ge W\},
\]
then
\begin{equation}
 \label{OAI-confinement}
 P_0\left(
 \max_{0\le n\le\sigma_W}|X_n|_\infty>C_{23}W^2
 \right)\le C_{23}e^{-c_{16}W}.
\end{equation}
Choose a constant
$A>b+2(1+b)C_{22}$. For $j\ge1$, let
\[
 s_j:=\inf\{n\ge0:Y(X_n)>jAW\}.
\]
On $\{s_j<\sigma_W\}$, put $z=X_{s_j}$. Note that at each time $s_j$,
the environment $\{y:Y(y)\ge Y(X_{s_j})\}$ is independent from the
environment
at the sites visited before time $s_j$ under the annealed law $P_0$
{conditioned on} the path up to time $s_j$.
It follows therefore by the strong Markov {property} and Step~1 that
\[
 P_0(s_{j+1}<\sigma_W)
 \le(1-\delta)P_0(s_j<\sigma_W),
 \qquad
 P_0(s_m<\sigma_W)\le(1-\delta)^{m-1}.
\]
By definition, $Y(X_n)\le mAW$ for $n<s_m$.
Taking $m=\lceil W\rceil$, using
$(X_n)_2\le Y(X_n)+bW$ before $\sigma_W$, and repeating the
argument for each transverse coordinate and its negative proves
\eqref{OAI-confinement}, after adjusting the constants.

\par
\endgroup

\medskip
\noindent\textit{Step 3.}
\begingroup

Choose $C_{24}>C_{23}$ and put
\[
 \sigma:=\inf\{n\ge0:|(X_n)_1|\ge N\},
 \qquad
 \rho:=T_{B_\infty(0,C_{24}N^2)}.
\]
Here we will prove that,
\begin{equation}
 \label{dt-exit-reduction}
 P_0\big((X_{T_{B_{N,N^3}}})_1<N\big)
 \le C_{23}e^{-c_{16}N}
    +P_0(T_{-N}<T_N\wedge\rho),
  \end{equation}
for all sufficiently large integers $N$,
{where the rectangle} $B_{N,N^3}$ is defined in (\ref{rectangle}).
The bound proved in Step~2, applied with $W=N$, gives
\begin{equation*}
 P_0(\rho\le\sigma)\le C_{23}e^{-c_{16}N}.
\end{equation*}
On $\{\rho>\sigma\}$, the walk remains in
$B_\infty(0,C_{24}N^2)$ until $\sigma$. Since $C_{24}N^2<N^3$
for large $N$, it cannot reach a lateral side of $B_{N,N^3}$ before
$\sigma$. Thus, on this event, an exit other than through the front
requires $T_{-N}<T_N\wedge\rho$. Adding the bound on
$P_0(\rho\le\sigma)$ proves the stated inequality.
\par
\endgroup

\begingroup

\medskip
\noindent\textit{Step 4.}
Set $c_{17}:=4^{-\beta}$. Here we will prove that, for every $K>0$
and all sufficiently large $N$,
\begin{equation}
 \label{back-exit-stretched}
 \mathbb P\left(
 P_{0,\omega}(T_{-N}<T_N\wedge\rho)
 >e^{-c_{17}N^{1-\beta}}
 \right)\le N^{-K}.
\end{equation}
Define
\[
 \mathcal G_N:=
 \{\omega:a_{4N}(z,\omega)\ge(4N)^{-\beta}
 \text{ for every }z\in B_{N,C_{24}N^2}\}.
\]
Fix $K>0$ and choose $D>K+2d$. The rectangle $B_{N,C_{24}N^2}$
has at most $C_{25}N^{2d}$ sites. By
\eqref{OAI-crossing-estimate}, translation invariance and a union
bound,
\begin{equation*}
 \mathbb P(\mathcal G_N^c)
 \le C_{25}N^{2d}(4N)^{-D}=o(N^{-K}).
\end{equation*}
For $\omega\in\mathcal G_N$ and $z\in B_{N,C_{24}N^2}$ we have
$z_1+4N>N$, so
\begin{equation}
 \label{good-crossing}
 P_{z,\omega}(T_N<T_{z_1-1})
 \ge a_{4N}(z,\omega)\ge(4N)^{-\beta}.
\end{equation}
On $\{T_{-j}<T_N\wedge\rho\}$, with $0\le j<N$, the site
$X_{T_{-j}}$ belongs to $B_{N,C_{24}N^2}$. By the quenched strong
Markov property and \eqref{good-crossing}, the conditional probability
of reaching the next lower level before $T_N\wedge\rho$ is at most
$1-(4N)^{-\beta}$. Iterating at $T_0,\ldots,T_{-(N-1)}$ gives
\[
 P_{0,\omega}(T_{-N}<T_N\wedge\rho)
 \le(1-(4N)^{-\beta})^N
 \le e^{-N(4N)^{-\beta}}
 =e^{-c_{17}N^{1-\beta}}.
\]
Consequently, the event in \eqref{back-exit-stretched} is contained
in $\mathcal G_N^c$. Its probability is $o(N^{-K})$, which proves
the stated bound.

\medskip
\noindent\textit{Step 5.}
Here we will prove that, for all sufficiently large $N$,
\[
 P_0\big((X_{T_{B_{N,N^3}}})_1<N\big)<N^{-M}.
\]
Fix $K>M$. Averaging the quenched probability and using
\eqref{back-exit-stretched} from Step~4 gives
\[
 P_0(T_{-N}<T_N\wedge\rho)
 =\mathbb E\left[P_{0,\omega}(T_{-N}<T_N\wedge\rho)\right]
 \le e^{-c_{17}N^{1-\beta}}+N^{-K}.
\]
Combining this with \eqref{dt-exit-reduction} from Step~3 yields
\[
 P_0\big((X_{T_{B_{N,N^3}}})_1<N\big)
 \le C_{23}e^{-c_{16}N}+e^{-c_{17}N^{1-\beta}}+N^{-K}
 <N^{-M}
\]
for all sufficiently large $N$, since $\beta<1$ and $K>M$.
This proves $(P)_M|e_1$.
\par
\endgroup
\end{proof}
\endgroup

{
Combining Proposition \ref{prop-OAI-PM} with the equivalence of
$(P)_M$, $(T')$ and $(T)$ gives the following corollary.}

\begin{cor}
 \label{cor-transience-T}
 Let $d\ge2$ and consider a random walk in a uniformly elliptic i.i.d.
 environment.  If the walk is directionally transient in direction
 $l$, then condition $(T)$ holds in direction $l$.
\end{cor}

\begingroup

\begin{proof}
By \cite[Theorem~1.1]{OAI26}, there is a deterministic vector $v$
such that $X_n/n\to v$, $P_0$-almost surely, and $v\cdot l>0$.
After a signed permutation of the coordinate axes, we may assume
that $v_1>0$. The walk is then directionally transient in direction
$e_1$, so Proposition \ref{prop-OAI-PM} gives $(P)_M$ in direction
$e_1$ for every $M>0$. Taking $M>15d+5$, the result of Berger,
Drewitz and Ram\'irez \cite{BDR14} gives $(T')$ in direction $e_1$.
Since $v\cdot l>0$, the directional invariance of $(T')$ proved by
Sznitman \cite{S02} gives $(T')$ in direction $l$. Finally, the
equivalence $(T')\Leftrightarrow(T)$ proved by Guerra and Ram\'irez
\cite{GR20} gives condition $(T)$ in direction $l$.
\end{proof}
\endgroup

\section*{Acknowledgements}

Alejandro F. Ram\'irez acknowledges support from the Alexander von
Humboldt Foundation through a Humboldt Research Award, the
National Natural Science Foundation of China (NSFC) under
grant No.~12471147, and the NYU Shanghai Boost Fund.
He thanks Technische Universit\"at Berlin for its hospitality
and excellent working conditions during his research stay,
and CRC/TRR~388 {\it Rough Analysis, Stochastic Dynamics \& Related
Fields}, of which he is an associated member, for the stimulating
research environment. Christophe Sabot acknowledges the support of
ANR LOCAL (ANR-22-CE40-0012-02) operated
by the Agence Nationale de la Recherche (ANR), and the Institut
Universitaire de France. Leonardo Rolla has been supported by FAPESP
grants
2023/13453-5 and 2025/27064-6 and CNPq grants 403423/2023-6 ad 408590/2024-6.
Alejandro F. Ram\'\i rez, Christophe Sabot and Weile Wang  thank the project {\it Probabilistic models of disordered
systems}
of the Joint Research Institute for Science and Society (JoRISS)
between
U. de Lyon 1 and NYU Shanghai.

\smallskip

\section*{Statement on AI use}

This project was initiated without AI assistance, the core ideas and
proof strategies were developed before generative AI tools started
being used. During later development and revision, the authors used
ChatGPT for mathematical discussions, reference checks, manuscript
preparation and numerical illustrations. The authors supplied the mathematical input, assessed and reviewed the arguments suggested by IA, and wrote up the full proofs. The authors retain full responsibility for the mathematical content, references and final presentation.


\begin{thebibliography}{WWWW98}
\interlinepenalty=10000

\bibitem[AAC92]{AAC92}
G.~Alberti, L.~Ambrosio and P.~Cannarsa.
\newblock On the singularities of convex functions.
\newblock \emph{Manuscripta Math.} \textbf{76} (1992), nos.~3--4, 421--435.

\bibitem[A99]{A99}
S.~Alili.
\newblock Asymptotic behaviour for random walks in random environments.
\newblock \emph{J. Appl. Probab.} \textbf{36} (1999), no.~2, 334--349.

\bibitem[B16]{B16}
E.~Baur.
\newblock An invariance principle for a class of non-ballistic random walks in
  random environment.
\newblock \emph{Probab. Theory Related Fields} \textbf{166} (2016), nos.~1--2,
  463--514.

\bibitem[BB15]{BB15}
E.~Baur and E.~Bolthausen.
\newblock Exit laws from large balls of (an)isotropic random walks in random
  environment.
\newblock \emph{Ann. Probab.} \textbf{43} (2015), no.~6, 2859--2948.

\bibitem[BMRS23]{BMRS23}
R.~Bazaes, C.~Mukherjee, A.~F.~Ram\'irez and S.~Saglietti.
\newblock Quenched and averaged large deviations for random walks in random
  environments: the impact of disorder.
\newblock \emph{Ann. Appl. Probab.} \textbf{33} (2023), no.~3, 2210--2246.

\bibitem[BK85]{BK85}
J.~van den Berg and H.~Kesten.
\newblock Inequalities with applications to percolation and reliability.
\newblock \emph{J. Appl. Probab.} \textbf{22} (1985), no.~3, 556--569.

\bibitem[BCR16]{BCR16}
N.~Berger, M.~Cohen and R.~Rosenthal.
\newblock Local limit theorem and equivalence of dynamic and static points of
  view for certain ballistic random walks in i.i.d. environments.
\newblock \emph{Ann. Probab.} \textbf{44} (2016), no.~4, 2889--2979.

\bibitem[BDR14]{BDR14}
N.~Berger, A.~Drewitz and A.~F.~Ram\'irez.
\newblock Effective polynomial ballisticity conditions for random walk in random
  environment.
\newblock \emph{Comm. Pure Appl. Math.} \textbf{67} (2014), no.~12, 1947--1973.

\bibitem[B09]{B09}
D.~Bertsekas.
\newblock \emph{Convex Optimization Theory}.
\newblock Athena Scientific, Belmont, MA, 2009.

\bibitem[BK91]{BK91}
J.~Bricmont and A.~Kupiainen.
\newblock Random walks in asymmetric random environments.
\newblock \emph{Comm. Math. Phys.} \textbf{142} (1991), no.~2, 345--420.

\bibitem[CR14]{CR14}
D.~Campos and A.~F.~Ram\'irez.
\newblock Ellipticity criteria for ballistic behavior of random walks in random
  environment.
\newblock \emph{Probab. Theory Related Fields} \textbf{160} (2014), nos.~1--2,
  189--251.

\bibitem[CGZ00]{CGZ00}
F.~Comets, N.~Gantert and O.~Zeitouni.
\newblock Quenched, annealed and functional large deviations for one-dimensional
  random walk in random environment.
\newblock \emph{Probab. Theory Related Fields} \textbf{118} (2000), no.~1,
  65--114.

\bibitem[CGZ03]{CGZ03}
F.~Comets, N.~Gantert and O.~Zeitouni.
\newblock Erratum: Quenched, annealed and functional large deviations for
  one-dimensional random walk in random environment.
\newblock \emph{Probab. Theory Related Fields} \textbf{125} (2003), no.~1,
  42--44.

\bibitem[D60]{D60}
J.~Deny.
\newblock Sur l'\'equation de convolution $\mu=\mu\star\sigma$.
\newblock \emph{S\'eminaire de th\'eorie du potentiel} \textbf{4} (1959--1960),
  expos\'e no.~5, 1--11.

\bibitem[DRSZ26]{DRSZ26}
A.~Drewitz, A.~F.~Ram\'irez, S.~Saglietti and Z.~Zheng.
\newblock \href{https://doi.org/10.1007/s10114-026-4531-0}{Large deviations at
  the origin of random walk in random environment}.
\newblock \emph{Acta Math. Sin. (Engl. Ser.)} \textbf{42} (2026), no.~6,
  1662--1684.

\bibitem[FK14]{FK14}
R.~Fukushima and N.~Kubota.
\newblock Quenched large deviations for multidimensional random walk in random
  environment with holding times.
\newblock \emph{J. Theoret. Probab.} \textbf{27} (2014), no.~4, 1140--1166.

\bibitem[GR20]{GR20}
E.~Guerra and A.~F.~Ram\'irez.
\newblock A proof of Sznitman's conjecture about ballistic RWRE.
\newblock \emph{Comm. Pure Appl. Math.} \textbf{73} (2020), no.~10, 2087--2103.

\bibitem[K86]{K86}
H.~Kesten.
\newblock Aspects of first passage percolation.
\newblock In \emph{\'Ecole d'\'et\'e de probabilit\'es de Saint-Flour
  XIV---1984}, Lecture Notes in Mathematics, vol.~1180, 125--264.
\newblock Springer, Berlin, 1986.

\bibitem[K68]{K68}
J.~F.~C.~Kingman.
\newblock The ergodic theory of subadditive stochastic processes.
\newblock \emph{J. Roy. Statist. Soc. Ser. B} \textbf{30} (1968), no.~3,
  499--510.

\bibitem[KM12]{KM12}
E.~Kosygina and T.~Mountford.
\newblock Crossing velocities for an annealed random walk in a random potential.
\newblock \emph{Stochastic Process. Appl.} \textbf{122} (2012), no.~1, 277--304.

\bibitem[LL10]{LL10}
G.~F.~Lawler and V.~Limic.
\newblock \emph{Random Walk: A Modern Introduction}.
\newblock Cambridge Studies in Advanced Mathematics, vol.~123.
\newblock Cambridge University Press, Cambridge, 2010.

\bibitem[M12]{M12}
J.-C.~Mourrat.
\newblock Lyapunov exponents, shape theorems and large deviations for the random
  walk in random potential.
\newblock \emph{ALEA Lat. Am. J. Probab. Math. Stat.} \textbf{9} (2012),
  165--211.

\bibitem[OAI26]{OAI26}
OpenAI.
\newblock Directional transience implies ballisticity.
\newblock Preprint, OpenAI Math Release (September~23, 2026).

\bibitem[P25]{P25}
T.~Peretz.
\newblock \href{https://doi.org/10.1214/25-EJP1377}{Environment viewed from the
  particle and slowdown for ballistic RWRE in low dimensions}.
\newblock \emph{Electron. J. Probab.} \textbf{30} (2025), article no.~123, 1--36.

\bibitem[PZ09]{PZ09}
J.~Peterson and O.~Zeitouni.
\newblock On the annealed large deviation rate function for a multi-dimensional
  random walk in random environment.
\newblock \emph{ALEA Lat. Am. J. Probab. Math. Stat.} \textbf{6} (2009),
  349--368.

\bibitem[RS14]{RS14}
F.~Rassoul-Agha and T.~Sepp\"al\"ainen.
\newblock Quenched point-to-point free energy for random walks in random
  potentials.
\newblock \emph{Probab. Theory Related Fields} \textbf{158} (2014), nos.~3--4,
  711--750.

\bibitem[Rock70]{Rock70}
R.~T.~Rockafellar.
\newblock \emph{Convex Analysis}.
\newblock Princeton Mathematical Series, vol.~28.
\newblock Princeton University Press, Princeton, NJ, 1970.

\bibitem[S95]{S95}
A.-S.~Sznitman.
\newblock Crossing velocities and random lattice animals.
\newblock \emph{Ann. Probab.} \textbf{23} (1995), no.~3, 1006--1023.

\bibitem[S01]{S01}
A.-S.~Sznitman.
\newblock On a class of transient random walks in random environment.
\newblock \emph{Ann. Probab.} \textbf{29} (2001), no.~2, 724--765.

\bibitem[S02]{S02}
A.-S.~Sznitman.
\newblock An effective criterion for ballistic behavior of random walks in
  random environment.
\newblock \emph{Probab. Theory Related Fields} \textbf{122} (2002), no.~4,
  509--544.

\bibitem[V84]{V84}
S.~R.~S.~Varadhan.
\newblock \emph{Large Deviations and Applications}.
\newblock CBMS-NSF Regional Conference Series in Applied Mathematics, vol.~46.
\newblock SIAM, Philadelphia, PA, 1984.

\bibitem[V03]{V03}
S.~R.~S.~Varadhan.
\newblock Large deviations for random walks in a random environment.
\newblock \emph{Comm. Pure Appl. Math.} \textbf{56} (2003), no.~8, 1222--1245.

\bibitem[Y10]{Y10}
A.~Yilmaz.
\newblock Averaged large deviations for random walk in a random environment.
\newblock \emph{Ann. Inst. H. Poincar\'e Probab. Statist.} \textbf{46} (2010),
  no.~3, 853--868.

\bibitem[Y11]{Y11}
A.~Yilmaz.
\newblock Equality of averaged and quenched large deviations for random walks in
  random environments in dimensions four and higher.
\newblock \emph{Probab. Theory Related Fields} \textbf{149} (2011), nos.~3--4,
  463--491.

\bibitem[YZ10]{YZ10}
A.~Yilmaz and O.~Zeitouni.
\newblock Differing averaged and quenched large deviations for random walks in
  random environments in dimensions two and three.
\newblock \emph{Comm. Math. Phys.} \textbf{300} (2010), no.~1, 243--271.

\bibitem[Z98]{Z98}
M.~P.~W.~Zerner.
\newblock Lyapounov exponents and quenched large deviations for multidimensional
  random walk in random environment.
\newblock \emph{Ann. Probab.} \textbf{26} (1998), no.~4, 1446--1476.

\end{thebibliography}
\end{document}